\documentclass[11pt, a4paper, oneside, reqno]{amsart}

\usepackage[english]{babel}
\usepackage{amsmath, amsthm, amsfonts, mathrsfs, amssymb}
\usepackage{mathtools}
\mathtoolsset{centercolon}
\usepackage{booktabs}
\usepackage[shortlabels]{enumitem}
\usepackage[colorlinks, citecolor = blue]{hyperref}
\usepackage{todonotes}

\usepackage{fullpage}
\usepackage{comment}
\usepackage{color}
\usepackage{graphicx}
\usetikzlibrary{arrows}

\setlist[itemize]{leftmargin=30pt}
\setlist[enumerate]{leftmargin=30pt}
\newcommand{\N}{\ensuremath{\mathbb{N}}}
\newcommand{\Z}{\ensuremath{\mathbb{Z}}}

\newcommand{\R}{\ensuremath{\mathbb{R}}}
\newcommand{\C}{\ensuremath{\mathbb{C}}}

\newcommand{\E}{\ensuremath{\mathbf{E}}}
\renewcommand{\P}{\ensuremath{\mathbf{P}}}

\newcommand{\mc}{\mathcal}

\newcommand{\mbs}{\boldsymbol}

\DeclarePairedDelimiter\abs{\lvert}{\rvert}

\DeclarePairedDelimiter\cbrace\{\}
\DeclarePairedDelimiter\br()
\DeclarePairedDelimiter{\ip}\langle\rangle
\DeclarePairedDelimiter{\nrm}\lVert\rVert
\DeclarePairedDelimiter{\ceil}{\lceil}{\rceil}
\DeclarePairedDelimiter{\floor}{\lfloor}{\rfloor}

\newcommand{\nrmb}[1]{\bigl\|#1\bigr\|}

\newcommand{\brb}[1]{\bigl(#1\bigr)}
\newcommand{\cbraceb}[1]{\bigl\{#1\bigr\}}

\newcommand{\nrmB}[1]{\Bigl\|#1\Bigr\|}

\newcommand{\brB}[1]{\Bigl(#1\Bigr)}
\newcommand{\cbraceB}[1]{\Bigl\{#1\Bigr\}}

\DeclareMathOperator{\re}{Re}
\DeclareMathOperator{\tr}{tr}

\DeclareMathOperator{\spn}{span}
\DeclareMathOperator{\loc}{loc}

\DeclareMathOperator{\ind}{\mathbf{1}}
\DeclareMathOperator{\UMD}{UMD}

\DeclareMathOperator{\SA}{S}

\DeclareMathOperator{\Ran}{Ran}

\DeclareMathOperator{\AT}{AT}

\newcommand{\dd}{\hspace{2pt}\mathrm{d}}

\newcommand{\ddn}{\mathrm{d}}
\newcommand{\ee}{\mathrm{e}}
\newcommand{\ii}{\mathrm{i}}
\DeclareFontFamily{U}{mathx}{\hyphenchar\font45}
\DeclareFontShape{U}{mathx}{m}{n}{<5> <6> <7> <8> <9> <10> <10.95> <12> <14.4> <17.28> <20.74> <24.88> mathx10}{}
\DeclareSymbolFont{mathx}{U}{mathx}{m}{n}
\DeclareFontSubstitution{U}{mathx}{m}{n}
\DeclareMathAccent{\widecheck}{0}{mathx}{"71}

\newcommand{\eps}{\varepsilon}
\newcommand{\ga}{\gamma}

\newcommand{\cD}{\mathcal D}

\newcommand{\one}{\mathbf 1}

\renewcommand{\tilde}{\widetilde}

\newtheorem{theorem}{Theorem}
\newtheorem{corollary}[theorem]{Corollary}
\newtheorem{lemma}[theorem]{Lemma}
\newtheorem{proposition}[theorem]{Proposition}

{}

\newtheorem{ltheorem}{Theorem}

\theoremstyle{remark}
\newtheorem{remark}[theorem]{Remark}
\newtheorem{example}[theorem]{Example}

\theoremstyle{definition}
\newtheorem{definition}[theorem]{Definition}
\newtheorem{assumption}[theorem]{Assumption}

\numberwithin{theorem}{section}
\numberwithin{equation}{section}

\thanks{The first and second authors have received funding from the Veni subsidy \href{https://doi.org/10.61686/ZGRMR99948}{VI.Veni.242.057} and Vici subsidy \href{https://www.nwo.nl/en/projects/vic212027}{VI.C.212.027}, respectively, of the Dutch Research Council (NWO)}

\allowdisplaybreaks

\title[New thoughts on stochastic maximal regularity]{New thoughts on stochastic maximal regularity:\\ a harmonic analytic approach}

\author[Lorist]{Emiel Lorist}
\address{Emiel Lorist \hfill\break\indent
Delft Institute of Applied Mathematics \hfill\break\indent
Delft University of Technology \hfill\break\indent
P.O. Box 5031 \hfill\break\indent
2600 GA Delft, The Netherlands}
\email{e.lorist@tudelft.nl}

\author[Roodenburg]{Floris B. Roodenburg}
\address{Floris Roodenburg \hfill\break\indent
Delft Institute of Applied Mathematics \hfill\break\indent
Delft University of Technology \hfill\break\indent
P.O. Box 5031 \hfill\break\indent
2600 GA Delft, The Netherlands}
\email{f.b.roodenburg@tudelft.nl}



\begin{document}

\begin{abstract}
Let $p\in[2,\infty)$ and let $-A$ generate a bounded $C_0$-semigroup on a $\operatorname{UMD}$ Banach space $X$ satisfying the $\operatorname{S}_p$-condition. We prove that $A$ has stochastic maximal $L^p$-regularity if and only if it satisfies the upper square function estimate
\[
    \|t\mapsto A^{\frac12}\mathrm{e}^{-tA}x\|_{\gamma(\mathbb{R}_+;X)}
    \lesssim \|x\|_X,\qquad x\in D(A).
\]
This provides a stochastic analogue of Weis' characterisation of deterministic maximal $L^p$-regularity in terms of $R$-sectoriality. 

To prove this characterisation, we establish a $T(1)$-theorem for singular stochastic integral operators with operator-valued kernels. For the kernel $t\mapsto A^{\frac12}\mathrm{e}^{-tA}$ arising in stochastic maximal regularity, the $T(1)$-condition is precisely the upper square function estimate above. Under the Acquistapace--Terreni conditions, the same theorem
yields stochastic maximal $L^p$-regularity for non-autonomous problems whenever the frozen operators have this property uniformly.

Our harmonic analytic approach also yields new and, in several cases, simpler proofs of known results on analyticity, temporal regularity, extrapolation and weighted estimates. Furthermore, for $p\in(2,\infty)$ we obtain a new characterisation of the $\operatorname{S}_p$-condition, a geometric property of $X$
underlying stochastic maximal regularity.
\end{abstract}

\maketitle

\setcounter{tocdepth}{1}
\tableofcontents

\section{Introduction}
In this paper, we will develop a harmonic analytic approach to stochastic maximal regularity. One of our main results is a characterisation of stochastic maximal regularity analogous to the celebrated characterisation of deterministic maximal regularity by Weis  \cite{We01}.

To introduce both notions, let $-A$ generate a bounded $C_0$-semigroup on a Banach space $X$ and consider the abstract stochastic Cauchy problem
\[
    \dd u+Au\dd t=f\dd t+g\dd W,\qquad u(0)=0,
\]
where, for simplicity, $W$ is a real Brownian motion. The mild solution is given by Duhamel's formula
\[
    u(t)=\int_0^t\ee^{-(t-s)A}f(s)\dd s +\int_0^t\ee^{-(t-s)A}g(s)\dd W(s), \qquad t>0.
\]
Hence, by linearity, we can solve the deterministic and stochastic problems separately, setting $g=0$ and $f=0$, respectively, and add the resulting solutions.

For $p\in(1,\infty)$ we say that $A$ has \emph{deterministic maximal $L^p$-regularity} if, setting $g=0$, both terms on the left-hand side of the equation $u'+Au=f$ have the same regularity as the right-hand side. More precisely, we require that for every $f\in L^p(\R_+;X)$ we have $u',Au\in L^p(\R_+;X)$ with
\begin{equation}\label{eq:intro-MR}
    \nrm{u'}_{L^p(\R_+;X)}+\nrm{Au}_{L^p(\R_+;X)} \lesssim\nrm{f}_{L^p(\R_+;X)}.
\end{equation}
 By standard arguments, one can also allow non-zero initial values $u(0)=u_0$ in the appropriate trace space, see, e.g., \cite[Chapter 17]{HNVW24}.

In the stochastic case, one cannot expect $u$ to be differentiable in time. Indeed, already in the simple case $X=\C$, $A=0$, $f=0$ and $g=\one_{[0,1]}$, the solution $u$ is a Brownian motion stopped at $1$. Correspondingly, the natural gain in spatial regularity is only half a power of $A$.

Let $X$ be a $\UMD$ Banach space of type~$2$. For $p\in[2,\infty)$ we say that $A$ has \emph{stochastic maximal $L^p$-regularity} if, setting $f=0$, for every progressively measurable $g\in L^p(\Omega\times\R_+;X)$ we have $A^{1/2}u\in L^p(\Omega\times\R_+;X)$ with
\begin{equation}\label{eq:intro-SMR}
    \nrm{A^{\frac12}u}_{L^p(\Omega\times\R_+;X)} \lesssim\nrm{g}_{L^p(\Omega\times\R_+;X)}.
\end{equation}
Here the $\UMD$ assumption allows us to use the It\^o isomorphism, while type~$2$ and the restriction $p\geq2$ are necessary for \eqref{eq:intro-SMR} even when $A$ is the identity operator on $X$.

To obtain the same spatial regularity for the deterministic and stochastic terms in Duhamel's formula, we therefore need to assume that $g\in L^p(\Omega\times\R_+;D(A^{1/2}))$. Then, if $A$ has both deterministic and stochastic maximal $L^p$-regularity, applying \eqref{eq:intro-MR} pointwise in $\Omega$ and \eqref{eq:intro-SMR} with $g$ replaced by $A^{1/2}g$ yields
\begin{equation}\label{eq:intro-DMRSMR}
    \nrm{Au}_{L^p(\Omega\times\R_+;X)} \lesssim \nrm{f}_{L^p(\Omega\times\R_+;X)} +\nrm{g}_{L^p(\Omega\times\R_+;D(A^{1/2}))}.
\end{equation}

Maximal regularity plays a central role in the study of nonlinear parabolic equations. Indeed, when $f$ and $g$ depend on $u$, we can use Duhamel's formula to set up a fixed point argument. The estimate \eqref{eq:intro-DMRSMR}
 can then be used to establish contractivity of the associated map. For the deterministic theory we refer to \cite{Am95,CL93, PS16,PSW18} and the references therein. For the stochastic theory we refer to \cite{AV22,AV22_part2,Ho19,NVW12b} and the recent survey \cite{AV25}.

\subsection{Characterisations of maximal regularity}
For a given Banach space $X$, it is natural to wonder which operators $A$ satisfy
\eqref{eq:intro-MR} or \eqref{eq:intro-SMR}. In the deterministic case, the celebrated theorem of Weis \cite[Theorem~4.2]{We01} states that for a $\UMD$ Banach space $X$ and $p\in(1,\infty)$ we have
\[
    \begin{gathered}
        A\text{ has deterministic maximal }L^p\text{-regularity}\\
        \Longleftrightarrow\\
        A\text{ is }R\text{-sectorial of angle less than }\tfrac\pi2
    \end{gathered}
\]
where the necessity of $R$-sectoriality is due to Cl\'ement and Pr\"uss \cite{CP01} and holds on arbitrary Banach spaces. Since $R$-boundedness coincides with uniform boundedness on Hilbert spaces, Weis' theorem recovers the classical result of de Simon \cite{Si64} for generators of bounded analytic semigroups.

\medskip

For stochastic maximal $L^p$-regularity, van Neerven, Veraar and Weis developed an operator-theoretic approach \cite{NVW12b, NVW12,NVW15} to Krylov's estimates for the stochastic heat equation \cite{Kr94LP,Kr00EJP, Kr06}. In particular, they showed that for $p\in[2,\infty)$ and a $\UMD$ Banach space $X$ satisfying the $\SA_p$-condition we have
\[
    \begin{gathered}
        A\text{ has a bounded }H^\infty\text{-calculus of angle less than }\tfrac\pi2
        \\
        \Longrightarrow\\
        A\text{ has stochastic maximal }L^p\text{-regularity}
    \end{gathered}
\]
see \cite[Theorem~3.5]{NVW12b} and, for an alternative proof, \cite[Theorem~7.1]{NVW15b}.
Here the $\SA_p$-condition is a geometric property of $X$ which
implies type~$2$, see Section~\ref{sec:gammaav}. For $p\in(2,\infty)$ it is satisfied, for instance,
by $L^q$ with $q\in[2,\infty)$.

\medskip

To see how the assumption on $A$ in the result
of van Neerven, Veraar and Weis \cite{NVW12b} may be weakened, we reformulate it in terms of square
function estimates. Indeed, if $X$ is a $\UMD$ Banach space
and $A$ is injective, then we have
 \[
    \begin{gathered}
        A\text{ has a bounded }H^\infty\text{-calculus of angle less than }\tfrac\pi2
        \\
        \Longleftrightarrow\\
        A\text{ satisfies both the lower and the upper square function estimates}\\
        \nrm{x}_X \lesssim \nrm{t\mapsto A^{\frac12}\ee^{-tA}x}_{\ga(\R_+;X)} \lesssim \nrm{x}_X
        \mathrlap{,\qquad x\in D(A)}
    \end{gathered}
\]
where $\ga(\R_+;X)$ denotes the space of $\ga$-radonifying operators from $L^2(\R_+)$ to $X$. We refer to \cite{KW16} for the forward implication and to Corollary~\ref{cor:autonomous-Hinfty} below for the converse, which is new in this generality. On Hilbert spaces, the characterisation of the bounded
$H^\infty$-calculus by quadratic estimates goes back to
McIntosh \cite{Mc86}. For $X=L^q(S)$ with $q\in(1,\infty)$, the square function estimates take the familiar form
\[
  \nrm{x}_{L^q(S)} \lesssim \nrmB{\Big(\int_0^\infty \abs{A^{\frac12}\ee^{-tA}x}^2\dd t\Big)^{1/2}}_{L^q(S)} \lesssim \nrm{x}_{L^q(S)}, \qquad x\in D(A)
\]
and the characterisation goes back to Cowling, Doust, McIntosh
and Yagi \cite{CDMY96} and Le Merdy \cite{Le12}.

\medskip

The upper square function estimate is necessary for stochastic maximal $L^p$-regularity. This follows by an argument going back to Krylov \cite[Remark~1.1]{Kr94PLP}, see \cite[Lemma~4.2]{AV20} for the abstract setting. For $X=L^q(S)$, van Neerven, Veraar and Weis \cite[Remark~4.6]{NVW12} asked whether the upper estimate alone is also sufficient.

Our first main result gives an affirmative answer to this question.

\begin{ltheorem}\label{thm:mainintro}
    Let $p\in[2,\infty)$ and let $X$ be a $\UMD$ Banach space satisfying the $\SA_p$-condition. Suppose that $-A$ generates a bounded $C_0$-semigroup $(\ee^{-tA})_{t\geq0}$ on $X$. Then we have
    \[
        \begin{gathered}
            A\text{ \emph{has stochastic maximal} }L^p\text{\emph{-regularity}}\\
            \Longleftrightarrow\\
            A\text{\emph{ satisfies the upper square function estimate}}\\
            \nrm{t\mapsto A^{\frac12}\ee^{-tA}x}_{\ga(\R_+;X)} \lesssim \nrm{x}_X,
            \qquad x\in D(A)
        \end{gathered}
    \]
\end{ltheorem}

Theorem~\ref{thm:mainintro} thus allows us to remove the lower
square function estimate in the result of van Neerven, Veraar and Weis.
This is a genuine weakening of the assumption on $A$, even on Hilbert
spaces. Indeed, in connection with the Weiss conjecture, Le Merdy
\cite{Me03} constructed an operator on a Hilbert space satisfying
the upper but not the lower square function estimate, see also
\cite[Remark~5.5]{AV20}.

On Hilbert spaces, the sufficiency of the upper square function
estimate was already known. As observed in \cite[Remark~4.6]{NVW12},
for $p=2$ this follows directly from the It\^o isometry and Fubini's
theorem. The case $p>2$ then follows from the extrapolation result
of the first author and Veraar \cite{LV21}.

\medskip

We will prove Theorem~\ref{thm:mainintro} in greater generality in Theorem~\ref{thm:autonomous-smr}, where we allow for an $H$-cylindrical Brownian motion and replace $\R_+$ by an arbitrary time interval $(0,T)$ in both the stochastic maximal regularity estimate and the square function estimate. Moreover, under either of the equivalent conditions in Theorem~\ref{thm:mainintro}, we obtain weighted estimates and additional temporal regularity for the stochastic convolution $u$. More precisely, for every $w\in A_{p/2}(0,T)$ and $\theta\in[0,\tfrac12)$ we have
\[
    \nrm{A^{\frac12-\theta}u}_{L^p(\Omega;H^{\theta,p}((0,T),w;X))} \lesssim \nrm{g}_{L^p(\Omega;L^p((0,T),w;\ga(H,X)))},
\]
where we additionally assume exponential stability of the semigroup if $T=\infty$ and $\theta>0$, see Theorems~\ref{thm:autonomous-smr} and ~\ref{thm:time-regularity}.

\subsection{The role of Banach space geometry}
Let us next discuss the  geometric assumptions on $X$ underlying deterministic and stochastic maximal regularity. To this end, consider the Laplacian
$-\Delta$ on $L^q(\R^d;X)$. For $p,q\in(1,\infty)$ we have
\[
    \begin{gathered}
        -\Delta\text{ has deterministic maximal }L^p\text{-regularity}\\
        \Longleftrightarrow\\
        X\text{ is a }\UMD\text{ Banach space}
    \end{gathered}
\]
see \cite[Theorem~17.4.1]{HNVW24}. This  leaves open whether
$R$-sectoriality of angle less than $\tfrac\pi2$ alone suffices for
deterministic maximal $L^p$-regularity on arbitrary Banach spaces.
A negative answer was recently given by the first author, van Neerven,
Veraar and Weis \cite{LNVW26} using a Schauder multiplier and
subsequently by van Neerven \cite{Ne26} using the Laplacian itself.

\medskip

In the stochastic setting, one may ask whether the $\SA_p$-condition
in Theorem~\ref{thm:mainintro} can be replaced by type~$2$, cf.
\cite[Remark~3.15]{AV25}. This question
was recently answered in the negative in \cite[Corollary 4.13]{LNVW26}.
In fact, for the Laplacian, the $\SA_p$-condition plays the same role
in the stochastic setting as the $\UMD$ property does in the
deterministic setting. More precisely, it was shown in
\cite[Theorem~4.15]{LNVW26} that for $p,q\in(2,\infty)$ and a
$\UMD$ Banach space $X$ of type~$2$ we have
\[
    \begin{gathered}
        -\Delta\text{ has stochastic maximal }L^p\text{-regularity}\\
        \Longleftrightarrow\\
        X\text{ satisfies the }\SA_p\text{-condition}.
    \end{gathered}
\]
To explain the distinction between type~$2$ and the $\SA_p$-condition,
let $X$ be a $\UMD$ Banach space and let $p\in[2,\infty)$. For an
interval $I\subseteq\R_+$ of finite positive length, consider the
stochastic averaging operator
\begin{equation}\label{eq:stoch-av}
        \mc{A}_Ig(t):=|I|^{-\frac12}
    \int_0^t\one_I(t-s)g(s)\dd W(s),\qquad t>0.
\end{equation}
Considering these operators from the progressively measurable
subspace of $L^p(\Omega\times\R_+;X)$ into
$L^p(\Omega\times\R_+;X)$, we have (cf. \cite{LNVW26, NVW15})
\[
    \begin{aligned}
        X\text{ has type }2
        &\quad\Longleftrightarrow\quad
        \cbrace{\mc{A}_{[0,r)}:r>0}\text{ is uniformly bounded},\\
        X\text{ satisfies the }\SA_p\text{-condition}
        &\quad\Longleftrightarrow\quad
        \cbrace{\mc{A}_{[0,r)}:r>0}\text{ is }R\text{-bounded}.
    \end{aligned}
\]
By the It\^o isomorphism, both characterisations admit an equivalent
formulation in terms of $\ga$-averaging operators. In
Section~\ref{sec:gammaav} we use this deterministic formulation
to revisit the results on the $\SA_p$-condition in \cite{LNVW26,NVW15}
without assuming that $X$ is a $\UMD$ Banach space.

Our approach in Section~\ref{sec:gammaav} relies on a new characterisation of the $\SA_p$-condition
for $p\in(2,\infty)$ in terms of uniform maximal estimates for a
family of finite-dimensional Banach lattices associated with Gaussian
sums in $X$, see Theorem~\ref{thm:coefficient-maximal}. This characterisation yields simpler proofs of several results from
\cite{LV21,LNVW26,NVW15} and leads to a new class of examples.
Indeed, in Theorem~\ref{thm:SA_Schatten} we show that for every
Hilbert space $H$ and $q\in[2,\infty)$ the Schatten class
$\mc{C}^q(H)$ satisfies the $\SA_p$-condition for all $p\in(2,\infty)$.

\subsection{A \texorpdfstring{$T(1)$}{T(1)}-theorem for singular stochastic integral operators}
To prove Theorem~\ref{thm:mainintro} and its extensions, we will build on the harmonic analytic approach to stochastic integral operators with operator-valued kernels developed by the first author and Veraar in \cite{LV21} and Weis' characterisation of deterministic maximal $L^p$-regularity.

To explain the analogy with Weis' result, suppose that $-A$ generates a bounded analytic $C_0$-semigroup on $X$. By Duhamel's formula, deterministic and stochastic maximal $L^p$-regularity can be reformulated as the $L^p$-boundedness of the  singular (stochastic) integral operators
\begin{align*}
    f&\mapsto \int_0^t A\ee^{-(t-s)A}f(s)\dd s,\qquad \text{and} \qquad 
    g\mapsto \int_0^t A^{\frac12}\ee^{-(t-s)A}g(s)\dd W(s).
\end{align*}
 By analyticity of the semigroup, the corresponding kernels satisfy
\begin{align*}
    \nrm{A\ee^{-(t-s)A}}_{\mc L(X)} &\lesssim (t-s)^{-1}, &&0<s<t,\\
    \nrm{A^{\frac12}\ee^{-(t-s)A}}_{\mc L(X)} &\lesssim (t-s)^{-\frac12},&&0<s<t.
\end{align*}
In view of the It\^o isometry, the singularity of order $(t-s)^{-\frac12}$ is the natural stochastic counterpart of the singularity of order $(t-s)^{-1}$ in the deterministic setting.

\medskip

Extending $f$ by zero to $\R$, we can identify the deterministic maximal regularity operator with the Fourier multiplier operator with symbol
\[
    m_A(\xi):=A(\ii\xi+A)^{-1},\qquad \xi\in\R\setminus\{0\}.
\]
The sufficiency of $R$-sectoriality in Weis' characterisation of deterministic maximal $L^p$-regularity now follows from his operator-valued Mihlin multiplier theorem \cite[Theorem~3.4]{We01}. Indeed, this theorem states that, on a $\UMD$ Banach space $X$, a continuously differentiable operator-valued $m$ defines a bounded Fourier multiplier on $L^p(\R;X)$ if the families
\[
    \cbrace{m(\xi):\xi\neq0} \quad\text{and}\quad \cbrace{\xi m'(\xi):\xi\neq0}
\]
are $R$-bounded subsets of $\mc L(X)$. For $m_A$ the $R$-boundedness of the first family follows from the $R$-sectoriality of $A$ of angle less than $\tfrac\pi2$, while the $R$-boundedness of the second family follows from that of the first, since
\[
    \xi m_A'(\xi)=m_A(\xi)^2-m_A(\xi), \qquad \xi \neq 0.
\]

\medskip

The approach of van Neerven, Veraar and Weis \cite{NVW12,NVW15b} to prove the $L^p$-boundedness is closely tied to the particular form of the kernel. For instance, in \cite[Section~7]{NVW15b} $A$ is first replaced by a scalar $\lambda$. The $\SA_p$-condition yields $R$-boundedness of the resulting family of stochastic convolution operators as $\lambda$ ranges over a sector of angle less than $\tfrac\pi2$. The operator-valued $H^\infty$-calculus of Kalton and Weis \cite{KW01} then allows one to replace $\lambda$ by $A$.

In contrast, our approach is closer in spirit to that of Weis in the deterministic setting. Following \cite{LV21}, we consider singular stochastic integral operators of the form
\[
    S_Kg(t):=\int_0^t K(t,s)g(s)\dd W(s),\qquad t>0,
\]
where $K(t,s)\in\mc L(X,Y)$ for $0<s<t$ and $X,Y$ are Banach spaces. 
Calder\'on--Zygmund theory for such operators was developed in \cite{LV21}. More precisely, under suitable geometric assumptions on $X,Y$ and regularity assumptions on $K$, boundedness of $S_K$ for a single exponent $p_0\in[2,\infty)$ implies boundedness for all $p\in(2,\infty)$ and weighted boundedness for Muckenhoupt weights $w\in A_{p/2}(\R_+)$.

The missing ingredient is thus a criterion for the boundedness of $S_K$ for a single exponent. In \cite[Section~1D]{LV21}, the first
author and Veraar suggested that such a criterion might take the
form of a stochastic analogue of the $T(1)$-theorem of David and Journ\'e \cite{DJ84}. Our second main
result provides precisely such a criterion.

\medskip

To illustrate the connection with Theorem~\ref{thm:mainintro}, consider  a convolution kernel $K(t,s)=k(t-s)$. Formally testing $S_K$ on a constant function with value $x\in X$, we obtain by the It\^o isometry
\[
    \nrm{S_K(\one_{\R_+}  x)(t)}_{L^2(\Omega;Y)} =\nrmB{\int_0^t k(t-s)x\dd W(s)}_{L^2(\Omega;Y)} \eqsim \nrm{k(\cdot)x}_{\ga(0,t;Y)}.
\]
Thus the upper square function estimate
\begin{equation}\label{eq:intro-T1}
    \nrm{k(\cdot)x}_{\ga(\R_+;Y)} \lesssim \nrm{x}_X,\qquad x\in X,
\end{equation}
can be interpreted as a $T(1)$-type condition on $S_K$. Theorem~\ref{thm:mainintro} asserts that for $k(t)=A^{\frac12}\ee^{-tA}$ this condition is sufficient for the $L^p$-boundedness of $S_K$.

For general convolution kernels we complement \eqref{eq:intro-T1} with the smoothness assumption
\[
    \nrm{t\mapsto tk'(t)x}_{\ga(\R_+;Y)} \lesssim\nrm{x}_X,\qquad x\in X,
\]
resembling the derivative condition in Mihlin's multiplier theorem. In fact, we can get rid of the convolution structure by assuming both conditions uniformly on the kernels
\[
    K_s(t):=K(s+t,s),\qquad t>0,
\]
for $s>0$. This leads to the following simplified version of our second main result in Theorem \ref{thm:abstract-stochastic-kernel}.

\begin{ltheorem}\label{thm:kernelintro}
    Let $p\in[2,\infty)$, let $X$ be a Banach space and let $Y$ be a $\UMD$ Banach space satisfying the $\SA_p$-condition. Let $$K\colon\{(t,s)\in\R_+^2:0<s<t\}\to\mc{L}(X,Y)$$ be strongly measurable. Suppose that $t\mapsto K_s(t)x$ is continuously differentiable for every $s>0$ and $x\in X$ and that
    \[
            \nrm{K_s(\cdot)x}_{\ga(\R_+;Y)}
            +\nrm{t\mapsto tK_s'(t)x}_{\ga(\R_+;Y)}\lesssim\nrm{x}_X,\qquad x\in X,\, s>0.
    \]
    Then for every progressively measurable $g\in L^p(\Omega\times\R_+;X)$ we have
    \[
        \nrm{S_Kg}_{L^p(\Omega\times\R_+;Y)} \lesssim \nrm{g}_{L^p(\Omega\times\R_+;X)}.
    \]
\end{ltheorem}

For the kernel $k(t)=A^{\frac12}\ee^{-tA}$, the analogy with Weis' multiplier theorem goes one step further. Recall that for the Fourier multiplier $m_A$ the second $R$-boundedness condition follows from the first.
The same is true for the two square function estimates in
Theorem~\ref{thm:kernelintro} for the kernel $k$. Indeed, we will
show in Theorem~\ref{thm:autonomous-almost-sectorial} that the upper
square function estimate in Theorem~\ref{thm:mainintro} already
implies analyticity of the semigroup as well as the estimate
\[
    \nrm{t\mapsto tk'(t)x}_{\ga(\R_+;X)}
    =\nrm{t\mapsto tA^{\frac32}\ee^{-tA}x}_{\ga(\R_+;X)}
    \lesssim \nrm{x}_X,\qquad x\in X.
\]
The sufficiency of the upper square function estimate in
Theorem~\ref{thm:mainintro} therefore follows from
Theorem~\ref{thm:kernelintro}.

In developing this approach, we revisit a substantial part of the
abstract theory of stochastic maximal regularity, giving new and,
in several cases, simpler proofs of previously known results.
In particular, we recover the stochastic maximal regularity estimates
of van Neerven, Veraar and Weis \cite{NVW12,NVW12b,NVW15b}, the
analyticity and temporal regularity results of Agresti and Veraar
\cite{AV20} and, in our setting, the extrapolation and weighted
estimates of the first author and Veraar \cite{LV21}.

\subsection{Proof strategy}
To explain the proof of Theorem~\ref{thm:kernelintro}, we return to the analogy with Weis' operator-valued Mihlin multiplier theorem. Following the classical proof of the Marcinkiewicz multiplier theorem, Weis uses the $\UMD$ property of $X$ to obtain a Littlewood--Paley decomposition associated with the dyadic frequency intervals
$\pm[2^j,2^{j+1})$, $j\in\Z$. On each of these intervals, the
derivative assumption is used to control the variation of the multiplier.

In our stochastic setting, we decompose the time difference $t-s$ dyadically
and expand $K_s$ in the Haar basis on each interval in
\[
    \cD_0:=\cbrace{[2^j,2^{j+1}):j\in\Z}.
\]
The role of the Littlewood--Paley estimates is played by the following
estimate for the stochastic averaging operators $\mc{A}_I$ introduced in \eqref{eq:stoch-av}. For a finite collection $\mc I$ of pairwise disjoint intervals
$I=[a,b)\subseteq\R_+$ with $\frac{b}{\abs{I}}\leq\rho$, the $\SA_p$-condition
on $Y$ yields
\begin{equation}\label{eq:intro-LP}
    \nrmB{\sum_{I\in\mc I}\mc{A}_Ig_I}_{L^p(\Omega\times\R_+;Y)}
    \lesssim \rho^{\frac12}
    \brB{\E\nrmB{\sum_{I\in\mc I}\ga_Ig_I}_{L^p(\Omega\times\R_+;Y)}^p}^{1/p}
\end{equation}
for progressively measurable $g_I\in L^p(\Omega\times\R_+;Y)$,
where $(\ga_I)_{I\in\mc I}$ is a Gaussian sequence, cf. Proposition \ref{prop:coefficient-maximal-weighted}.

Decomposing $S_Kg$, the averages of $K_s$ over the intervals in $\cD_0$ contribute
$\sum_{I\in\cD_0}\mc{A}_Ig_I$, where
\[
    g_I(s):=\frac1{\sqrt{\abs{I}}}\int_I K_s(r)g(s)\dd r.
\]
The first square function estimate in
Theorem~\ref{thm:kernelintro} then controls the Gaussian sum on the right-hand side of
\eqref{eq:intro-LP}, which we apply with $\rho=2$.

At Haar generation $m$ in $[2^j,2^{j+1})$, the Haar functions are
supported on intervals of length $2^{j-m}$. By cancellation, the
corresponding coefficients can be expressed in terms of differences
of $K_s$ at this scale. The fundamental theorem of
calculus and the second square function estimate yield a factor
$2^{-m}$. Applying \eqref{eq:intro-LP} separately to the left and right
halves of these intervals costs a factor of order
$2^{m/2}$, since $\rho\lesssim 2^m$. Combined with the decay factor $2^{-m}$, this means that we can sum over all Haar generations, finishing the proof.

In Section~\ref{sec:mainthm} we use the It\^o isomorphism to carry
out this argument in terms of $\ga$-integral operators. As the above
sketch shows, we do not need a full derivative to sum over all Haar
generations. In fact, any order of smoothness greater than $\frac12$
suffices. By exploiting the geometry of $Y$, we can reduce the loss
of $\frac12$ in \eqref{eq:intro-LP} and thereby allow for orders of
smoothness below $\frac12$, see Proposition \ref{prop:coefficient-maximal-weighted} and  Theorem \ref{thm:abstract-stochastic-kernel}.

\subsection{Non-autonomous stochastic maximal regularity}
An advantage of allowing for kernels without convolution structure in Theorem~\ref{thm:kernelintro} is that we can also treat non-autonomous stochastic evolution equations of the form
\[
    \dd u+A(t)u\dd t=g\dd W,\qquad u(0)=0.
\]
Let $T\in(0,\infty)$ and suppose that the family $(A(t))_{t\in[0,T]}$ satisfies the Acquistapace--Terreni conditions \cite{AT87}, which in particular allow the domains $D(A(t))$ to vary with time. Denote the evolution family generated by $-A(\cdot)$ by $(P(t,s))_{0\leq s\leq t\leq T}$. The mild solution is given by
\[
    u(t)=\int_0^t P(t,s)g(s)\dd W(s),\qquad t\in[0,T].
\]
Under the Acquistapace--Terreni conditions, Monniaux and Pr\"uss
\cite[Corollary~3]{MP97} proved deterministic maximal $L^p$-regularity
for $p\in(1,\infty)$ on $\UMD$ Banach spaces assuming that the frozen
operators $A(s)$ have bounded imaginary powers of angle less than
$\tfrac\pi2$, uniformly in $s\in[0,T]$. Hieber and Monniaux
\cite{HM00} removed this additional assumption on Hilbert spaces.
On $\UMD$ Banach spaces, \v{S}trkalj \cite[Satz~4.2.6]{St00} showed
that uniform maximal $L^p$-regularity of the frozen operators suffices,
see also \cite{DGLS05,PS06}. For time-independent domains $D(A(t))=Y$, Pr\"uss and Schnaubelt
\cite{PS01} obtained the same implication on arbitrary Banach spaces,
replacing the Acquistapace--Terreni conditions by the continuity
of $A\colon[0,T]\to\mc L(Y,X)$.

In Theorem~\ref{thm:AT-SMR-moving} 
we will extend the sufficiency part
of Theorem~\ref{thm:mainintro} to the non-autonomous setting of Acquistapace--Terreni.
More precisely, for $p\in[2,\infty)$ and a $\UMD$ Banach space $X$
satisfying the $\SA_p$-condition we will show
\[
    \begin{gathered}
        A(s)\text{ satisfies the upper square function estimate for all $s \in (0,T)$}\\
                \nrm{t\mapsto A(s)^{\frac12}\ee^{-tA(s)}x}_{\ga(0,T;X)}
        \lesssim \nrm{x}_X
        \mathrlap{,\qquad x\in X}
        \\
        \Longleftrightarrow\\
           A(s)\text{ has stochastic maximal $L^p$-regularity on $(0,T)$, for all $s \in (0,T)$}
        \\
        \Longrightarrow\\
        A(\cdot)\text{ has stochastic maximal }L^p\text{-regularity on }(0,T)
    \end{gathered}
\]
This will extend the stochastic maximal $L^2$-regularity result of
Veraar \cite[Theorem~4.3]{Ve10} on Hilbert spaces to
$p\in(2,\infty)$ and $\UMD$ Banach spaces satisfying the
$\SA_p$-condition. Under additional assumptions on the family
$(A(t))_{t\in[0,T]}$ and its adjoint, the first author and Veraar
\cite[Theorem~8.15]{LV21} obtained an extrapolation result for
stochastic maximal regularity.
In the Hilbert space setting, they already observed that the
required $L^2$-estimate follows from uniform upper square function
estimates for the frozen operators, see \cite[Remark~8.16]{LV21}.

For time-independent domains, Portal and Veraar
\cite[Theorem~3.9]{PV19} deduced stochastic maximal regularity
from deterministic maximal regularity of the non-autonomous
problem and stochastic maximal regularity of a suitable
reference operator.

\subsection{Organisation} The paper is organised as follows. In Section~\ref{sec:prelim} we collect some preliminaries on weights,  Banach space geometry and $\gamma$-radonifying operators. In Section~\ref{sec:gammaav} we study the $\SA_p$-condition and establish the estimates for $\ga$-averaging operators needed in Section~\ref{sec:mainthm}, where we prove our main results on $\ga$-integral operators and stochastic integral operators. In Section~\ref{sec:analytic-semigroups} we study the interplay between square function estimates and sectoriality. Finally, in Sections~\ref{sec:autonomous-smr} 
and~\ref{sec:nonautonomous-smr}
we apply these results to stochastic maximal regularity for autonomous and non-autonomous operators, respectively.

\section{Preliminaries}\label{sec:prelim}
In this section, we list some preliminary concepts and results needed later in the paper. 

\subsection{Notation}\label{subsec:prelim_notation}
Unless otherwise specified, $X$ and $Y$ denote complex Banach spaces. The space of continuous linear operators is denoted by $\mc{L}(X,Y)$ and $\mc{L}(X):=\mc{L}(X,X)$. The dual space of $X$ is $X^*:=\mc{L}(X,\C)$. 

For a linear operator $A:X\supseteq D(A)\to X$ on a Banach space $X$ we denote by $\sigma(A)$ and $\rho(A)$  the spectrum and resolvent set, respectively. For $\lambda\in\rho(A)$, the resolvent operator is given by $R(\lambda,A)=(\lambda-A)^{-1}\in \mc{L}(X)$.

We write $\R_+:=(0,\infty)$ and implicitly extend functions $f$ on $\R_+$ by zero
to $\R$ whenever needed. For a measurable set $E\subseteq\R$ with $0<|E|<\infty$ and
$f\in L^1(E;X)$, we denote the average of $f$ over $E$ by
\[
    \ip{f}_E:=\frac{1}{|E|}\int_E f(t)\dd t.
\]
For an interval $I\subseteq \R$, let $I_-$ and $I_+$ denote its
left and right halves, respectively. 

We write $f\lesssim g$ if $f\leq Cg$ for some constant $C>0$, where we indicate the dependence of $C$ by subscripts. We write $f\eqsim g$ if $f\lesssim g$ and $g\lesssim f$. Dependence on a Banach space $X$ is only through the geometric constants in the hypotheses, such as the type, cotype or $\UMD$ constants of $X$. Dependence on a weight $w$ is only through the $A_p$- and reverse H\"older weight characteristics. 

\subsection{Weights}\label{subsec:weights}
Let \((S,\mu)\) be a \(\sigma\)-finite measure space. A locally integrable  $w\colon S\to (0,\infty)$ is called a \emph{weight}. For $p \in [1,\infty)$, $w$ a weight and $X$ a Banach space we define the weighted Lebesgue space $L^p(S,w ;X)$ as the Bochner space consisting of equivalence classes of strongly measurable $f\colon S\to X$ such that
\begin{equation*}
\nrm{f}_{L^p(S,w;X)} := \Big(\int_{S}\|f(x)\|^p_X\:w(x)\dd \mu(x) \Big)^{1/p}<\infty.
\end{equation*}
If $w\equiv 1$, we simply write $L^p(S;X)$ and in the case that $X=\C$ we omit this from the notation. In addition, for $p=\infty$, we endow $L^\infty(S;X)$ with its standard supremum norm. 

Let $S=\R$ or $S=(0,T)$ for $T \in (0,\infty]$, and let $w$ be a weight on $S$. For
$p\in(1,\infty)$, we say that $w$ belongs to the Muckenhoupt class
$A_p(S)$ if
\[
    [w]_{A_p(S)}
    :=\sup_{I\subseteq S}\,\ip{w}_I\ip{w^{1-p'}}_I^{p-1}<\infty.
\]
For $p=1$, we say that $w$ belongs to $A_1(S)$ if
\[
    [w]_{A_1(S)}
    :=\sup_{I\subseteq S}\,\ip{w}_I
    \nrm{w^{-1}}_{L^\infty(I)}<\infty.
\]
For $r\in [1,\infty)$, we say that $w$ belongs to the reverse H\"older
class $RH_r(S)$ if
\[
    [w]_{RH_r(S)}
    :=\sup_{I\subseteq S}\,{\ip{w^r}_I^{1/r}}{\ip{w}_I^{-1}}<\infty.
\]
All suprema are taken over all bounded intervals $I\subseteq S$.

\subsection{Random sums and Banach space geometry} We recall some definitions and results about random sums and Banach space geometry. For  details, we refer to \cite[Chapters 6, 7 \& 8]{HNVW17}.

Let $(\Omega, \mathbf{P})$ be a fixed probability space. A random variable $\eps$ on this probability space is called a \emph{Rademacher random variable} if it is uniformly distributed in $\{z\in \C:|z|=1\}$. A random variable $\ga$ on $(\Omega, \mathbf{P})$ is called a \emph{Gaussian random variable} if its distribution has density
\begin{equation*}
    f(z)= \pi^{-1}\ee^{-|z|^2},\qquad z\in \C,
\end{equation*}
with respect to the Lebesgue measure on $\C$. A \emph{Rademacher sequence} (respectively
\emph{Gaussian sequence}) is a sequence of independent Rademachers (respectively Gaussians). 

For later reference, we recall \emph{Kahane's contraction principle} and the \emph{Kahane--Khintchine inequalities} for Rademacher and Gaussian sums. Let $(\eps_n)_{n\geq1}$ and $(\ga_n)_{n\geq 1}$ be a Rademacher and Gaussian sequence, respectively. Let $1\leq  p<q<\infty$ and let $(x_n)_{n=1}^N\subseteq X$ be a finite sequence. Then for
$a_1,\ldots,a_N\in\C$ we have
\begin{equation}\label{eq:kahane-contraction}
    \nrmB{\sum_{n=1}^N a_n\eps_n x_n}_{L^p(\Omega;X)}
    \leq \max_{1\leq n\leq N}\abs{a_n}\,
        \nrmB{\sum_{n=1}^N \eps_n x_n}_{L^p(\Omega;X)},
\end{equation}
and
\begin{equation}\label{eq:Kahane}
    \Big\|\sum_{n=1}^N \eps_n x_n\Big\|_{L^q(\Omega; X)} \lesssim_{p,q} \Big\|\sum_{n=1}^N\eps_n x_n\Big\|_{L^p(\Omega; X)}.
\end{equation}
The same estimates hold if $(\eps_n)_{n=1}^N$ is replaced by $(\ga_n)_{n=1}^N$. Note that the reverse inequalities in \eqref{eq:Kahane} hold with constant $C=1$ by Hölder's inequality. 

We will also make repeated use of the following lemma on Gaussian sequences, which follows directly from \cite[Corollary E.2.11]{HNVW17}.
\begin{lemma}\label{lem:gaussian-sums}
Let $(\ga_{mn})_{m,n=1}^{M,N}$ and $(\ga_n')_{n=1}^N$ be Gaussian
sequences. For all $\mbs{a}^1,\ldots,\mbs{a}^M\in\R^N$, the
random vectors
\[
    \brB{\sum_{m=1}^M\ga_{mn} a_n^m}_{n=1}^N
    \quad\text{and}\quad
    \brB{\ga_n'\brb{\sum_{m=1}^M\abs{a_n^m}^2}^{1/2}}_{n=1}^N
\]
are identically distributed.
\end{lemma}

\medskip

Let $p\in [1,2]$ and $q\in [2,\infty]$ and let $(\eps_n)_{n\geq 1}$ be a Rademacher sequence. The Banach space $X$ has \emph{type $p$} if
there exists a constant $C>0$ such that for all finite sequences $(x_n)_{n=1}^N\subseteq X$ we have
\begin{equation*}
    \Big\|\sum_{n=1}^N \eps_n x_n\Big\|_{L^p(\Omega;X)}\leq C \Big(\sum_{n=1}^N\|x_n\|_X^p\Big)^{\frac 1p}.
\end{equation*}
The Banach space $X$ has \emph{cotype $q$} if there exists a constant $C>0$ such that for all finite sequences $(x_n)_{n=1}^N\subseteq X$ we have
\begin{equation*}
    \Big(\sum_{n=1}^N\|x_n\|_X^q\Big)^{\frac 1q}\leq C\Big\|\sum_{n=1}^N \eps_n x_n\Big\|_{L^q(\Omega;X)},
\end{equation*}
with the standard modification for $q=\infty$. We say that $X$ has \emph{nontrivial type} if it has type $p>1$ and we say that $X$ has \emph{finite cotype} if it has cotype $q<\infty$. Any Banach space has type 1 and cotype $\infty$. 

If $X$ has finite cotype, then Rademacher and Gaussian sums in $X$ are comparable, i.e., for all $p\in [1,\infty)$ and all finite sequences $(x_n)_{n=1}^N\subseteq X$ we have
\begin{equation}\label{eq:compare_eps_gam}
     \Big\|\sum_{n=1}^N \eps_n x_n\Big\|_{L^p(\Omega;X)}\leq \frac{2}{\sqrt{\pi}} \Big\|\sum_{n=1}^N \ga_n x_n\Big\|_{L^p(\Omega;X)}\lesssim_{p,X} \Big\|\sum_{n=1}^N \eps_n x_n\Big\|_{L^p(\Omega;X)}.
\end{equation}
The first inequality actually holds without the finite cotype assumption.

\medskip

A family of bounded operators $\mc{T}\subseteq \mc{L}(X,Y)$ is called \emph{$R$-bounded} if there exists a constant $C>0$ such that for all $N\in\N_1$, $(T_n)_{n=1}^N\subseteq \mc{T}$ and $(x_n)_{n=1}^N\subseteq X$, we have
\begin{equation*}
  \Big\|\sum_{n=1}^N\eps_n T_n x_n\Big\|_{L^2(\Omega; Y)}\leq C \Big\|\sum_{n=1}^N \eps_n x_n\Big\|_{L^2(\Omega; X)}.
\end{equation*}
The least admissible constant is denoted by $\mc{R}(\mc{T})$. Similarly, $\mc{T}$ is called \emph{$\gamma$-bounded} if the same estimate holds with $(\eps_n)_{n=1}^N$ replaced by $(\ga_n)_{n=1}^N$. The least admissible constant is denoted by $\gamma(\mc{T})$. 
We recall that $R$-boundedness implies $\gamma$-boundedness, whereas the converse holds if $X$ has finite cotype by \eqref{eq:compare_eps_gam}. Both $R$- and $\gamma$-boundedness imply  uniform boundedness. If $X$ and $Y$ are Hilbert spaces, then $R$-boundedness, $\gamma$-boundedness and uniform boundedness are equivalent and
\begin{equation}\label{eq:Rbdd_unifbdd}
    \sup_{T\in\mc{T}}\|T\|= \gamma(\mc{T}) = \mc{R}(\mc{T}),
\end{equation}
see \cite[Theorem 8.1.3 \& Example 7.1.2]{HNVW17}.

\subsection{Banach lattices and function spaces}
We collect some definitions and results on Banach lattices and Banach function spaces. For more details, we refer to \cite{LN24,LT79, MN91} and the references therein.

\medskip

We consider complex Banach lattices $X$. We write $\abs{x}$ for the lattice modulus of $x\in X$, and $x\vee y$ and $x\wedge y$ for the lattice supremum and infimum of real elements $x,y\in X$.
Recall that the norm satisfies
\[
    \abs{x}\leq\abs{y}
    \quad\Longrightarrow\quad
    \nrm{x}_X\leq\nrm{y}_X.
\]
Two elements $x,y\in X$ are called \emph{pairwise disjoint} if
$\abs{x}\wedge\abs{y}=0$.

Banach function spaces provide concrete examples of Banach lattices,
with the usual pointwise modulus and pointwise order on real-valued
functions. Let $(S,\mu)$ be a $\sigma$-finite measure space. Let $L^0(S)$ denote the space of measurable
functions on $(S,\mu)$. A complete normed space $X \subseteq L^0(S)$
is called a \emph{Banach function space over $S$} if it satisfies the following properties:
\begin{enumerate}[label=\normalfont(\roman*)]
    \item \emph{Ideal property:} If $f \in X$ and $g \in L^0(S)$ with $|g| \leq |f|$, then
    $g \in X$ with $\|g\|_X \leq \|f\|_X$.
    \item \emph{Saturation property:} For every $E \subseteq S$ of positive measure,
    there exists a measurable $F \subseteq E$ of positive measure with $\ind_F \in X$.
\end{enumerate}

We note that the saturation property is equivalent to the assumption that there is an $f \in X$
such that $f > 0$ a.e. 

\medskip

Next, we introduce four geometric notions closely related to type and cotype. Let $X$ be a Banach lattice and $p,q \in [1,\infty]$. We recall that for  finite sequences $(x_n)_{n=1}^N \subseteq X$ expressions like 
$
(\sum_{n=1}^N|x_n|^p )^{1/p} 
$
are well defined using the Krivine calculus, see \cite[Theorem 1.d.1]{LT79}. Of course, if $X$ is a Banach function space, this coincides with the pointwise a.e. definition of such expressions.

We call $X$ \emph{$p$-convex} if there exists a constant $C>0$ such that for all finite sequences $(x_n)_{n=1}^N \subseteq X$ we have
\[
    \Big\| \Bigl(\sum_{n=1}^N|x_n|^p \Bigr)^{\frac{1}{p}} \Big\|_X
    \leq C\, \brB{\sum_{n=1}^N \nrm{x_n}_X^p}^{\frac1p}
\]
and say $X$ satisfies an \emph{upper $p$-estimate} if the same estimate holds  for pairwise disjoint  $(x_n)_{n=1}^N$. We call $X$ \emph{$q$-concave} if  there exists a constant $C>0$ such that for all finite sequences $(x_n)_{n=1}^N \subseteq X$ we have
\[
  \brB{\sum_{n=1}^N \nrm{x_n}_X^q}^{\frac1q} \leq C\,  \Big\| \Bigl(\sum_{n=1}^N|x_n|^q \Bigr)^{\frac{1}{q}} \Big\|_X,
\]
and say $X$ satisfies a \emph{lower $q$-estimate} if the same estimate holds for pairwise disjoint   $(x_n)_{n=1}^N$.

Any Banach lattice is $1$-convex by the triangle inequality and
$\infty$-concave by the ideal property. Furthermore, if $X$ is $p$-convex and $q$-concave, then  $X^*$ is $q'$-convex and $p'$-concave,  see \cite[Proposition 1.d.4]{LT79}. A similar statement holds for the upper $p$-estimate and lower $q$-estimate, see \cite[Proposition 1.f.5]{LT79}.

For $1\leq p\leq 2 \leq q\leq \infty$, we have that
\begin{align*}
    q\text{-concave} \quad\Longrightarrow\quad &\text{cotype } q \quad\Longrightarrow \quad \text{lower } q\text{-estimate}\\ 2\text{-concave} \quad\Longleftrightarrow\quad 
     &\text{cotype } 2  
\end{align*}
and, if $X$ has finite cotype, then 
\begin{align*}
    p\text{-convex} \quad\Longrightarrow\quad &\text{type } p \quad\Longrightarrow \quad \text{upper } p\text{-estimate}\\
  2\text{-convex}  \quad\Longleftrightarrow\quad   &\text{type } 2  
\end{align*}
see \cite[Section 1.f]{LT79}.

Let \(p\in[1,\infty)\) and suppose that \(X\) is \(p\)-convex. We denote by \(X^p\) the \(p\)-concavification of \(X\), which is again a Banach
lattice, see \cite[Section 1.d]{LT79}.
If $X$ is a Banach function space on $(S,\mu)$, then
\[
    X^p = \big\{ f \in L^0(S) : |f|^{\frac{1}{p}} \in X \big\},
\]
i.e., for a positive $f \in L^0(S)$ we have $f \in X$ if and only if
$f^p \in X^p$ and $X^p$ is equipped with a norm such that 
\begin{equation}\label{eq:Xpnorm}
    \|f\|_{X^p}
    \eqsim_{p,X} \big\| |f|^{\frac{1}{p}} \big\|_X^p,
    \qquad f \in X^p,
\end{equation}
with implicit constants only depending on the $p$-convexity constant of $X$.

\subsection{The \texorpdfstring{$\UMD$}{UMD} and Hardy--Littlewood properties}
A Banach space $X$ satisfies the  $\UMD$-condition (unconditional martingale differences) if and only if the Hilbert transform extends to a bounded operator on $L^p(\R;X)$ for one (equivalently all) $p\in (1,\infty)$. We list the following relevant properties of $\UMD$ spaces, see for instance \cite[Chapters~4 \& 5]{HNVW16}.
\begin{enumerate}[label=\normalfont(\roman*)]
\item Hilbert spaces are $\UMD$ Banach spaces.
  \item If $p\in(1,\infty)$, $(S,\Sigma,\mu)$ is a $\sigma$-finite measure space and $X$ is a $\UMD$ Banach space, then $L^p(S;X)$ is a $\UMD$ Banach space.
  \item $\UMD$ Banach spaces are reflexive.
\end{enumerate}

Now let $X$ be a Banach lattice and $\mc{I}$ be a finite collection of intervals. For
$f \in L^1_{\loc}(\R;X)$ we define the \emph{lattice Hardy--Littlewood maximal operator} by
\[
    \mc{M}_{\mc{I}}f(t)
    :=
    \sup_{I \in \mc{I}}\, \ip{\abs{f}}_I \ind_I(t),
    \qquad t\in\R,
\]
where the modulus and supremum are taken in the lattice sense. Note that we take  $\mc{I}$ to be a finite collection to avoid technicalities.

\begin{definition}
We say that a Banach lattice $X$ has the \emph{Hardy--Littlewood property} if for some $p\in(1,\infty)$ we have
\[
    [X]_{\mc{M}_p}:=\sup_{\mc{I}}\,\nrm{\mc{M}_{\mc{I}}}_{L^p(\R;X)\to L^p(\R;X)}<\infty,
\]
where the supremum is taken over all finite collections of intervals $\mc{I}$.
\end{definition}
The Fefferman--Stein vector-valued maximal inequality \cite{FS71}  can be reinterpreted as $\ell^q$ having the Hardy--Littlewood property for $q \in (1,\infty]$. Furthermore, every Banach lattice with the $\UMD$ property has the Hardy--Littlewood property \cite{Bo84,Ru86}. 

The Hardy--Littlewood property is independent of $p \in (1,\infty)$ with
\begin{equation}\label{HL:p-indepHL}
[X]_{\mc{M}_p} \eqsim_{p,q} [X]_{\mc{M}_q}, \qquad p,q \in (1,\infty),
\end{equation}
and implies  similar estimates in $\R^d$ for $d \geq 1$, see \cite{GMT93}. Moreover, under mild further geometric properties of $X$ to ensure well-definedness, it implies  the boundedness of 
\[
    \mc{M}f(t) :=
    \sup_{I}\, \ip{\abs{f}}_I \ind_I(t),
    \qquad t\in\R,
\]
where the supremum is taken over all intervals in $\R$ (or cubes or balls in $\R^d$ for $d\geq 1$). For Muckenhoupt weighted estimates we refer to \cite{GMT93, HL19}.

In the definition of $\mc{M}f(t)$, the averaging intervals contain $t$. We now consider averages over intervals $t+I=[t+a,t+b)$ to the right of $t$, where $I=[a,b)\subseteq\R_+$. If
$\frac{b}{b-a}\leq\rho$, we have
\[
    \ip{\abs{f}}_{t+I}
    \leq \tfrac{b}{b-a}\ip{\abs{f}}_{[t,t+b)}
    \leq \rho\ip{\abs{f}}_{[t,t+b)}.
\]
The novelty of the following result is that an upper $q$-estimate for $X$
with $q>1$ yields the sublinear dependence
$\br{\rho\log(\ee+\rho)}^{1/q}$. In Appendix~\ref{app:maximalineq} we prove this result by adapting
the argument for dilated averaging operators in
\cite[Proposition~3.5]{HNP08}.

\begin{theorem}\label{thm:dilatedlatticemaximal}
Let $X$ be a Banach lattice with the Hardy--Littlewood property
and assume that $X$ satisfies an upper $q$-estimate for some
$q\in(1,\infty)$. Let $p\in (q,\infty)$ and $w\in A_{p/q}(\R)$.
Let $\rho\geq1$ and let $\mc I$ be a finite collection of intervals
$I=[a,b)\subseteq\R_+$ such that $\frac{b}{b-a}\leq\rho$.
Then
\[
    \nrmb{t\mapsto \sup_{I\in\mc I}\, \ip{\abs{f}}_{t+I}}
        _{L^p(\R,w;X)}
    \lesssim_{p,q,X}
    \br{\rho\log(\ee+\rho)}^{1/q} [w]_{A_{p/q}(\R)}^{1/q}
    [X]_{\mc M_p}\nrm{f}_{L^p(\R,w;X)}.
\]
The implicit constant depends on $X$ only through its upper
$q$-estimate constant. 
\end{theorem}

\subsection{\texorpdfstring{$\ga$}{gamma}-radonifying operators}\label{subsec:gam-radon}
We recall the definition and some basic
properties of $\ga$-radonifying operators. For a more detailed exposition, we refer to \cite[Chapter 9]{HNVW17}.

Let $X$ be a Banach space and let $H$ be a Hilbert space. For $x\in X$ and $e\in H$ we denote by $e \otimes x$ the rank-one operator from $H$ to $X$ given by $h\mapsto \langle h,e \rangle x$. Let $e_1, \dots, e_N\in H$ be orthonormal and let $x_1, \dots, x_N\in X$ for some fixed $N\geq1$. The \emph{$\ga$-radonifying norm} of a finite-rank operator of the form $T=\sum_{n=1}^N e_n\otimes x_n$ is defined as
\begin{equation*}
    \|T\|_{\ga(H,X)}:= \big\|\sum_{n=1}^N \ga_n x_n\big\|_{L^2(\Omega;X)},
\end{equation*}
where $(\ga_n)_{n=1}^N$ is a Gaussian sequence on a probability space $(\Omega, \mathbf{P})$. The completion
of all finite rank operators from $H$ into $X$ with respect to $\|\cdot\|_{\ga(H,X)}$ is denoted
by $\ga(H,X)$. 

We note that $\ga(H,X)\hookrightarrow \mc{L}(H,X)$ and that $\ga(H,X)$ is an operator ideal.
If $X$ is another Hilbert space, then $\ga(H,X)$ coincides with the
space of Hilbert--Schmidt operators $\mathcal{L}_2(H,X)$. Furthermore, if $X=L^q(S)$ for some $q\in[1,\infty)$, then \begin{equation}\label{eq:squarefungamma}
    \ga(H,L^q(S))= L^q(S;H^*).
\end{equation}

For a measure space $(S,\mu)$ we define $\ga(S;H,X):=\ga(L^2(S;H),X)$ and, in particular, $\ga(S;X):=\ga(L^2(S),X)$. Any strongly measurable $f : S \to X$ with $\langle f, x^*\rangle\in L^2(S)$ for all $x^*\in X^*$ defines a bounded linear operator $T_f: L^2(S)\to X$ by
\begin{equation*}
    T_f\varphi:= \int_S f\varphi \dd \mu, \qquad \varphi\in L^2(S),
\end{equation*}
where the integral is defined in the Pettis sense, see \cite[Theorem 1.2.37]{HNVW16}. If $T_f\in \ga(S;X)$, then $f$ is a representation for $T_f$ and we write $f\in \ga(S;X)$. The operators $T \in \gamma(S;X)$ that are representable by a function are dense in $\gamma(S;X)$.

By the ideal property of $\ga$-radonifying operators, every bounded operator
$U \in \mc{L}(L^2(S))$ induces a bounded operator on
$\ga(S;X)$ of norm at most $\nrm{U}_{L^2(S) \to L^2(S)}$. For example, taking $U$ to
be multiplication by $m\in L^\infty(S)$ gives for all $f \in \ga(S;X)$
\begin{equation}\label{eq:gamma-multiplier}
    \nrm{mf}_{\ga(S;X)}
    \leq \nrm{m}_{L^\infty(S)}\nrm{f}_{\ga(S;X)}.
\end{equation}

\section{The \texorpdfstring{$\gamma$}{gamma}-averaging condition}\label{sec:gammaav}
In this section, we introduce and study the $\gamma$-averaging condition $\SA_p$, as has been considered before in \cite{LNVW26,NVW12,NVW15}. This condition isolates the geometry of the underlying Banach space needed to estimate singular (stochastic) integral operators later in the paper. 

In Subsection \ref{subsec:SA_selfimprovement}, we introduce the $\SA_p$-condition and establish some properties. Finally, in Subsection \ref{subsec:SA_examples} we  discuss Banach spaces that satisfy the $\SA_p$-condition. 

\subsection{The \texorpdfstring{$\SA_p$}{Sp}-condition and its properties}\label{subsec:SA_selfimprovement} 
Let $p\in [1,\infty)$ and let $X$ be a Banach space.  We recall that functions on $\R_+$ are implicitly extended by zero to $\R$ whenever needed.
For a non-zero kernel $k\in L^2(\R_+)$ and a strongly measurable function
$f\colon\R_+\to X$ we define
\[
    A_kf(t):=\brb{s\mapsto k(t-s)f(s)},\qquad t\in\R_+.
\]
We note that $A_k$ defines a bounded operator
from $L^p(\R_+;X)$ to $L^p(\R_+;\gamma(\R_+;X))$ if and only if
$p\in[2,\infty)$ and $X$ has type $2$, cf. \cite[Proposition 5.1]{NVW15} and \cite[Proposition 4.10]{LNVW26}.

For an interval $I\subseteq\R_+$  with $0<\abs{I}<\infty$ we define $k_I:=|I|^{-1/2}\ind_{I}$ and set
\[
  A_If(t) :=A_{k_I}f(t)=  \brb{s \mapsto |I|^{-1/2}\ind_{I}(t-s)f(s)}, \qquad t\in \R_+.
\]  
Moreover, for $r>0$ set $A_{r}:= A_{[0,r)}$ and $A_0:=0$. 

\begin{definition}[The $\gamma$-averaging condition]\label{def:gamma_avg}
    Let $p\in [2,\infty)$ and let $X$ be a Banach space.
We say that $X$ satisfies the \emph{$\SA_{p}$-condition} if
\begin{equation*}
    [X]_{\SA_{p}}:= \mc{R}\big(\big\{A_{r}: r>0\big\}\big)<\infty,
\end{equation*}
where the $A_r$ are considered as operators from $L^p(\R_+;X)$ to $L^p(\R_+;\gamma(\R_+;X))$.
\end{definition}

Since $\mc{R}$-boundedness implies uniform boundedness, the $\SA_p$-condition implies that $X$ has type $2$. Moreover, the $\SA_p$-condition is invariant
under isomorphisms and passes to closed subspaces.   Furthermore, the $\SA_2$-condition characterises Hilbert spaces, as was shown in \cite[Proposition 4.10]{LNVW26}. For convenience of the reader, we include a short proof of this result.

\begin{proposition}\label{prop:SA2}
    Let $X$ be a Banach space. Then $X$ satisfies the $\SA_2$-condition if and only if $X$ is isomorphic to a Hilbert space.
\end{proposition}

\begin{proof} 
If $X$ is isomorphic to a Hilbert space, $\mc{R}$-boundedness is equivalent to uniform boundedness, and thus $X$ satisfies the $\SA_2$-condition by \cite[Proposition 5.1]{NVW15}. For the converse, we have already noted that $X$ has type $2$. We will show that $X$ has cotype $2$.
Let $x_1,\ldots,x_N\in X$ and set $f_n:=\ind_{[0,1]}x_n$. For
$t\in[2^{n-1},2^n)$, we have
\[
    A_{2^n}f_n(t)
    =
    \brb{s\mapsto 2^{-n/2}\ind_{[0,1]}(s)x_n},
\]
and hence
\[
  \nrm{A_{2^n}f_n(t)}_{\gamma(\R_+;X)}^2= 2^{-n}\nrm{x_n}_X^2.    
\]
Let
$(\varepsilon_n)_{n=1}^N$ be a Rademacher sequence. By Kahane's contraction principle \eqref{eq:kahane-contraction} and the disjointness of the intervals $[2^{n-1},2^n)$, we have
\begin{align*}
    \frac12\sum_{n=1}^N\nrm{x_n}_X^2 &=
    \sum_{n=1}^N\int_{2^{n-1}}^{2^n}
        \nrm{A_{2^n}f_n(t)}_{\gamma(\R_+;X)}^2\dd t\\&\leq
\sum_{n=1}^N\int_{2^{n-1}}^{2^n}
\E\nrmB{\sum_{m=1}^N\eps_mA_{2^m}f_m(t)}_{\gamma(\R_+;X)}^2\dd t\\
    &\leq
    \E\nrmB{\sum_{m=1}^N\eps_m A_{2^m}f_m}
        _{L^2(\R_+;\gamma(\R_+;X))}^2\\
    &\leq
    [X]_{\SA_2}^2
    \E\nrmB{\sum_{m=1}^N\eps_m f_m}_{L^2(\R_+;X)}^2=
    [X]_{\SA_2}^2
    \E\nrmB{\sum_{m=1}^N\eps_m x_m}_X^2,
\end{align*}
so $X$ has cotype $2$.
By Kwapie\'n's theorem
\cite[Theorem~7.3.1]{HNVW17}, $X$ is isomorphic to a Hilbert space.
\end{proof}

For $p\in(2,\infty)$ we will characterise the $\SA_p$-condition
in terms of uniform bounds for the Hardy--Littlewood maximal
operator on a family of finite-dimensional Banach lattices.
In particular, this will imply that the $\SA_p$-condition is
independent of $p$ in this range. Together with
Theorem~\ref{thm:dilatedlatticemaximal}, this characterisation
also yields weighted $R$-bounds for families of $\gamma$-averaging
operators associated with pairwise disjoint intervals. These bounds
will allow us to treat kernels with low regularity in our main
theorem on singular stochastic integral operators in
Section~\ref{sec:mainthm}.

To see how these lattices arise, suppose that $X$ has type~$2$.
Then $X$ has finite cotype,
so we may equivalently use Gaussian sums to test the
$R$-boundedness of $\cbrace{A_r:r>0}$. Fixing the vectors
in such a Gaussian sum and varying their scalar coefficients
leads to the following definition.

\begin{definition}\label{def:Ex}
Let $X$ be a Banach space and let $\mbs{x} = (x_n)_{n=1}^N \in X^N$ with $x_n \neq 0$ for $1\leq n\leq N$.
Define $E_{\mbs{x}}$ as $\R^N$ equipped with the norm 
\[
    \nrm{\mbs{a}}_{E_{\mbs{x}}}
    :=
    \brB{\E \nrmB{\sum_{n=1}^N\ga_n{a_n}\,x_n}_X^2}^{\frac12}, \qquad  \mbs{a}=(a_1,\dots, a_N) \in \R^N,
\]
where $(\ga_n)_{n=1}^N$ is a Gaussian sequence. Then $E_{\mbs{x}}$ is a Banach space. 
\end{definition} 
Throughout this section, zero entries in vectors $\mbs{x} \in X^N$ are omitted.
Suppose that for $\mbs{a},\mbs{b} \in \R^N$ we have
$\abs{a_n}\leq\abs{b_n}$ for $1\leq n\leq N$.  Then  Kahane's contraction
principle \eqref{eq:kahane-contraction} yields
\[
    \nrm{\mbs{a}}_{E_{\mbs{x}}}
    =
    \brB{\E\nrmB{\sum_{n=1}^N\ga_n{a_n}x_n}_X^2}^{1/2}
    \leq
    \brB{\E\nrmB{\sum_{n=1}^N\ga_n{b_n}x_n}_X^2}^{1/2}
    =
    \nrm{\mbs{b}}_{E_{\mbs{x}}},
\]
so $E_{\mbs{x}}$ is a finite-dimensional Banach lattice with
respect to the coordinatewise order.

Next, we show how geometric properties of $X$ transfer to $E_{\mbs{x}}$.

\begin{lemma}\label{lem:coefficient-lattices}
Let $X$ be a Banach space with type $2$ and cotype $q\in[2,\infty)$
and let $\mbs{x} \in X^N$. Then $E_{\mbs{x}}$ is a $2$-convex Banach lattice and has a lower
$q$-estimate, with constants independent of $\mbs{x}$. 
\end{lemma}

\begin{proof}
Let $\mbs{a}^1,\ldots,\mbs{a}^M\in E_{\mbs{x}}$ and let $(\ga_{mn})_{m,n=1}^{M,N}$ be a Gaussian sequence. Using Lemma \ref{lem:gaussian-sums} and Gaussian type $2$ (see \cite[Proposition~7.1.16]{HNVW17}), we have 
\begin{align*}
    \nrmB{\brB{\brb{\sum_{m=1}^M\abs{a^m_n}^2}^{1/2}}_{n=1}^N}_{E_{\mbs{x}}}
    &=
    \brB{\E\nrmb{\sum_{m=1}^M\sum_{n=1}^N
        \ga_{mn}a_n^m x_n}_X^2}^{1/2} \\
    &\lesssim_X
    \brB{\sum_{m=1}^M
        \E\nrmb{\sum_{n=1}^N\ga_{mn}a_n^m x_n}_X^2}^{1/2} =
    \brB{\sum_{m=1}^M\nrm{\mbs{a}^m}_{E_{\mbs{x}}}^2}^{1/2},
\end{align*}
so $E_{\mbs{x}}$ is $2$-convex.

Now assume that $\mbs{a}^1,\ldots,\mbs{a}^M$ are pairwise disjoint, i.e., for every $n$ there is at most one $m$ such that $a_n^m \neq 0$. Let $(\gamma_n)_{n=1}^N$ be a Gaussian sequence and $(\varepsilon_m)_{m=1}^M$ a Rademacher sequence. Using that $q\geq 2$, the cotype $q$  of $X$, and the Kahane--Khintchine
inequalities \eqref{eq:Kahane}, we have
\begin{align*}
    \brB{\sum_{m=1}^M\nrm{\mbs{a}^m}_{E_{\mbs{x}}}^q}^{1/q}
    &\leq
    \brB{\E_\gamma
        \brB{\sum_{m=1}^M
        \nrmb{\sum_{n=1}^N\ga_n a_n^m x_n}_X^q}^{2/q}}^{1/2}
    \\
    &\lesssim_{q,X}
    \brB{\E_\gamma\E_\eps
        \nrmb{\sum_{m=1}^M\sum_{n=1}^N
        \eps_m\ga_n a_n^m x_n}_X^2}^{1/2}\\
        &=
    \brB{\E_\gamma
        \nrmb{\sum_{n=1}^N\ga_n
        \sum_{m=1}^M\abs{a_n^m}x_n}_X^2}^{1/2}=
    \nrmB{\brb{\sum_{m=1}^M\abs{a^m_n}}_{n=1}^N}_{E_{\mbs{x}}},
\end{align*}
using the disjointness of the $\mbs{a}^1,\ldots,\mbs{a}^M$ in the penultimate identity. Hence, $E_{\mbs{x}}$ has a lower $q$-estimate.
\end{proof}

For a Banach space $X$ with type $2$ and $\mbs{x} \in X^N$, Lemma \ref{lem:coefficient-lattices} shows, in particular, that the $2$-concavification $E_{\mbs{x}}^2$ is a Banach lattice and, by \eqref{eq:Xpnorm}, we have
\[
    \nrm{\mbs{a}}_{E_{\mbs{x}}^2}
    \eqsim_X
    \nrmB{\brb{\abs{a_n}^{1/2}}_{n=1}^N}_{E_{\mbs{x}}}^2,\qquad \mbs{a} \in \R^N,
\]
where the equivalence constants are uniform in $\mbs{x}$. 

\medskip

We will show that for $p\in(2,\infty)$ and $X$ of type~$2$,
the $\SA_p$-condition is equivalent to the Hardy--Littlewood
property of $(E_{\mbs{x}}^2)^*$, uniformly in $N$ and
$\mbs{x}\in X^N$. To pass from Gaussian sums in $\ga(\R;X)$
to estimates in $E_{\mbs{x}}$, we use the following lemma.

\begin{lemma}\label{lem:coefficient-gamma}
Let $X$ be a Banach space and let
$\mbs{x}\in X^N$.
For every $(f_n)_{n=1}^N\in L^2(\R)^N$, we have
\[
    \nrmB{\brb{\nrm{f_n}_{L^2(\R)}}_{n=1}^N}_{E_{\mbs{x}}}
    \leq
    \frac{1}{\E\abs{\ga_1}}
    \brB{\E\nrmB{\sum_{n=1}^N\ga_n f_n x_n}
        _{\gamma(\R;X)}^2}^{1/2},
\]
where $(\ga_n)_{n=1}^N$ is a Gaussian sequence.
\end{lemma}

\begin{proof}
Write
$f_n=\sum_{m=1}^M a_{mn}e_m$, where $(e_m)_{m=1}^M$
is an orthonormal basis of $\spn\cbrace{f_1,\ldots,f_N}$.
Let $(\gamma_n)_{n=1}^N$ and $(\gamma_m')_{m=1}^M$
be independent Gaussian sequences.
Then we have, using the symmetry of the Gaussians and
Jensen's inequality, that  
\begin{align*}
    \E\Big\|\sum_{n=1}^N\gamma_n f_n x_n
    \Big\|_{\gamma(\R;X)}^2
    &= \E\E'\Big\|\sum_{m=1}^M\gamma_m'
    \sum_{n=1}^N\gamma_n a_{mn}x_n\Big\|_X^2\\
    &\geq \E\Big\|\sum_{n=1}^N\gamma_n
    \E'\Big|\sum_{m=1}^M\gamma_m'a_{mn}\Big|x_n\Big\|_X^2 \\&= (\E|\gamma_1|)^2\,
    \E\Big\|\sum_{n=1}^N\gamma_n\|f_n\|_{L^2(\R)}\,x_n\Big\|_X^2 = (\E|\gamma_1|)^2\,
\nrmb{\brb{\nrm{f_n}_{L^2(\R)}}_{n=1}^N}_{E_{\mbs{x}}}^2,
\end{align*}
finishing the proof.
\end{proof}

We now relate the $R$-boundedness of a finite family of operators
$\cbrace{A_k:k\in\mc K}$ to a maximal estimate on
$(E_{\mbs{x}}^2)^*$. In view of the $\SA_p$-condition, we will be mainly
interested in families $\cbrace{A_I:I\in\mc I}$ associated
with finite collections of intervals $\mc I$.

To this end, for $k\in L^2(\R_+)$ and a
strongly measurable function $f\colon\R_+\to X$ we set
\[
    B_k f(t):=\int_0^\infty \abs{k(s)}^2 f(t+s)\dd s,
    \qquad t\in\R_+,
\]
whenever the integral exists. Note that for an interval
$I\subseteq\R_+$ we have $B_{k_I}f(t)=\ip{f}_{t+I}$.

\begin{proposition}\label{prop:coefficient-maximal}
Let $X$ be a Banach space with type $2$, let $p\in(2,\infty)$, let $w\colon \R_+ \to \R_+$ be a
weight and let $\mc{K}\subseteq L^2(\R_+)$ be finite. Consider the following statements.
\begin{enumerate}[label=\normalfont(\roman*)]
    \item \label{it:Spequiv1} The family of operators
    $A_k\colon L^p(\R_+,w;X)\to L^p(\R_+,w;\gamma(\R_+;X))$
    for $k\in\mc{K}$ is $R$-bounded with $R$-constant $C_{\mathrm{(i)}}$.
    \item \label{it:Spequiv2} There exists a constant $C>0$ such that
\[
    \nrmb{\sup_{k\in\mc{K}}\, B_k(\abs{f})}
        _{L^{(p/2)'}(\R_+,w^{-\frac{2}{p-2}};(E_{\mbs{x}}^2)^*)}
    \leq C\,
    \nrm{f}_{L^{(p/2)'}(\R_+,w^{-\frac{2}{p-2}};(E_{\mbs{x}}^2)^*)}
\]
    for all $N\geq1$, $\mbs{x}\in X^N$ and
    $f\in L^{(p/2)'}(\R_+,w^{-\frac{2}{p-2}};(E_{\mbs{x}}^2)^*)$.
    The least admissible constant is denoted by $C_{\mathrm{(ii)}}$.
\end{enumerate}
Then \ref{it:Spequiv1} implies \ref{it:Spequiv2} with
$C_{\mathrm{(ii)}} \lesssim_{p,X} C_{\mathrm{(i)}}^2$.
If the kernels in $\mc{K}$ are pairwise disjointly supported, then
\ref{it:Spequiv2} implies \ref{it:Spequiv1} with
$C_{\mathrm{(i)}}^2\lesssim_{p,X}C_{\mathrm{(ii)}}$.
\end{proposition}
\begin{proof}  
Write $\mc{K}=\cbrace{k_1,\ldots,k_M}$.
Since the formal adjoint of $B_k$ is given by
\[
    B_k^*g(t)=\int_0^\infty \abs{k(s)}^2g(t-s)\dd s,
\]
by duality \ref{it:Spequiv2} is equivalent to
\begin{equation}\label{eq:equivtarget}
    \nrmB{\sum_{m=1}^M B_{k_m}^*g^m}
        _{L^{p/2}(\R_+,w;E_{\mbs{x}}^2)}
    \leq C_{\mathrm{(ii)}}\,
    \nrmB{\sum_{m=1}^M g^m}
        _{L^{p/2}(\R_+,w;E_{\mbs{x}}^2)}
\end{equation}
for all $N\geq1$, $\mbs{x}\in X^N$ and positive
$g^1,\ldots,g^M\in L^{p/2}(\R_+,w;E_{\mbs{x}}^2)$.

Suppose first that \ref{it:Spequiv1} holds and let $N\geq1$ and $\mbs{x}\in X^N$. By monotone convergence it suffices to prove \eqref{eq:equivtarget} for
positive simple functions $g^1,\ldots,g^M$ of bounded support.
Let $(\ga_{mn})_{m,n=1}^{M,N}$ and $(\ga_n)_{n=1}^N$ be Gaussian
sequences.
For a.e. $t\in\R_+$, since
\[
    \nrmb{A_{k_m}(\sqrt{g_n^m})(t)}_{L^2(\R_+)}^2
    =
    B_{k_m}^*g_n^m(t),
\]
applying Lemma \ref{lem:coefficient-gamma} to the $N\cdot M$
functions $(A_{k_m}(\sqrt{g_n^m})(t))_{m,n=1}^{M,N}$ and the
sequence $(y_{mn})_{m,n=1}^{M,N}$ given by $y_{mn}=x_n$ yields
\[
    \E_\ga\nrmB{\sum_{m=1}^M\sum_{n=1}^N
        \ga_{mn}	\sqrt{B_{k_m}^*g_n^m(t)}x_n}_X^2
    \lesssim
    \E_\ga\nrmB{\sum_{m=1}^M\sum_{n=1}^N
        \ga_{mn}A_{k_m}(\sqrt{g_n^m}\,x_n)(t)}
        _{\gamma(\R_+;X)}^2.
\]
Using consecutively \eqref{eq:Xpnorm},
Lemma \ref{lem:gaussian-sums}, the preceding estimate,
the $R$- and thus $\gamma$-boundedness in \ref{it:Spequiv1},
the Kahane--Khintchine inequalities \eqref{eq:Kahane}, and finally
Lemma \ref{lem:gaussian-sums} and \eqref{eq:Xpnorm}
once more, we obtain
\begin{align*}
    \nrmB{\sum_{m=1}^MB_{k_m}^*g^m}
        _{L^{p/2}(\R_+,w;E_{\mbs{x}}^2)}
    &\eqsim_X
    \nrmB{\E_\ga\nrmB{\sum_{n=1}^N
        \ga_n\brB{\sum_{m=1}^M
        B_{k_m}^*g_n^m}^{1/2}x_n}_X^2}
        _{L^{p/2}(\R_+,w)}\\
    &=
    \nrmB{\E_\ga\nrmB{\sum_{m=1}^M\sum_{n=1}^N
        \ga_{mn}\sqrt{B_{k_m}^*g_n^m}x_n}_X^2}
        _{L^{p/2}(\R_+,w)}\\
    &\lesssim
    \E_\ga\nrmB{\sum_{m=1}^M\sum_{n=1}^N
        \ga_{mn}A_{k_m}(\sqrt{g_n^m}\,x_n)}
        _{L^p(\R_+,w;\gamma(\R_+;X))}^2\\
    &\leq
    C_{\mathrm{(i)}}^2\,
    \E_\ga\nrmB{\sum_{m=1}^M\sum_{n=1}^N
        \ga_{mn}\sqrt{g_n^m}\,x_n}
        _{L^p(\R_+,w;X)}^2\\
    &\eqsim_p
    C_{\mathrm{(i)}}^2\,
    \nrmB{\E_\ga\nrmB{\sum_{m=1}^M\sum_{n=1}^N
        \ga_{mn}\sqrt{g_n^m}\,x_n}_X^2}
        _{L^{p/2}(\R_+,w)}\\
    &\eqsim_X
    C_{\mathrm{(i)}}^2\,
    \nrmB{\sum_{m=1}^M g^m}
        _{L^{p/2}(\R_+,w;E_{\mbs{x}}^2)}.
\end{align*}
This proves \ref{it:Spequiv2} with
$C_{\mathrm{(ii)}}\lesssim_{p,X}C_{\mathrm{(i)}}^2$.

Conversely, suppose that \ref{it:Spequiv2} holds and assume that the
kernels in $\mc{K}$ are pairwise disjointly supported.
Since $X$ has type $2$, it has finite cotype (see
\cite[Theorem~7.1.14]{HNVW17}), so \eqref{eq:compare_eps_gam} holds.
Let $f_1,\ldots,f_M$ be interval step functions on a common
finite family of pairwise disjoint intervals in $\R_+$, i.e.
\[
    f_m=\sum_{n=1}^N\ind_{J_n}x_{mn},
    \qquad 1\leq m\leq M,
\]
with $J_n\subseteq\R_+$ and $0\neq x_{mn}\in X$.
Set $\mbs{x}=(x_{mn})_{m,n=1}^{M,N}$.
Let $(\eps_m)_{m=1}^M$ and $(\eps_{mn})_{m,n=1}^{M,N}$ be independent
Rademacher sequences and let $(\ga_{mn})_{m,n=1}^{M,N}$ be
an independent Gaussian sequence.
For fixed $t\in\R_+$, the functions
$\brb{k_m(t-\cdot)\ind_{J_n}}_{m,n=1}^{M,N}$ are pairwise
disjointly supported and therefore
\begin{align*}
    \nrmB{\sum_{m=1}^M\eps_m A_{k_m}f_m(t)}
        _{\gamma(\R_+;X)}^2
    &=
    \E_\ga\nrmB{\sum_{m=1}^M\sum_{n=1}^N
        \ga_{mn}\eps_m
        \sqrt{B_{k_m}^*\ind_{J_n}(t)}x_{mn}}_X^2\\
    &=
    \E_\ga\nrmB{\sum_{m=1}^M\sum_{n=1}^N
        \ga_{mn}
        \sqrt{B_{k_m}^*\ind_{J_n}(t)}x_{mn}}_X^2
    =
    \nrmB{\brb{\sqrt{B_{k_m}^*\ind_{J_n}(t)}}
        _{m,n=1}^{M,N}}_{E_{\mbs{x}}}^2.
\end{align*}
Let $g^m$ be equal to $\ind_{J_n}$ in coordinate $(m,n)$ and zero
in the other coordinates.
Using consecutively the preceding identity and \eqref{eq:Xpnorm},
\eqref{eq:equivtarget}, \eqref{eq:Xpnorm} and \eqref{eq:compare_eps_gam}, the disjointness of the $J_n$
and the definition of the $f_m$, and finally the
Kahane--Khintchine inequalities \eqref{eq:Kahane}, we obtain
\begin{align*}
    \E_\eps\nrmB{\sum_{m=1}^M\eps_m A_{k_m}f_m}
        _{L^p(\R_+,w;\gamma(\R_+;X))}^2
    &\eqsim_X
    \nrmB{\sum_{m=1}^MB_{k_m}^*g^m}
        _{L^{p/2}(\R_+,w;E_{\mbs{x}}^2)}\\
    &\leq
    C_{\mathrm{(ii)}}\,
    \nrmB{\sum_{m=1}^M g^m}
        _{L^{p/2}(\R_+,w;E_{\mbs{x}}^2)}\\
    &\eqsim_X
    C_{\mathrm{(ii)}}\,
    \nrmB{\E_\eps\nrmB{\sum_{m=1}^M\sum_{n=1}^N
        \eps_{mn}\ind_{J_n}x_{mn}}_X^2}
        _{L^{p/2}(\R_+,w)}\\
    &= C_{\mathrm{(ii)}}\,
    \nrmB{\E_\eps\nrmB{\sum_{m=1}^M\eps_m f_m}_X^2}
        _{L^{p/2}(\R_+,w)}\\
    &\eqsim_p
    C_{\mathrm{(ii)}}\,
    \E_\eps\nrmB{\sum_{m=1}^M\eps_m f_m}
        _{L^p(\R_+,w;X)}^2.
\end{align*}
Since interval step functions are dense in $L^p(\R_+,w;X)$ and distinct operators
suffice for testing an $R$-bound by
\cite[Proposition~8.1.5]{HNVW17}, this proves \ref{it:Spequiv1} with
$C_{\mathrm{(i)}}^2\lesssim_{p,X}C_{\mathrm{(ii)}}$.
\end{proof}

We can now prove the announced characterisation of the $\SA_p$-condition.
For $I=[0,r)$ we have $B_{k_I}f(t)=\ip{f}_{(t,t+r)}$, so the first
implication in Proposition~\ref{prop:coefficient-maximal} yields
a maximal estimate for forward averages. The reverse implication
requires the kernels to have pairwise disjoint supports. Since
the intervals $[0,r)$ are nested, we will decompose them into
dyadic subintervals.

\begin{theorem}\label{thm:coefficient-maximal}
Let $p\in(2,\infty)$ and let $X$ be a Banach space with type $2$. Then 
$X$ satisfies the $\SA_{p}$-condition if and only if
$(E_{\mbs{x}}^2)^*$ has the Hardy--Littlewood property uniformly for all $\mbs{x}\in X^N$ with
\[
     [X]_{\SA_{p}}^2 \eqsim_{p,X} \sup_{N\geq1}\sup_{\mbs{x}\in X^N}
    [(E_{\mbs{x}}^2)^*]_{\mc{M}_p}.
\]
\end{theorem}

\begin{proof}
Suppose first that $X$ satisfies the $\SA_p$-condition and fix
$N\geq1$ and $\mbs{x}\in X^N$.
Applying Proposition \ref{prop:coefficient-maximal} to the intervals $[0,r_m)$,
$1\leq m\leq M$, gives
\[
    \nrmb{\sup_{m=1,\ldots,M}\ip{\abs{f}}_{(\cdot,\cdot+r_m)}}
        _{L^{(p/2)'}(\R_+;(E_{\mbs{x}}^2)^*)}
    \lesssim_{p,X}
    [X]_{\SA_p}^2
    \nrm{f}_{L^{(p/2)'}(\R_+;(E_{\mbs{x}}^2)^*)}
\]
for all $r_1,\ldots,r_M>0$ and $f\in L^{(p/2)'}(\R_+;(E_{\mbs{x}}^2)^*)$. By translating a compactly supported $f$ sufficiently
far to the right, both its support and the supports of these
averages lie in $\R_+$. Thus, by density, the same estimate holds on $\R$. Reflection gives the same estimate for
the backward averages $\ip{|f|}_{(\cdot-r_m,\cdot)}$.

Now let $\mc{I}=\cbrace{I_1,\ldots,I_M}$ be a finite collection
of intervals in $\R$ and set $r_m=|I_m|$.
Since $I_m\subseteq(t-r_m,t+r_m)$ whenever $t\in I_m$, we have
\[
    \sup_{m=1,\ldots,M}\ip{\abs{f}}_{I_m}\ind_{I_m}(t)
    \leq
    \sup_{m=1,\ldots,M}\ip{\abs{f}}_{(t-r_m,t)}
    +
    \sup_{m=1,\ldots,M}\ip{\abs{f}}_{(t,t+r_m)},
\]
and therefore
\[
    [(E_{\mbs{x}}^2)^*]_{\mc{M}_{(p/2)'}}
    \lesssim_{p,X}[X]_{\SA_p}^2.
\]
Taking the supremum over $N$ and $\mbs{x}$ and using
\eqref{HL:p-indepHL} proves the first implication.

\medskip

Conversely, suppose that $(E_{\mbs{x}}^2)^*$ has the Hardy--Littlewood property uniformly for all $\mbs{x}\in X^N$. 
Since $X$ has type $2$, we may choose a finite cotype exponent
$q>p$ by \cite[Theorem~7.1.14]{HNVW17}.
By Lemma \ref{lem:coefficient-lattices}, $E_{\mbs{x}}^2$ has a lower
$q/2$-estimate and thus $(E_{\mbs{x}}^2)^*$ has an upper $(q/2)'$-estimate,
uniformly in $\mbs{x}$.

For $k\geq0$, let $\mc{I}_k$ be the collection obtained by
dividing the intervals $[2^j,2^{j+1})$, for $j\in\Z$, into
$2^k$ equal pieces. The intervals in $\mc{I}_k$ are pairwise
disjoint, and
\[
    2^k\leq\tfrac{b}{b-a}\leq2^{k+1},
    \qquad [a,b)\in\mc{I}_k.
\]
Set
\[
    C:=\sup_{N\geq1}\sup_{\mbs{x}\in X^N}
        [(E_{\mbs{x}}^2)^*]_{\mc M_p}.
\]
Since $(q/2)'<(p/2)'$, we may apply
Theorem \ref{thm:dilatedlatticemaximal} with $\rho=2^{k+1}$ and
$w=1$ to increasing  finite subcollections of $\mc I_k$, extending functions
on $\R_+$ by zero. By \eqref{HL:p-indepHL}, this gives
\[
    C_{\mathrm{(ii)}}\lesssim_{p,X}
    \brb{(k+1)2^k}^{1-\frac2q}C
\]
in Proposition \ref{prop:coefficient-maximal}. As the intervals in
$\mc I_k$ are pairwise disjoint, we obtain
\begin{equation}\label{eq:coefficient-partition-Rbound}
    \mc R\br{\cbrace{A_I:I\in\mc I_k}}
    \lesssim_{p,X}
    \brb{(k+1)2^k}^{\frac12-\frac1q}C^{1/2}.
\end{equation}

Finally, fix $r>0$ and choose $m\in\Z$ such that
$2^m\leq r<2^{m+1}$.
Partition $[0,r)$ into the intervals $[2^j,2^{j+1})$,
$j<m$, and the maximal intervals from
$\bigcup_{k\geq1}\mc{I}_k$ contained in $[2^m,r)$.
Writing $\Pi_r$ for this partition, we have
\[
    A_r
    =
    \sum_{I\in\Pi_r}
        \brb{\tfrac{|I|}{r}}^{1/2}A_I=
    \sum_{k=0}^\infty\sum_{I\in\Pi_r\cap \mc{I}_k}
        \brb{\tfrac{|I|}{r}}^{1/2}A_I.
\]
The coefficients corresponding to intervals in $\mc{I}_0$
satisfy
\[
    \sum_{j<m}\br{\tfrac{2^j}{r}}^{1/2}
    \leq
    \sum_{j<m}2^{(j-m)/2}
    \lesssim1.
\]
For each $k\geq1$, by maximality  $\Pi_r$ contains at most one interval
from $\mc{I}_k$. This interval has length $2^{m-k}$, so its
coefficient is at most $2^{-k/2}$. Therefore, by
\cite[Propositions~8.1.21 and~8.1.24]{HNVW17}, we obtain
\[
\begin{aligned}
    [X]_{\SA_p}
&\lesssim
    \sum_{k=0}^\infty
        2^{-k/2}
        \mc{R}\br{\cbrace{A_I:I\in\mc{I}_k}}
    \\&\lesssim_{p,X}
    C^{1/2}
    \sum_{k=0}^\infty
        (k+1)^{\frac12-\frac1q}2^{-k/q}
    \lesssim_{p,X}C^{1/2},
\end{aligned}
\]
finishing the proof.
\end{proof}

As a direct corollary of Theorem \ref{thm:coefficient-maximal}, we see that the $\SA_p$-condition is
independent of $p\in(2,\infty)$. For $\UMD$ Banach spaces, this was previously deduced in
\cite[Corollary 4.8]{LNVW26} from the corresponding result for
exponential kernels in \cite[Theorem 9.1]{LV21}.

\begin{corollary}\label{cor:SA-p-independence}
    Let $X$ be a Banach space with type $2$ and $p_0 \in [2,\infty)$. If $X$ satisfies the $\SA_{p_0}$-condition, then $X$ satisfies the  $\SA_{p}$-condition for all $p \in (2,\infty)$ with
    $$
[X]_{\SA_p} \lesssim_{p,p_0,X} [X]_{\SA_{p_0}}.
    $$
\end{corollary}

\begin{proof}
    If $p_0=2$, then $X$ is isomorphic to a Hilbert space by Proposition \ref{prop:SA2} and therefore $X$ satisfies the $\SA_{p}$-condition for all $p \in [2,\infty)$, see Proposition \ref{prop:SA_Hilbert}. 
    
    If $p_0>2$, by
Theorem  \ref{thm:coefficient-maximal} and the $p$-independence of
the Hardy--Littlewood property in \eqref{HL:p-indepHL}, we have
\[
    [X]_{\SA_p}^2    \lesssim_{p,X}    \sup_{N\geq1}\sup_{\mbs{x}\in X^N}
    [(E_{\mbs{x}}^2)^*]_{\mc{M}_p}
    \lesssim_{p,p_0}
    \sup_{N\geq1}\sup_{\mbs{x}\in X^N}
    [(E_{\mbs{x}}^2)^*]_{\mc{M}_{p_0}}
    \lesssim_{p_0,X}
    [X]_{\SA_{p_0}}^2,
\] 
finishing the proof.
\end{proof}

\medskip

We next extend \eqref{eq:coefficient-partition-Rbound} to
general families of pairwise disjoint intervals and to weights,
using the full strength of Theorem~\ref{thm:dilatedlatticemaximal}.
The dependence on $\rho$ in the following proposition will be
crucial in Section~\ref{sec:mainthm}, where it allows us to treat
kernels with smoothness of order below $\frac12$.

\begin{proposition}\label{prop:coefficient-maximal-weighted}
Let $p \in [2,\infty)$ and let $X$ satisfy the $\SA_{p}$-condition and have cotype $q\in(p,\infty)$. Take 
\[
        w\in A_{p/2}(\R_+)\cap RH_{(q/p)'}(\R_+).
\]
Let $\rho \geq 1$ and let $\mc{I}$ be a pairwise disjoint collection of intervals
$I=[a,b)\subseteq\R_+$ such that $\frac{b}{b-a}\leq \rho$.
Then
\[
    \mc{R}\br{\cbrace{A_I:I\in\mc{I}}}
    \lesssim_{p,q,w,X}
    \br{\rho\log(\ee+\rho)}^{\frac12-\frac1q}
    [X]_{\SA_{p}},
\]
where the $A_I$ are considered as operators from
$L^p(\R_+,w;X)$ to
$L^p(\R_+,w;\gamma(\R_+;X))$. 

In particular, for 
$f_I\in L^p(\R_+,w;X)$ for $I\in\mc I$, and a Gaussian sequence $(\gamma_I)_{I\in \mc{I}}$ we have
\begin{equation*}
    \nrmB{\sum_{I\in\mc I} A_If_I}_{L^p(\R_+,w;\ga(\R_+;X))}
    \lesssim_{p,q,w,X}
    \br{\rho\log(\ee+\rho)}^{\frac12-\frac1q}
    [X]_{\SA_p}
    \brB{\E \nrmB{\sum_{I\in\mc I}\ga_I f_I}^2
        _{L^p(\R_+,w;X)}}^{1/2}.
\end{equation*}
\end{proposition}
\begin{proof}
By approximation, we may assume without loss of generality that $\mc{I}$ is finite. We set $s:=(q/p)'$. We start by proving the first estimate. 

Suppose that $p=2$. By Proposition~\ref{prop:SA2}, it suffices to consider the case
that $X$ is a Hilbert space and thus  $L^2(\R_+;X)=\ga(\R_+;X)$.  For $I=[a,b)\in\mc I$ and a.e. $t>0$
we have by H\"older's inequality
\[
    \ip{w}_{t+I}
    \leq \rho^{1/s}\ip{w^s}_{(t,t+b)}^{1/s}
    \leq [w]_{A_1(\R_+)}[w]_{RH_s(\R_+)} \rho^{1-\frac2q}w(t).
\]
Thus, for $f\in L^2(\R_+,w;X)$,  we obtain
\begin{align*}
    \nrm{A_If}_{L^2(\R_+,w;L^2(\R_+;X))}^2
    &=\frac{1}{\abs{I}}\int_0^\infty\int_0^\infty
        \ind_I(u-t)\nrm{f(t)}_X^2\dd t\,w(u)\dd u\\
    &=\int_0^\infty \ip{w}_{t+I}\nrm{f(t)}_X^2\dd t\\
    &\lesssim_w \rho^{1-\frac2q}\nrm{f}_{L^2(\R_+,w;X)}^2.
\end{align*}
By \eqref{eq:Rbdd_unifbdd}, this proves the first estimate
for $p=2$, even without the logarithmic factor.

Now suppose that $p>2$ and set $r:=\frac{(p/2)'}{(q/2)'}$.
Since $s(r-1)=\frac{2}{p-2}$, we obtain
\begin{align*}
    [w^{-2/(p-2)}]_{A_r(\R_+)}
    &= \sup_{I\subseteq\R_+}
        \ip{w^{-2/(p-2)}}_I \ip{w^s}_I^{r-1} \\
    &\leq [w]_{RH_s(\R_+)}^{2/(p-2)}
        \sup_{I\subseteq\R_+}
        \ip{w^{-2/(p-2)}}_I \ip{w}_I^{2/(p-2)} \\
    &= \brb{[w]_{A_{p/2}(\R_+)}[w]_{RH_s(\R_+)}}^{2/(p-2)}.
\end{align*}
The even extension of $w^{-2/(p-2)}$ belongs to $A_r(\R)$
with comparable $A_r$-characteristic.

Since $X$ satisfies the $\SA_p$-condition, it has type $2$.
By Lemma~\ref{lem:coefficient-lattices}, the lattices
$E_{\mbs{x}}^2$ have a lower $q/2$-estimate and hence their
duals have an upper $(q/2)'$-estimate uniformly in $\mbs{x}$.
 Since $(q/2)'<(p/2)'$,
we may apply Theorem \ref{thm:dilatedlatticemaximal} on $\R_+$.  Thus, for
$\mc K=\cbrace{k_I:I\in\mc I}$, the constant in
\ref{it:Spequiv2} of Proposition~\ref{prop:coefficient-maximal}
satisfies
\[
\begin{aligned}
    C_{\mathrm{(ii)}}
    &\lesssim_{p,q,w,X}
    \br{\rho\log(\ee+\rho)}^{1-\frac2q}
    \sup_{N\geq1}\sup_{\mbs{x}\in X^N}
        [(E_{\mbs{x}}^2)^*]_{\mc M_{(p/2)'}}\\
    &\lesssim_{p,q,w,X}
    \br{\rho\log(\ee+\rho)}^{1-\frac2q}[X]_{\SA_p}^2,
\end{aligned}
\]
where the last estimate follows from \eqref{HL:p-indepHL} and
Theorem \ref{thm:coefficient-maximal}. As the intervals in $\mc I$ are pairwise disjoint,
Proposition~\ref{prop:coefficient-maximal} gives
\[
    \mc R\big(\{A_I:I\in\mc I\}\big)
    \lesssim_{p,X} C_{\mathrm{(ii)}}^{1/2},
\]
which finishes the proof of the first estimate.

To prove the second estimate for $p\in[2,\infty)$, let
$(\eps_I)_{I\in\mc I}$ be a Rademacher sequence. For each $t>0$, the functions $A_If_I(t)$ have pairwise disjoint supports in the $s$-variable. Hence, by
the ideal property \eqref{eq:gamma-multiplier}, multiplying each summand by $\eps_I$ leaves the $\ga(\R_+;X)$-norm unchanged. Using \eqref{eq:compare_eps_gam} and
the first assertion, we obtain
\begin{align*}
    \nrmB{\sum_{I\in\mc I}A_If_I}_{L^p(\R_+,w;\ga(\R_+;X))}^2
    &=\E\nrmB{\sum_{I\in\mc I}\eps_I A_If_I}
        _{L^p(\R_+,w;\ga(\R_+;X))}^2\\
    &\leq \mc R\big(\{A_I:I\in\mc I\}\big)^2
        \E\nrmB{\sum_{I\in\mc I}\eps_I f_I}
        _{L^p(\R_+,w;X)}^2\\
    &\lesssim_{p,q,w,X}
        \br{\rho\log(\ee+\rho)}^{1-\frac2q}[X]_{\SA_p}^2
        \E\nrmB{\sum_{I\in\mc I}\ga_I f_I}
        _{L^p(\R_+,w;X)}^2,
\end{align*}
finishing the proof.
\end{proof}

We conclude this subsection by considering the choice of kernel
in Definition~\ref{def:gamma_avg}. In the notation of the following
proposition, taking $k=\one_{[0,1)}$ gives $A_{k_r}=A_{1/r}$.

\begin{proposition}\label{prop:SA-dilates}
Let $X$ be a Banach space with type $2$, let $p\in[2,\infty)$ and let
$0\neq k\in L^2(\R_+)$. For $r>0$ set $k_r:=r^{1/2}k(r \cdot )$.
Suppose that the family
\[
    \cbrace{A_{k_r}:r>0}
\]
is $R$-bounded, where the $A_{k_r}$ are considered as operators
from $L^p(\R_+;X)$ to $L^p(\R_+;\ga(\R_+;X))$.
Then $X$ satisfies the $\SA_p$-condition.

In particular, the $\SA_p$-condition is equivalent to the
$R$-boundedness of the family
\[
    \cbraceb{A_{k_r}:k_r(t)= r^{1/2}\ee^{-rt}, \,r>0}
\]
between the same spaces.
\end{proposition}
The equivalence in the second part of Proposition \ref{prop:SA-dilates} was previously shown for $\UMD$ Banach
spaces in \cite[Lemma 4.2 and Proposition 4.7]{LNVW26} using a completely different argument.

\begin{proof}
Choose $0<a<b$ such that $c_k:=\int_a^b\abs{k(s)}^2\dd s>0$ and fix $N\geq1$ and $\mbs{x}\in X^N$. 
If $p=2$, take $r_1,\ldots,r_N>0$ such that the intervals
\[
    I_n:=[\tfrac{a}{r_n},\tfrac{b}{r_n}+1)
\]
are pairwise disjoint. For $f_n:=\ind_{[0,1]}x_n$ we have
\[
    \int_{I_n}\nrm{A_{k_{r_n}}f_n(t)}_{\ga(\R_+;X)}^2\dd t
    =\nrm{x_n}_X^2\int_0^1\int_{r_n(I_n-s)}
        \abs{k(u)}^2\dd u\dd s
    \geq c_k\nrm{x_n}_X^2,
\]
since $(a,b)\subseteq r_n(I_n-s)$ for all $s\in[0,1]$.
Repeating the proof of Proposition \ref{prop:SA2} with $A_{2^n}$
and $[2^{n-1},2^n)$ replaced by $A_{k_{r_n}}$ and $I_n$,
respectively, we conclude that $X$ is isomorphic to a Hilbert
space and thus satisfies the $\SA_2$-condition.

If $p>2$, note that for all $h>0$ and $t>0$ we have
\begin{equation}\label{eq:SA-dilation-average}
\begin{aligned}
    \int_0^{1/a}\abs{k_{1/(hu)}(t)}^2\dd u
    &=\frac1h\int_{ta/h}^\infty\abs{k(s)}^2\frac{\ddn s}{s}\\
    &\geq\frac1h\ind_{(0,h)}(t)\int_{a}^\infty\abs{k(s)}^2\frac{\ddn s}{s}
    \gtrsim_k\frac1h\ind_{(0,h)}(t).
\end{aligned}
\end{equation}
For $h_1,\ldots,h_M>0$ and $f\in L^{(p/2)'}(\R_+;(E_{\mbs{x}}^2)^*)$,
it follows from \eqref{eq:SA-dilation-average}  that
\[
    \sup_{m=1,\ldots,M}\ip{\abs{f}}_{(t,t+h_m)}
    \lesssim_k \int_0^{1/a}\sup_{m=1,\ldots,M}
        B_{k_{1/(h_m u)}}(\abs{f})(t)\dd u.
\]
Thus, by  Minkowski's integral inequality and  Proposition
\ref{prop:coefficient-maximal} applied pointwise for $u\in(0,\frac1a)$,
we obtain
\[
    \nrmb{\sup_{m=1,\ldots,M}\ip{\abs{f}}_{(\cdot,\cdot+h_m)}}
        _{L^{(p/2)'}(\R_+;(E_{\mbs{x}}^2)^*)}
    \lesssim_{p,X,k} \mc{R}\brb{\cbrace{A_{k_r}:r>0}}^2
    \nrm{f}_{L^{(p/2)'}(\R_+;(E_{\mbs{x}}^2)^*)}.
\]
As in the proof of Theorem \ref{thm:coefficient-maximal}, by
translation and reflection we obtain the same estimate on $\R$
for both forward and backward averages. Combining these estimates yields
\[
    [(E_{\mbs{x}}^2)^*]_{\mc M_{(p/2)'}}
    \lesssim_{p,X,k} \mc{R}\brb{\cbrace{A_{k_r}:r>0}}^2.
\]
Hence $X$ satisfies the $\SA_p$-condition by
Theorem \ref{thm:coefficient-maximal}.

Finally, for $k(t)=\ee^{-t}$ we have
\[
    k_r(s)=r^{1/2}\int_{rs}^\infty\ee^{-t}\dd t,
    \qquad\Rightarrow\qquad
    A_{k_r}=\int_0^\infty\sqrt t\,\ee^{-t}A_{t/r}\dd t.
\]
Since $\int_0^\infty\sqrt t\,\ee^{-t}\dd t=\tfrac{\sqrt\pi}{2}<1$
and $A_0=0$, the family $\cbrace{A_{k_r}:r>0}$ is contained in
the closed convex hull of $\cbrace{A_h:h\geq0}$. Therefore, the converse  follows from \cite[Propositions~8.1.21 and~8.1.22]{HNVW17}.
\end{proof}

\subsection{Banach spaces satisfying the \texorpdfstring{$\SA_p$}{Sp}-condition}
\label{subsec:SA_examples}

We will now apply Theorem \ref{thm:coefficient-maximal} to certain commonly used Banach spaces in order to verify the $\SA_p$-condition. In particular, we consider Hilbert spaces, 
Banach lattices (which include Lebesgue spaces) and Schatten classes. For Hilbert spaces and Banach lattices, this leads to known results from \cite{NVW12,NVW15}. The result for Schatten classes is new. Throughout this subsection, $E_{\mbs{x}}$ denotes the Banach lattice from Definition \ref{def:Ex}.

\begin{proposition}[The $\SA_p$-condition for Hilbert spaces]\label{prop:SA_Hilbert}
Let $H$ be a Hilbert space. Then $H$ satisfies the
$\SA_p$-condition for every $p\in[2,\infty)$ with
\(
    [H]_{\SA_p}\lesssim_p1.
\)
\end{proposition}

\begin{proof}
We have the isometric identification
$\gamma(\R_+;H)=L^2(\R_+;H)$.
For $f\in L^2(\R_+;H)$ and $r>0$ we have
\[
    \nrm{A_rf}_{L^2(\R_+;L^2(\R_+;H))}^2
    =
    \int_0^\infty \nrm{f(s)}_H^2
        \brB{\frac1r\int_s^{s+r}\dd t}\dd s
    =
    \nrm{f}_{L^2(\R_+;H)}^2,
\]
so 
\eqref{eq:Rbdd_unifbdd} gives $[H]_{\SA_2}=1$.

Now let $p\in(2,\infty)$, fix $\mbs{x}\in H^N$ and let $(\gamma_{n})_{n=1}^N$ be a Gaussian sequence. Then we have 
\[
    \nrm{\mbs{a}}_{E_{\mbs{x}}}^2
    =
    \E\nrmB{\sum_{n=1}^N\ga_n a_nx_n}_H^2
    =
    \sum_{n=1}^N|a_n|^2\nrm{x_n}_H^2.
\]
Consequently, by \eqref{eq:Xpnorm},
\[
    \nrm{\mbs{a}}_{(E_{\mbs{x}}^2)^*}
    \eqsim
    \max_{n=1,\ldots,N}
        \frac{|a_n|}{\nrm{x_n}_H^2},
\]
with absolute equivalence constants. Thus $(E_{\mbs{x}}^2)^*$
is lattice isomorphic to $\ell^\infty_N$ and therefore has the
Hardy--Littlewood property uniformly in $\mbs{x}$. Thus by Theorem \ref{thm:coefficient-maximal} we deduce that $H$ satisfies the $\SA_p$-condition.
\end{proof}

The following characterisation for Banach lattices is implicit in
\cite[Theorem~5.3 and Proposition~4.10]{NVW15}.
We give a proof using Theorem \ref{thm:coefficient-maximal}.
\begin{theorem}[The $\SA_p$-condition for Banach lattices]
    \label{thm:Sp_lattice}
Let $p\in(2,\infty)$ and let $X$ be a Banach lattice with type $2$.
Then $X$ satisfies the $\SA_p$-condition if and only if
$(X^2)^*$ has the Hardy--Littlewood property, with
\[
    [X]_{\SA_p}^2
    \eqsim_{p,X}
    [(X^2)^*]_{\mc{M}_p}.
\]
\end{theorem}

\begin{proof}
Since $X$ has type $2$, it has finite cotype. Using
\eqref{eq:Xpnorm}, \eqref{eq:compare_eps_gam}, the
Kahane--Khintchine inequalities \eqref{eq:Kahane} and the Khintchine--Maurey
inequalities \cite[Theorem~7.2.13]{HNVW17}, we have
\begin{equation}\label{eq:coefficient-lattice-norm}
    \nrm{\mbs{a}}_{E_{\mbs{x}}^2}
    \eqsim_X
    \nrmB{\sum_{n=1}^N\abs{a_n}\abs{x_n}^2}_{X^2},
    \qquad \mbs{a}\in\R^N,
\end{equation}
uniformly in $N$ and $\mbs{x}\in X^N$, where $\abs{x_n}^2$
is  the element of $X^2$ corresponding to $\abs{x_n}\in X$.

Let $\mc{I}=\cbrace{I_1,\ldots,I_M}$ be a finite collection of
intervals in $\R$ and let
$f^1,\ldots,f^M\in L^{p'}(\R;E_{\mbs{x}}^2)$ be positive.
Set
\[
    F_m:=\sum_{n=1}^N f_n^m\abs{x_n}^2,
    \qquad m=1,\ldots,M.
\]
By \eqref{eq:coefficient-lattice-norm} we have
\begin{align*}
    \nrmB{\sum_{m=1}^M F_m}_{L^{p'}(\R;X^2)}
    &\eqsim_X
    \nrmB{\sum_{m=1}^M f^m}
        _{L^{p'}(\R;E_{\mbs{x}}^2)},\intertext{and}
    \nrmB{\sum_{m=1}^M\ip{F_m}_{I_m}\ind_{I_m}}
        _{L^{p'}(\R;X^2)}
    &\eqsim_X
    \nrmB{\sum_{m=1}^M\ip{f^m}_{I_m}\ind_{I_m}}
        _{L^{p'}(\R;E_{\mbs{x}}^2)}.
\end{align*}
Conversely, every finite family of positive $X^2$-valued simple
functions admits such a representation. Indeed, take
$\abs{x_1}^2,\ldots,\abs{x_N}^2$ to be its distinct nonzero values and set
$f_n^m=\ind_{\{F_m=\abs{x_n}^2\}}$.
By density and duality, it follows that
\[
    [(X^2)^*]_{\mc{M}_p}
    \eqsim_X
    \sup_{N\geq1}\sup_{\mbs{x}\in X^N}
        [(E_{\mbs{x}}^2)^*]_{\mc{M}_p}.
\]
The result now follows from Theorem \ref{thm:coefficient-maximal}.
\end{proof}

\begin{example}[The $\SA_p$-condition for Lebesgue spaces]
Let $(S,\mu)$ be a $\sigma$-finite measure space and
let $q\in[2,\infty)$. We have
\[
    (L^q(S))^2=L^{q/2}(S),
    \qquad
    ((L^q(S))^2)^*=L^{(q/2)'}(S).
\]
The latter space has the Hardy--Littlewood property by the
Fefferman--Stein inequality, including $L^\infty(S)$ when
$q=2$. Thus Theorem \ref{thm:Sp_lattice} gives
\[
    [L^q(S)]_{\SA_p}\lesssim_{p,q}1,
    \qquad p\in(2,\infty).
\]
If $L^q(S)$ is infinite dimensional and $q>2$, then it does
not satisfy the $\SA_2$-condition by Proposition \ref{prop:SA2},
since it is not isomorphic to a Hilbert space.
\end{example}

We recall the definition of the Schatten classes; for more details,
we refer to \cite[Appendix~D]{HNVW16}.
Let $H$ be a Hilbert space and define the \emph{$n$-th approximation
number} of $u\in\mc{L}(H)$ by
\[
    a_n(u):=\inf\cbrace{
        \nrm{u-v}_{H\to H}:
        v\in\mc{L}(H),\ \dim\Ran(v)<n}.
\]
For $q\in[1,\infty)$, the \emph{Schatten class $\mc{C}^q(H)$}
is given by
\[
    \mc{C}^q(H):=
    \cbrace{u\in\mathscr{K}(H):
        \nrm{u}_{\mc{C}^q(H)}
        :=\nrmb{(a_n(u))_{n\geq1}}_{\ell^q}<\infty},
\]
where $\mathscr{K}(H)$ denotes the space of compact operators on $H$.
For compact operators, the approximation numbers coincide with the
singular values. Writing $u^*$ for the Hilbert space adjoint and
$|u|=(u^*u)^{1/2}$, we have
$$\nrm{u}_{\mc{C}^q(H)}=(\tr(|u|^q))^{1/q}.$$
An operator $u$ is called positive if $(ux,x)_H\geq0$ for every
$x\in H$. For $q\in(1,\infty)$, we recall that
\[
    (\mc{C}^q(H))^*=\mc{C}^{q'}(H),
    \qquad
    \ip{u,v}=\tr(uv),
\]
where $\tr$ denotes the trace operator.

We will need the following consequence of the noncommutative
maximal theorem in \cite{JX07}.

\begin{lemma}\label{lem:aux_Schatten}
Let $q\in(1,\infty)$ and let $H$ be a Hilbert space.
For every finite collection of intervals
$\mc{I}=\cbrace{I_1,\ldots,I_M}$ and positive
$f_1,\ldots,f_M\in L^q(\R;\mc{C}^q(H))$, we have
\[
    \nrmB{\sum_{m=1}^M\ip{f_m}_{I_m}\ind_{I_m}}
        _{L^q(\R;\mc{C}^q(H))}
    \lesssim_q
    \nrmB{\sum_{m=1}^M f_m}_{L^q(\R;\mc{C}^q(H))}.
\]
\end{lemma}

\begin{proof}
Take a positive $g\in L^{q'}(\R;\mc{C}^{q'}(H))$.
By the noncommutative maximal theorem
\cite[Theorem~4.5(i)]{JX07}, applied to the left and right translation
semigroups on $L^\infty(\R)\overline{\otimes}\mc{L}(H)$,
there exists a positive
$\tilde{g}\in L^{q'}(\R;\mc{C}^{q'}(H))$ such that for a.e. $t \in \R$
\[
    \ip{g}_{(t-r,t)}+\ip{g}_{(t,t+r)}
    \leq\tilde{g}(t),
    \qquad r>0,
\]
and
\[
    \nrm{\tilde{g}}_{L^{q'}(\R;\mc{C}^{q'}(H))}
    \lesssim_q
    \nrm{g}_{L^{q'}(\R;\mc{C}^{q'}(H))}.
\]
Fix an interval $I\subseteq \R$. For $t\in I$ and $r=|I|$, we have
\[
    \ip{g}_I
    \leq
    \ip{g}_{(t-r,t)}+\ip{g}_{(t,t+r)}
    \leq\tilde{g}(t),
\]
and therefore,
\begin{align*}
    \int_\R\tr\Big(
        \sum_{m=1}^M\ip{f_m}_{I_m}\ind_{I_m}(t)g(t)
    \Big)\dd t
    &=
    \sum_{m=1}^M\int_\R
        \tr\Big(f_m(t)\ip{g}_{I_m}\ind_{I_m}(t)\Big)\dd t\\
    &\leq
    \int_\R\tr\Big(
        \sum_{m=1}^M f_m(t)\tilde{g}(t)
    \Big)\dd t\\
    &\lesssim_q
    \nrmB{\sum_{m=1}^M f_m}_{L^q(\R;\mc{C}^q(H))}
    \nrm{g}_{L^{q'}(\R;\mc{C}^{q'}(H))}.
\end{align*}
The result follows by duality.
\end{proof}

We can now once again invoke Theorem \ref{thm:coefficient-maximal} to show that Schatten classes satisfy the $\SA_p$-condition.

\begin{theorem}[The $\SA_p$-condition for Schatten classes]\label{thm:SA_Schatten}
Let $p\in(2,\infty)$, let $q\in[2,\infty)$ and let $H$ be a
Hilbert space. Then $\mc{C}^q(H)$ satisfies the $\SA_p$-condition,
with
\[
    [\mc{C}^q(H)]_{\SA_p}\lesssim_{p,q}1.
\]
\end{theorem}

\begin{proof}
The case $q=2$ follows from Proposition \ref{prop:SA_Hilbert},
so assume that $q>2$. The Schatten class $\mc{C}^q(H)$ has
type $2$ and cotype $q$ by
\cite[Proposition~7.1.11]{HNVW17}.
Fix  $\mbs{x}\in\mc{C}^q(H)^N$.
Using \eqref{eq:Xpnorm}, the Kahane--Khintchine inequalities \eqref{eq:Kahane}
and the noncommutative Khintchine
inequality of Lust-Piquard
\cite{LP86} in its Gaussian form \cite[Theorem~9.8.2]{Pi03},
we obtain
\begin{equation}\label{eq:coefficient-Schatten}
    \nrm{\mbs{a}}_{E_{\mbs{x}}^2}
    \eqsim_q
    \max\cbraceB{
        \nrmB{\sum_{n=1}^N\abs{a_n}x_n^*x_n}
            _{\mc{C}^{q/2}(H)},
        \nrmB{\sum_{n=1}^N\abs{a_n}x_nx_n^*}
            _{\mc{C}^{q/2}(H)}
    },
    \qquad \mbs{a}\in\R^N.
\end{equation}

Let $\mc{I}=\cbrace{I_1,\ldots,I_M}$ be a finite collection
of intervals in $\R$ and let
$f^1,\ldots,f^M\in L^{q/2}(\R;E_{\mbs{x}}^2)$ be positive. Set
\[
    F_m:=\sum_{n=1}^N f_n^m x_n^*x_n,
    \qquad
    G_m:=\sum_{n=1}^N f_n^m x_nx_n^*,
    \qquad m=1,\ldots,M.
\]
Using \eqref{eq:coefficient-Schatten} and
Lemma \ref{lem:aux_Schatten}, we obtain
\begin{align*}
    \nrmB{\sum_{m=1}^M\ip{f^m}_{I_m}\ind_{I_m}}
        _{L^{q/2}(\R;E_{\mbs{x}}^2)}
    &\lesssim_q
    \nrmB{\sum_{m=1}^M\ip{F_m}_{I_m}\ind_{I_m}}
        _{L^{q/2}(\R;\mc{C}^{q/2}(H))}+
    \nrmB{\sum_{m=1}^M\ip{G_m}_{I_m}\ind_{I_m}}
        _{L^{q/2}(\R;\mc{C}^{q/2}(H))}\\
    &\lesssim_q
    \nrmB{\sum_{m=1}^M F_m}
        _{L^{q/2}(\R;\mc{C}^{q/2}(H))}
    +
    \nrmB{\sum_{m=1}^M G_m}
        _{L^{q/2}(\R;\mc{C}^{q/2}(H))}\\
    &\lesssim_q
    \nrmB{\sum_{m=1}^M f^m}_{L^{q/2}(\R;E_{\mbs{x}}^2)}.
\end{align*}
By duality, this gives
\[
    [(E_{\mbs{x}}^2)^*]_{\mc{M}_{(q/2)'}}
    \lesssim_q1,
\]
uniformly in $\mbs{x}$.
Theorem \ref{thm:coefficient-maximal} and
\eqref{HL:p-indepHL} finish the proof.
\end{proof}

\begin{remark}
If $H$ is infinite dimensional, fix an orthonormal sequence
$(e_k)_{k\geq1}$ in $H$. The map
\[
    J:\ell^q(\N_1)\to\mc{C}^q(H),
    \qquad
    J((a_k)_{k\geq1})
    :=\sum_{k\geq1}a_k(\cdot,e_k)_H e_k,
\]
is an isometric embedding. Thus, for $q>2$, the space
$\mc{C}^q(H)$ does not satisfy the $\SA_2$-condition by
Proposition \ref{prop:SA2}. For $q\in[1,2)$ it does not have
type $2$, so it does not satisfy the $\SA_p$-condition for any
$p\in[2,\infty)$.
\end{remark}

\begin{remark}
    The proof of Theorem \ref{thm:SA_Schatten} relies on
the noncommutative Khintchine inequality and a noncommutative maximal theorem. This suggests that a similar argument may extend to noncommutative $L^q$-spaces. We do not pursue this extension here.
\end{remark}

\section{Boundedness of \texorpdfstring{$\gamma$}{Gamma}-integral operators and stochastic integral operators}\label{sec:mainthm}

In this section, we use the $\SA_p$-condition to prove weighted $L^p$-estimates for $\gamma$-integral operators. In $\UMD$ Banach spaces,
the It\^o isomorphism then gives the corresponding estimates for
stochastic integral operators with the same kernel.

\subsection{\texorpdfstring{$\gamma$}{gamma}-integral operators}
Let $X$ and $Y$ be Banach spaces, set
\[
    \Delta:=\{(t,s)\in\R_+^2:0<s<t\},
\]
and let $K:\Delta\to\mc L(X,Y)$ be strongly measurable,
which we extend by zero outside $\Delta$. The associated
\emph{$\gamma$-integral operator} is given by
\[
    T_Kf(t):=\big[s\mapsto\one_{(0,t)}(s)K(t,s)f(s)\big],
    \qquad t\in\R_+.
\]
To state our assumptions on $K$, we fix the initial time $s>0$ and
write
\[
    K_s(t):=K(s+t,s),\qquad t>0.
\]
The following theorem gives sufficient conditions for the boundedness
of $T_K$ in terms of two square function estimates, both uniform in
$s$. The first controls $t\mapsto K_s(t)x$ in $\ga(\R_+;Y)$, whereas the second controls its H\"older-type smoothness.

\begin{theorem}\label{thm:abstract-kernel}
Let $p,q\in[2,\infty)$. Suppose that $X,Y$ are Banach spaces and
that $Y$ has cotype $q$ and satisfies the $\SA_p$-condition.
Let $K:\Delta\to\mc L(X,Y)$ be strongly measurable. Assume that
for some
\(
    \theta>\max\cbrace{\frac12-\frac1p,\frac12-\frac1q}
\)
we have
\begin{align*}
    C_0
    &:=
    \sup_{s>0}\sup_{\nrm{x}_X\leq1}
    \nrm{t\mapsto K_s(t)x}_{\ga(\R_+;Y)}
    <\infty,\\
    C_\theta
    &:=
    \sup_{s>0}\sup_{\lambda\in(0,1)}\sup_{\nrm{x}_X\leq1}
    \nrmb{t\mapsto
        \lambda^{-\theta}\big(K_s(t)-K_s((1+\lambda)t)\big)x
    }_{\ga(\R_+;Y)}
    <\infty.
\end{align*}
Let $w\in A_{p/2}(\R_+)$ and if $\theta<\frac12$ assume in addition $w \in RH_r(\R_+)$ with
\(
     r=\br{1-p(\tfrac12-\theta)}^{-1}.
\)
Then $T_K$ extends to a bounded operator
\[
    T_K\colon L^p(\R_+,w;X)
    \to L^p(\R_+,w;\ga(\R_+;Y)),
\]
with
\[
    \nrm{T_K}_{L^p(\R_+,w;X)\to L^p(\R_+,w;\ga(\R_+;Y))}
    \lesssim_{p,q,\theta,w,Y}
    [Y]_{\SA_p}(C_0+C_\theta).
\]
\end{theorem}
In applications, the H\"older regularity assumption $C_\theta<\infty$ in
Theorem~\ref{thm:abstract-kernel} can often be verified by
differentiating $K_s$. 

\begin{lemma}\label{lem:derivative-C1}
Let $K:\Delta\to\mc L(X,Y)$ be strongly measurable and suppose
that $t\mapsto K_s(t)x$ is continuously differentiable for all $s\in \R_+$ and $x \in X$. Then the constant $C_\theta$ for $\theta=1$ in
Theorem~\ref{thm:abstract-kernel} satisfies
\[
    C_1
    \leq
    \sup_{s>0}\sup_{\nrm{x}_X\leq1}
    \nrmb{t\mapsto tK_s'(t)x}_{\ga(\R_+;Y)}.
\]
\end{lemma}

\begin{proof}
Fix $s>0$, $x\in X$ and $\lambda\in(0,1)$. By the fundamental
theorem of calculus,
\[
    \big(K_s((1+\lambda)t)-K_s(t)\big)x
    =\int_1^{1+\lambda} tK_s'(ut)x\dd u,
    \qquad t>0.
\]
Since dilation by $u$ scales the $\ga(\R_+;Y)$-norm by
$u^{-1/2}$, we obtain
\begin{align*}
    \nrmb{t\mapsto\big(K_s((1+\lambda)t)-K_s(t)\big)x}
        _{\ga(\R_+;Y)}
    &\leq \int_1^{1+\lambda}
        \nrmb{t\mapsto tK_s'(ut)x}_{\ga(\R_+;Y)}\dd u\\
    &=\int_1^{1+\lambda}u^{-3/2}\dd u\,
        \nrmb{t\mapsto tK_s'(t)x}_{\ga(\R_+;Y)}\\
    &\leq \lambda
        \nrmb{t\mapsto tK_s'(t)x}_{\ga(\R_+;Y)}.
\end{align*}
Dividing by $\lambda$ proves the claim.
\end{proof}

We now prepare for the proof of Theorem~\ref{thm:abstract-kernel}.
We will expand $K_s$ in the Haar basis on each interval
$[2^j,2^{j+1})$ with $j\in\Z$. Let
\[
    \cD_0:=\big\{[2^j,2^{j+1}):j\in\Z\big\}.
\]
For $I=[a,b)$ write
\[
    I_-:=\big[a,\tfrac{a+b}{2}\big),
    \qquad
    I_+:=\big[\tfrac{a+b}{2},b\big).
\]
For $m\geq0$, let $\cD_{m+1}$ consist of the two halves of each
$I\in\cD_m$, and set $\cD:=\bigcup_{m\geq0}\cD_m$. Define
\begin{equation*}
    u_m(t):=2^{j-m-1},
    \qquad \text{ whenever }t\in [2^{j},2^{j+1}) \text{ for } j\in \Z.
\end{equation*}
If $I\in\cD_m$ and $t\in I_-$, then
\begin{equation*}
    u_m(t)=\frac{|I|}{2},
    \qquad t+u_m(t)\in I_+,
    \qquad \frac{u_m(t)}{t}\leq 2^{-m-1}.
\end{equation*}
Thus the Haar coefficient of $K_s$ on $I$ can be expressed in
terms of $K_s(t)-K_s(t+u_m(t))$ for $t\in I_-$. The following
lemma controls these differences by the regularity assumption
in Theorem~\ref{thm:abstract-kernel}.

\begin{lemma}\label{lem:fixed-to-variable-Ctheta}
Let $X$ and $Y$ be Banach spaces and let $\theta>0$.  Let
\(K:(0,\infty)\to\mc L(X,Y)\) be strongly measurable and assume that
\begin{align*}
  C_0&:=\sup_{\nrm{x}_X\leq1}\nrm{t\mapsto K(t)x}_{\gamma(\R_+;Y)}<\infty\\
  C_\theta
  &:=
  \sup_{\lambda\in(0,1)}
  \sup_{\nrm{x}_X\leq1} \lambda^{-\theta}
  \nrmb{
    t\mapsto
    \brb{K(t)-K((1+\lambda)t)}x
  }_{\gamma(\R_+;Y)}
  <\infty .
\end{align*}
Then, for every $m\geq0$
\[
    \sup_{\nrm{x}_X\leq1}  \nrmb{t\mapsto\big(K(t)-K(t+u_m(t))\big)x}
        _{\ga(\R_+;Y)}
    \lesssim 2^{-m\theta}C_\theta.
\]
\end{lemma}

\begin{proof}
Fix $m\geq0$ and $x\in X$. Since $C_0<\infty$, the function
$s\mapsto\ip{K(s)x,y^*}$ belongs to $L^2(\R_+)$ for every
$y^*\in Y^*$. Interpreting the integrals after pairing with
$y^*$, we have for $t>0$
\begin{align*}
    \int_0^{u_m(t)/t}
        K((1+\lambda)t)x\,\frac{\dd\lambda}{1+\lambda}
    &=
    \int_t^{t+u_m(t)} K(s)x\,\frac{\dd s}{s}
    =
    \int_0^{u_m(t)/t}
        K\Big(\frac{t+u_m(t)}{1+\lambda}\Big)x\,
        \frac{\dd\lambda}{1+\lambda}.
\end{align*}
It follows that
\begin{align}  \label{eq:writeK} 
\begin{aligned}
        \big(K(t)-K(t+u_m(t))\big)x
    &=\frac1{\log(1+\frac{u_m(t)}{t})}\Big[\int_0^{u_m(t)/t}
        \big(K(t)-K((1+\lambda)t)\big)x\,
        \frac{\dd\lambda}{1+\lambda}\\
    &\qquad +
    \int_0^{u_m(t)/t}
        \bigg(K\Big(\frac{t+u_m(t)}{1+\lambda}\Big)
        -K(t+u_m(t))\bigg)x\,
        \frac{\dd\lambda}{1+\lambda}\Big].
\end{aligned}
\end{align}
On $[2^j,2^{j+1})$, the map $t\mapsto t+u_m(t)$ is translation
by $2^{j-m-1}$. The images of these intervals are pairwise
disjoint, so for $g\in L^2(\R_+)$ and $\lambda \in (0,1)$ we have
\[
    \nrmB{t\mapsto g\Big(\frac{t+u_m(t)}{1+\lambda}\Big)}
        _{L^2(\R_+)}
    \leq (1+\lambda)^{1/2}\nrm{g}_{L^2(\R_+)}.
\]
By the ideal property, the same bound holds on $\ga(\R_+;Y)$. Applying this bound to $r\mapsto\big(K(r)-K((1+\lambda)r)\big)x$,
we obtain for the second term on the right-hand side of \eqref{eq:writeK}
\begin{align*}
    \nrmB{t\mapsto
        \bigg(K\Big(\frac{t+u_m(t)}{1+\lambda}&\Big)
        -K(t+u_m(t))\bigg)x}_{\ga(\R_+;Y)}\\
    &\leq (1+\lambda)^{1/2}
        \nrmb{r\mapsto\big(K(r)-K((1+\lambda)r)\big)x}
            _{\ga(\R_+;Y)}.
\end{align*}
Since $2^{-m-2}<\frac{u_m(t)}{t}\leq 2^{-m-1}$, we have
$\log(1+u_m(t)/t)\eqsim 2^{-m}$ uniformly in $t$. We can therefore estimate, using the ideal property  \eqref{eq:gamma-multiplier}
\begin{align*}
    \nrmb{t\mapsto\big(K(t)-&K(t+u_m(t))\big)x}_{\ga(\R_+;Y)}\\
    &\lesssim
    2^m\int_0^{2^{-m-1}}
        \frac{1+(1+\lambda)^{1/2}}{1+\lambda}
        \nrmb{t\mapsto\big(K(t)-K((1+\lambda)t)\big)x}
            _{\ga(\R_+;Y)}\dd\lambda\\
    &\lesssim
    2^m C_\theta\nrm{x}_X
        \int_0^{2^{-m-1}}\lambda^\theta\dd\lambda
    \lesssim 2^{-m\theta}C_\theta\nrm{x}_X,
\end{align*}
finishing the proof.
\end{proof}

We are now ready to prove Theorem \ref{thm:abstract-kernel}.

\begin{proof}[Proof of Theorem \ref{thm:abstract-kernel}]
For $I\in\cD_0$ and $J\in\cD$ define the Haar functions
\[
        g_I:=|I|^{-1/2}\one_I,
        \qquad
        h_J:=|J|^{-1/2}(\one_{J_-}-\one_{J_+}).
\]
The family $\{g_I\}_{I\in\cD_0}\cup\{h_J\}_{J\in\cD}$ forms an orthonormal basis of $L^2(\R_+)$, adapted to the dyadic decomposition $\mc{D}_0$ of $\R_+$. For $s>0$ and $x\in X$, define the Haar coefficients of $K_s(\cdot)x$ by
\begin{align*}
    U_I(s)x&:=\int_{\R_+}g_I(t)K_s(t)x\dd t,
    && I\in\cD_0,\\
    V_J(s)x&:=\int_{\R_+}h_J(t)K_s(t)x\dd t,
    && J\in\cD.
\end{align*}
Since $K_s(\cdot)x\in\ga(\R_+;Y)$, these integrals are well defined
in the Pettis sense. For each $x\in X$, the coefficients $U_I(\cdot)x$
and $V_J(\cdot)x$ are strongly measurable $Y$-valued functions.

Let $f\colon\R_+\to X$ be a simple function with compact support and set $U_If(s):=U_I(s)f(s)$ and $V_If(s):=V_I(s)f(s)$. We write $U$ for the average term and $V_m$ for the difference term at level $m$ in the Haar expansion
\begin{equation}\label{eq:kernel-Haar-expansion}
    U+\sum_{m=0}^\infty V_m
    :=\sum_{I\in\cD_0}A_I(U_If)
    +\sum_{m=0}^\infty\frac{1}{\sqrt{2}}\sum_{I\in\cD_m}
        \big(A_{I_-}(V_If)-A_{I_+}(V_If)\big).
\end{equation}
We will show that the series defining $U$ and each $V_m$ converge in
$L^p(\R_+,w;\ga(\R_+;Y))$ and satisfy
\begin{equation}\label{eq:UVbound}
    \nrm{U}_{L^p(\R_+,w;\ga(\R_+;Y))}
    +\sum_{m=0}^\infty\nrm{V_m}_{L^p(\R_+,w;\ga(\R_+;Y))}
    \lesssim_{p,q,\theta,w,Y}
    [Y]_{\SA_p}(C_0+C_\theta)\nrm{f}_{L^p(\R_+,w;X)}
\end{equation}
and identify $U+\sum_{m=0}^\infty V_m$ with $T_Kf$ in $L^p(\R_+,w;\ga(\R_+;Y))$.

\medskip

We start by analysing $U$.   We apply the estimates below first to finite subsums and obtain convergence of the corresponding series by applying the same
estimates to their tails. Fix $s>0$, $x\in X$ and let $(\ga_I)_{I\in\cD}$ be a Gaussian sequence on $(\Omega,\P)$. Since $(g_I)_{I\in\cD_0}$ is orthonormal and $t\mapsto K_s(t)x$
represents a $\gamma$-radonifying operator, we have 
\[
    \nrmB{\sum_{I\in\cD_0}\ga_I U_I(s)x}_{L^2(\Omega;Y)}
    \leq \nrmb{t\mapsto K_s(t)x}_{\ga(\R_+;Y)}
    \leq C_0\nrm{x}_X.
\]
Taking $x=f(s)$, 
we obtain 
\begin{equation}\label{eq:estbeforeSp}
        \nrmB{\sum_{I\in\cD_0}\ga_I U_If}
        _{L^p(\R_+,w;L^2(\Omega;Y))}
    \leq C_0\nrm{f}_{L^p(\R_+,w;X)}.
\end{equation}
To apply Proposition~\ref{prop:coefficient-maximal-weighted}, by the self-improvement of the $A_p$ and Reverse H\"older classes (see \cite[Theorem~7.2.2 and Exercise~7.2.7]{Gr14_classical_3rd}), we may choose $q_0>\max\{p,q\}$ such that
\[
    \alpha:=\tfrac12-\tfrac1{q_0}<\theta,
    \qquad
    w\in RH_{(q_0/p)'}(\R_+).
\]
Indeed, if $\theta<\frac12$, then $q_\theta:=(\frac12-\theta)^{-1}>\max\{p,q\}$ and $r=(q_\theta/p)'$, so we may take $q_0<q_\theta$ sufficiently close to $q_\theta$. If $\theta\geq\frac12$, then $w\in RH_{1+\eps}(\R_+)$ for some $\eps>0$, so we may take $q_0$ sufficiently large.

Now, since $Y$ has cotype $q_0$ and $\frac{b}{|I|}=2$ for every
$I=[a,b)\in\cD_0$, the second assertion of
Proposition~\ref{prop:coefficient-maximal-weighted}, \eqref{eq:estbeforeSp} and
\eqref{eq:Kahane} yield
\[
    \nrm{U}_{L^p(\R_+,w;\ga(\R_+;Y))}
    \lesssim_{p,q_0,w,Y}
    [Y]_{\SA_p}
    \nrmB{\sum_{I\in\cD_0}\ga_I U_If}_{L^p(\R_+,w;L^2(\Omega;Y))}
    \leq [Y]_{\SA_p}C_0\nrm{f}_{L^p(\R_+,w;X)}.
\]

\medskip

We next fix $m\geq 0$  and estimate $V_m$. Fix $s>0$ and $x\in X$.
If $I\in\cD_m$, by the definition of $h_I$ and $u_m$ we have
\[
    V_I(s)x
    =|I|^{-1/2}\int_{I_-}
        \big(K_s(t)-K_s(t+u_m(t))\big)x\dd t.
\]
Since the functions $|I_-|^{-1/2}\ind_{I_-}$, $I\in\cD_m$,
are orthonormal, the ideal property and
Lemma~\ref{lem:fixed-to-variable-Ctheta} give as in
\eqref{eq:estbeforeSp},
\begin{align*}
    \nrmB{\sum_{I\in\cD_m}\ga_I V_If}
        _{L^p(\R_+,w;L^2(\Omega;Y))}
    &\leq \frac{1}{\sqrt{2}}
        \nrmB{s\mapsto
            \nrmb{t\mapsto\big(K_s(t)-K_s(t+u_m(t))\big)f(s)}
                _{\ga(\R_+;Y)}}
            _{L^p(\R_+,w)}\\
    &\lesssim 2^{-m\theta}C_\theta\nrm{f}_{L^p(\R_+,w;X)}.
\end{align*}
For $J=[a,b)\in\cD_{m+1}$ contained in $[2^j,2^{j+1})$, we have
$\frac{b}{|J|}\leq2^{m+2}$.
Thus we may apply the second assertion of
Proposition~\ref{prop:coefficient-maximal-weighted} with
$\rho=2^{m+2}$ separately to the families of left and right
children of the intervals $I\in\cD_m$, in both cases with
coefficient $V_If$. Arguing as for $U$ and using the preceding
estimate, we obtain
\begin{align*}
    \nrm{V_m}_{L^p(\R_+,w;\ga(\R_+;Y))}
    &\lesssim_{p,q_0,w,Y}
        \big((m+1)2^m\big)^\alpha [Y]_{\SA_p}
        \nrmB{\sum_{I\in\cD_m}\ga_I V_If}
            _{L^p(\R_+,w;L^2(\Omega;Y))}\\
    &\lesssim_{p,q_0,w,Y}
        (m+1)^\alpha 2^{-m(\theta-\alpha)}
        [Y]_{\SA_p}C_\theta\nrm{f}_{L^p(\R_+,w;X)}.
\end{align*}
Since $\alpha<\theta$, summing over $m\geq0$ and combining with
the estimate for $U$ yields \eqref{eq:UVbound}.

\medskip

It remains to identify $F:=U+\sum_{m\geq0}V_m$ with $T_Kf$.
Fix $y^*\in Y^*$. Since $K_s(\cdot)x\in\ga(\R_+;Y)$, we have
\[
    \nrmb{(r,s)\mapsto \ip{K_s(r)f(s),y^*}}_{L^2(\R_+^2)}
    \leq C_0\nrm{f}_{L^2(\R_+;X)}\nrm{y^*}_{Y^*}.
\]
Hence, the Haar expansion of  $(r,s)\mapsto\ip{K_s(r)f(s),y^*}$ converges in $L^2(\R_+^2)$.
Substituting $r=t-s$, we obtain for $N\geq1$ and
a.e. $s,t>0$
\begin{align*}
    \Big[\Big(U(t)+\sum_{m=0}^{N-1}&V_m(t)\Big)^*y^*\Big](s)\\
    &=\sum_{I\in\cD_0}g_I(t-s)\ip{U_I(s)f(s),y^*}+\sum_{m=0}^{N-1}\sum_{I\in\cD_m}
        h_I(t-s)\ip{V_I(s)f(s),y^*}.
\end{align*}
As $N\to\infty$, the right-hand side converges in $L^2(\R_+^2)$ to $$(t,s)\mapsto\one_{(0,t)}(s)\ip{K(t,s)f(s),y^*}.$$
By convergence of \eqref{eq:kernel-Haar-expansion}, the left-hand side converges to $t\mapsto F(t)^*y^*$ in $L^p(\R_+,w;L^2(\R_+))$. Hence, the two limits agree in $L^2(\R_+)$ for a.e. $t>0$.

By strong measurability we may assume that $Y$ is separable, so for a.e. $t>0$ the identity holds on a countable weak$^*$-dense subset of the unit ball of $Y^*$.
It extends to all of $B_{Y^*}$ since weak$^*$ convergence gives $L^2$-convergence on the left by compactness of $F(t)$ (see \cite[Proposition~9.1.6]{HNVW17}) and pointwise convergence on the right. Thus $F=T_Kf$ a.e. and the asserted estimate follows from \eqref{eq:UVbound} by density.
\end{proof}

\subsection{Stochastic integral operators}\label{sec:stoch-int}
We finish this section by applying Theorem~\ref{thm:abstract-kernel} to
stochastic integral operators using the It\^o isomorphism. We will start by recalling some preliminaries on stochastic integration in Banach spaces. For details we refer to \cite{NVW07, NVW15b} and the references therein.

Fix a filtered probability space
$(\Omega,\mathscr F,(\mathscr F_t)_{t\geq0},\P)$, a nonzero separable real
Hilbert space $H$ and a Banach space $E$. A process $\Phi\colon\Omega\times\R_+\to E$ is called \emph{strongly progressively measurable}
if its restriction to $\Omega\times[0,t]$ is strongly
$\mathscr F_t\otimes\mathscr B([0,t])$-measurable for every $t\geq0$.
For $T\in(0,\infty]$, we write $L^p_{\mathscr P}(\Omega\times(0,T),w;E)$
for the progressively measurable subspace of $L^p(\Omega\times(0,T),w;E)$.

We realise an
\emph{$H$-cylindrical Brownian motion $W_H$} as an isonormal Gaussian process
on $L^2(\R_+;H)$ (see \cite{Kal21}). More precisely, $W_H\colon L^2(\R_+;H)\to L^2(\Omega;\R)$ is a bounded linear operator with the following properties
for  $f,g\in L^2(\R_+;H)$ and $t\geq0$:
\begin{enumerate}[label=\normalfont(\roman*)]
    \item $W_H(f)$ is centered Gaussian.
    \item $\E[W_H(f)W_H(g)]=\ip{f,g}_{L^2(\R_+;H)}$.
    \item If $f$ vanishes on $(t,\infty)$, then $W_H(f)$ is
        $\mathscr F_t$-measurable.
    \item If $f$ vanishes on $(0,t)$, then $W_H(f)$ is independent
        of $\mathscr F_t$.
\end{enumerate}
Set $W_H(t)h:=W_H(\one_{(0,t]}h)$. If $h_1,\ldots,h_n$ are
orthonormal in $H$, then $W_H(\cdot)h_1,\ldots,W_H(\cdot)h_n$
are independent standard Brownian motions.

For $0\leq a<b<\infty$, $A\in\mathscr F_a$,
$h\in H$ and $x\in E$, we define the stochastic integral
\[
    \int_0^\infty \one_{(a,b]}(s)\one_A(h\otimes x)\dd W_H(s)
    :=\one_A W_H(\one_{(a,b]}h)x.
\]
By linearity this defines the stochastic integral for finite sums of
such integrands, which are called \emph{adapted finite-rank step processes}. For $p\in[1,\infty)$, these processes are dense in
$L^p_{\mathscr P}(\Omega\times(0,T),w;\ga(H,E))$.

Now suppose  that $E$ has $\UMD$ and let $p\in(1,\infty)$ and
$T\in(0,\infty]$. By the It\^o isomorphism, every adapted finite-rank step process
$\Phi$ satisfies
\[
    \nrmB{\int_0^T \Phi(s)\dd W_H(s)}_{L^p(\Omega;E)}
    \eqsim_{p,E}
    \nrm{\Phi}_{L^p(\Omega;\ga(0,T;H,E))}.
\]
By approximation in the norm on the right, the stochastic integral and the
isomorphism extend to all $L^p_{\mathscr P}(\Omega;\ga(0,T;H,E))$.

Now let $X$ be a Banach space, $Y$ a $\UMD$ space, set
\[
    \Delta_T:=\{(t,s)\in\R_+^2:0<s<t<T\},
\]
and let $K:\Delta_T\to\mc L(X,Y)$ be strongly measurable,
which we extend by zero outside $\Delta_T$. The associated \emph{stochastic integral operator} is
\[
    S_Kf(t):=\int_0^t K(t,s)f(s)\dd W_H(s),\qquad t\in(0,T),
\]
which is well defined if $T_Kf(t) \in L^p_{\mathscr P}(\Omega;\ga(0,T;H,Y))$ and the It\^o isomorphism in $Y$
then gives
\[
    \nrm{S_Kf(t)}_{L^p(\Omega;Y)}
    \eqsim_{p,Y}
    \nrm{T_Kf(t)}_{L^p(\Omega;\ga(0,T;H,Y))}.
\]
Therefore, we can deduce the boundedness of $S_K$ from the boundedness of $T_K$, which we do in the following theorem. Additionally, compared to Theorem \ref{thm:abstract-kernel} we extend to finite time intervals (i.e., $T<\infty$).

\begin{theorem}\label{thm:abstract-stochastic-kernel}
Let $T\in(0,\infty]$ and $p,q\in [2,\infty)$.
Suppose that $X,Y$ are Banach spaces and that $Y$ has 
cotype $q$ and satisfies $\UMD$ and the $\SA_p$-condition.
Let $K\colon\Delta_T \to\mc L(X,Y)$ be strongly measurable. Assume that for $\theta>\max\cbrace{\tfrac12-\tfrac1p,\tfrac12-\tfrac1q}$ we have
\begin{align*}
    C_0
    &:=
    \sup_{0<s<T}\sup_{\nrm{x}_X\leq1}
    \nrm{t\mapsto K_s(t)x}_{\ga(\R_+;Y)}
    <\infty,\\
    C_\theta
    &:=
    \sup_{0<s<T}\sup_{\lambda\in(0,1)}\sup_{\nrm{x}_X\leq1}
    \nrmb{t\mapsto
        \lambda^{-\theta}\one_{\{s+(1+\lambda)t<T\}}
        \big(K_s(t)-K_s((1+\lambda)t)\big)x
    }_{\ga(\R_+;Y)}
    <\infty.
\end{align*}
Let $w\in A_{p/2}(0,T)$ and if $\theta<\frac12$ assume, in addition, $w \in RH_r(0,T)$ with
\(
     r=\br{1-p(\tfrac12-\theta)}^{-1}.
\)
Then $S_K$ extends to a bounded operator
\[
    S_K\colon L^p_{\mathscr P}(\Omega\times(0,T),w;\ga(H,X))
    \to L^p(\Omega\times(0,T),w;Y).
\]
\end{theorem}

\begin{remark}\label{rem:derivativeC1-0T}
    Suppose that $t\mapsto K_s(t)x$ is continuously differentiable on
$(0,T-s)$ for every $s\in(0,T)$ and $x\in X$. Then the constant $C_\theta$ for $\theta=1$
in Theorem~\ref{thm:abstract-stochastic-kernel} satisfies
\begin{equation*}
     C_1 \leq \sup_{s\in (0,T)}\sup_{\nrm{x}_X\leq1}
    \nrmb{t\mapsto tK_s'(t)x}_{\ga(0,T-s;Y)}.
\end{equation*}
   Indeed, the cutoff in $C_1$ ensures $t\in (0,(T-s)/(1+\lambda))$.
For $1\leq u\leq1+\lambda$, the substitution $r=ut$ maps this interval
into $(0,T-s)$, so the dilation estimate in the proof of
Lemma~\ref{lem:derivative-C1} applies.
\end{remark}

\begin{proof}[Proof of Theorem~\ref{thm:abstract-stochastic-kernel}]
Since $Y$ is a $\UMD$ space and the $\SA_p$-condition implies that $Y$
has type~$2$, it suffices by \cite[Propositions~3.4 and~3.5]{LV21} to prove
\[
    \nrm{T_Kf}_{L^p(0,T,w;\ga(0,T;Y))}
    \lesssim_{p,q,\theta,w,Y}
    [Y]_{\SA_p}(C_0+C_\theta)\nrm{f}_{L^p(0,T,w;X)}.
\]
For $T=\infty$ this is Theorem~\ref{thm:abstract-kernel}. Suppose that
$T<\infty$. If $\theta<\frac12$, take $\beta=\theta$. If $\theta\geq\frac12$,
then by the reverse H\"older inequality (see \cite[Theorem~7.2.2]{Gr14_classical_3rd}) 
we may choose $\beta$ such that
\[
    \max\cbrace{\tfrac12-\tfrac1p,\tfrac12-\tfrac1q}
    <\beta<\min\cbrace{\theta,\tfrac12},
\]
and $w\in RH_{r}(0,T)$, where $r=(1-p(\frac12-\beta))^{-1}$.
Extend $w$ to $\R_+$ by repeated even reflection at
$T,2T,\ldots$, which yields a weight in $A_{p/2}(\R_+)$ and $RH_r(\R_+)$ with comparable weight characteristics. 

We show that the extension of $K$ by zero to $\Delta$ satisfies the $C_\theta$-assumption
of Theorem~\ref{thm:abstract-kernel} with exponent $\beta$. Fix $s\in(0,T)$
and $x\in X$ with $\nrm{x}_X=1$, put $a:=T-s$, and $F:=K_s(\cdot)x$.
For $h\in(0,1)$ let $I_h:=((1-h)a,a)$. It suffices to show that
\begin{equation}\label{eq:kernel-boundary}
    \nrm{F}_{\ga(I_h;Y)}\lesssim_\beta h^\beta(C_0+C_\theta).
\end{equation}
Indeed, for $\lambda\in(0,1)$, taking $h=\frac{\lambda}{1+\lambda}$
gives $I_h=(\frac{a}{1+\lambda},a)$ and hence
\[
    \nrmb{F-F((1+\lambda)\cdot)}_{\ga(\R_+;Y)}
    \leq C_\theta\lambda^\theta+\nrm{F}_{\ga(I_h;Y)}
    \lesssim_\beta\lambda^\beta(C_0+C_\theta).
\]

Let $0<h<\frac12$ and define the unitary operator $U_h\colon L^2(\R_+)\to L^2(\R_+)$ by
\[
    U_hg(t):=\sqrt{1-h}\cdot g((1-h)t),\qquad t>0.
\]
By the substitution $r=(1-h)t$ and the definition of $C_\theta$,
\begin{align*}
    \nrm{F-U_hF}_{\ga(0,a;Y)}
    &\leq (1-\sqrt{1-h})\nrm{F}_{\ga(0,a;Y)}
        +\nrmb{F(\tfrac{\cdot}{1-h})-F}_{\ga(0,(1-h)a;Y)}\\
    &\leq h C_0+\brb{\tfrac{h}{1-h}}^\theta C_\theta
    \lesssim h^\beta(C_0+C_\theta).
\end{align*}
Since
\[
    (1-h)I_h=\big((1-h)^2a,(1-h)a\big)\subseteq I_{2h}\setminus I_h,
\]
we have by  Cauchy--Schwarz
\[
    \nrm{g+U_hg}_{L^2(I_h)}^2
    \leq 2\big(\nrm{g}_{L^2(I_h)}^2+\nrm{g}_{L^2((1-h)I_h)}^2\big)
    \leq 2\nrm{g}_{L^2(I_{2h})}^2.
\]
Thus, writing $2F=(F+U_hF)+(F-U_hF)$, the ideal property gives
\[
    \nrm{F}_{\ga(I_h;Y)}
    \leq 2^{-1/2}\nrm{F}_{\ga(I_{2h};Y)}
        +\tfrac12\nrm{F-U_hF}_{\ga(0,a;Y)}.
\]
For $\eps\in(0,\frac12)$ set
\[
    M_\eps:=\sup_{\eps\leq h<1}h^{-\beta}\nrm{F}_{\ga(I_h;Y)}
    \leq\eps^{-\beta}C_0.
\]
Using the preceding estimates for $h<\frac12$ and the $C_0$-bound
for $h\geq\frac12$, we obtain
\[
    M_\eps\leq 2^{\beta-1/2}M_\eps+C(C_0+C_\theta).
\]
Since $\beta<\frac12$, absorption and letting $\eps\downarrow0$
give \eqref{eq:kernel-boundary}. Since $K_s=0$ for $s\geq T$, the assertion now follows from Theorem~\ref{thm:abstract-kernel}
applied to the zero extensions of $K$ and $f$.
\end{proof}

\section{Sectorial operators and square function estimates}\label{sec:analytic-semigroups}

Before turning to applications of Theorem~\ref{thm:abstract-kernel} to stochastic partial differential equations,
we collect some facts about sectorial operators and
the functional calculus in Subsection \ref{subsec:sectorial}. 
In Subsection \ref{subsec:SQFE}, we prove that an upper square
function estimate for a bounded $C_0$-semigroup $(\ee^{-tA})_{t\geq0}$
implies that $A$ is almost $\ga$-sectorial of angle strictly smaller
than $\frac{\pi}{2}$. This, in particular, yields generalisations of results by Le Merdy \cite{Le12} and by Agresti and Veraar \cite{AV20}.

\subsection{Sectorial operators}\label{subsec:sectorial}
For proofs and references, we refer to \cite[Chapter~10 and Appendix~G]{HNVW17}, \cite[Chapter~15]{HNVW24}
and \cite[Chapters~4 and~5]{KLW23}. 

For $0<\sigma<\pi$, define the sector
$$\Sigma_\sigma:=\cbrace{z\in\C\setminus\{0\}:\abs{\arg z}<\sigma}.$$
Let $A$ be a closed, densely defined operator on a Banach space $X$. We call $A$ \emph{sectorial} if  $\sigma(A) \subseteq \overline{\Sigma}_\sigma$ for some $\sigma\in(0,\pi)$ and
\[
    \sup_{\lambda\in\C\setminus\overline{\Sigma}_\sigma}
    \nrm{\lambda R(\lambda,A)}_{X\to X}<\infty.
\]
The infimum of all such $\sigma$ is denoted by $\omega(A)$.

\begin{definition}
    Let $A$ be a sectorial operator on $X$.
    \begin{enumerate}[label=\normalfont(\roman*)]
        \item We call $A$ \emph{ $\ga$-sectorial} if for some $\sigma\in(0,\pi)$  with $\sigma(A) \subseteq \overline{\Sigma}_\sigma$ 
 the family
\begin{equation*}
    \cbrace{\lambda  R(\lambda,A):
        \lambda\in\C\setminus\overline{\Sigma}_\sigma}
\end{equation*}
is  $\ga$-bounded. The infimum of the
admissible angles is denoted by $\omega_\gamma(A)$.
        \item We call $A$ \emph{almost $\ga$-sectorial} if for some $\sigma\in(0,\pi)$  with $\sigma(A) \subseteq \overline{\Sigma}_\sigma$ 
 the family
\begin{equation*}
    \cbrace{\lambda A R(\lambda,A)^2:
        \lambda\in\C\setminus\overline{\Sigma}_\sigma}
\end{equation*}
is  $\ga$-bounded. The infimum of the
admissible angles is denoted by $\tilde{\omega}_\gamma(A)$.
    \end{enumerate}
Similarly, one can define (almost) $R$-sectoriality.
\end{definition}

For almost $\ga$-sectoriality we refer to Kalton and Weis
\cite[Section~7]{KW16} and for almost $R$-sectoriality to
Kalton, Kunstmann and Weis \cite[Section~3]{KKW06}.

Every $\ga$-sectorial operator $A$ is almost $\ga$-sectorial with
$\tilde\omega_\gamma(A)\leq\omega_\gamma(A)$, since
\[
    \lambda A R(\lambda,A)^2
    =\lambda R(\lambda,A)\big(\lambda R(\lambda,A)-I\big).
\]
Moreover, every almost $\ga$-sectorial operator $A$ satisfies
$\omega(A)\leq\tilde\omega_\gamma(A)$.
Indeed, using
$$\frac{\dd}{\dd z}[zR(z,A)]=-AR(z,A)^2$$ and integrating along the circle
of radius $\abs{\lambda}$ from $-\abs{\lambda}$ to $\lambda$, on the arc
outside $\Sigma_\sigma$, gives
\[
    \nrm{\lambda R(\lambda,A)}_{\mc L(X)}
    \leq \sup_{r>0}\,\nrm{r(r+A)^{-1}}_{\mc L(X)}
       +\pi\sup_{z\in\C\setminus\overline{\Sigma}_\sigma}
                    \nrm{zAR(z,A)^2}_{\mc L(X)},
    \qquad \lambda\in\C\setminus\overline{\Sigma}_\sigma.
\]

For $\omega(A)<\sigma<\pi$, let $H^\infty(\Sigma_\sigma)$ denote the
space of bounded holomorphic functions on $\Sigma_\sigma$, equipped with
the supremum norm. Let $H^1(\Sigma_\sigma)$ denote the space of
holomorphic functions $\varphi\colon\Sigma_\sigma\to\C$ for which
\[
    \nrm{\varphi}_{H^1(\Sigma_\sigma)}
    :=\sup_{\abs{\theta}<\sigma}
      \int_0^\infty \abs{\varphi(t\ee^{\ii\theta})}\tfrac{\dd t}{t}<\infty.
\]
For $\varphi\in H^1(\Sigma_\sigma)$, the Dunford calculus defines
\[
    \varphi(A):=\frac{1}{2\pi\ii}\int_{\partial\Sigma_\nu}
        \varphi(z)R(z,A)\dd z,\qquad \omega(A)<\nu<\sigma,
\]
where $\partial\Sigma_\nu$ is positively oriented. 

\begin{definition}
    Let $A$ be a sectorial operator on $X$. We say that $A$ has
a \emph{bounded $H^\infty$-calculus} if for some $\omega(A)< \sigma<\pi$   we have
\[
    \nrm{\varphi(A)}_{X \to X}\lesssim \nrm{\varphi}_{H^\infty(\Sigma_\sigma)},
    \qquad \varphi\in H^1(\Sigma_\sigma)\cap H^\infty(\Sigma_\sigma).
\]
The infimum of the
admissible angles is denoted by $\omega_{H^\infty}(A)$.
\end{definition}

If $A$ has a bounded $H^\infty$-calculus, then $A$ is almost
$\ga$-sectorial. If, in addition, $X$ has the triangular contraction
property, as is the case for $\UMD$ spaces, then $A$ is
$\ga$-sectorial.

For $\alpha>0$, the fractional power $A^\alpha$ is defined by applying the
extended functional calculus to $z\mapsto z^\alpha$, with regulariser
$z\mapsto(1+z)^{-m}$ for any integer $m>\alpha$.
For $0<\alpha<1$ we have $D(A)\subseteq D(A^\alpha)$ and
\[
    A^\alpha x=\frac{\sin(\pi\alpha)}{\pi}
        \int_0^\infty s^{\alpha-1}(s+A)^{-1}Ax\dd s,
    \qquad x\in D(A).
\]
If $\omega(A)<\frac{\pi}{2}$, then the operators $A^\alpha\ee^{-tA}$ are bounded for $t>0$ and
$$(tA)^\alpha\ee^{-tA}=\psi_\alpha(tA),\qquad \psi_\alpha(z):=z^\alpha\ee^{-z}.$$

\medskip
 
Now suppose that $-A$ generates a bounded $C_0$-semigroup, denoted by $(\ee^{-tA})_{t\geq 0}$. Then
$$\cbrace{\lambda\in\C:\re\lambda<0}\subseteq\rho(A)$$ and we have the following  Laplace transform representation of the resolvent
\begin{equation}\label{eq:Laplace}
    R(\lambda,A)x
    =-\int_0^\infty \ee^{\lambda t}\ee^{-tA}x\dd t,
    \qquad \re\lambda < 0,\quad x\in X.
\end{equation}
Moreover, denoting
$M:=\sup_{t\geq0}\nrm{\ee^{-tA}}_{X\to X}$, we have for $0<\delta<\frac{\pi}{2}$
\[
    \sup_{\lambda\in\C\setminus\overline{\Sigma}_{{\pi/2}+\delta}}
    \nrm{\lambda R(\lambda,A)}_{X\to X}
    \leq \frac{M}{\sin\delta}.
\]
So $A$ is sectorial with $\omega(A)\leq\frac{\pi}{2}$.

Furthermore, we record the following alternative representation formula for fractional powers in terms of the semigroup: for all $\alpha\in (0,1)$ and $x\in D(A)$ we have
\begin{equation}\label{eq:frac_rep}
    A^\alpha x = \frac{1}{\Gamma(-\alpha)}\int_0^\infty s^{-\alpha-1} (\ee^{-sA}x-x) \dd s
\end{equation}
see, e.g., \cite[p.~260]{Yo95}.

\subsection{Square function estimates}\label{subsec:SQFE}
Let $A$ be a sectorial operator on $X$. When $X=L^q(S)$ with
$1\leq q<\infty$, the $\ga$-norm recovers the classical square
function norm. That is, for $\omega(A)<\sigma<\pi$,
$\varphi\in H^1(\Sigma_\sigma)$ and $x\in D(A)\cap R(A)$,
\eqref{eq:squarefungamma} gives
\[
    \nrm{t\mapsto\varphi(tA)x}_{\ga(\R_+,\,\frac{{\rm d} t}{t};L^q(S))}
    \eqsim_q
    \nrmB{\brB{\int_0^\infty
        \abs{\varphi(tA)x}^2\,\frac{{\rm d} t}{t}}^{1/2}}_{L^q(S)}.
\]
Accordingly, also on a general Banach space $X$, we call the
$\ga$-norm on the left-hand side a
square function.

We recall the following two square function estimates,
see \cite[Theorem~10.4.16(1)]{HNVW17} and
\cite[Proposition~5.1.4]{KLW23}, respectively, where in the
latter we use the standard reduction to the part of $A$ in
$\overline{R(A)}$, see
\cite[Proposition~10.1.8]{HNVW17}.

\begin{theorem}\label{thm:sectorial-square-functions}
Let $A$ be a sectorial operator on $X$.
\begin{enumerate}[label=\normalfont(\roman*)]
\item \label{it:secsquare1} Suppose  $A$ has a bounded $H^\infty$-calculus and $X$ has finite cotype.  Take $\omega_{H^\infty}(A)<\sigma<\pi$. For all $\varphi\in H^1(\Sigma_\sigma)$  and $x\in D(A)\cap R(A)$  we have
\[
    \nrm{t\mapsto\varphi(tA)x}_{\ga(\R_+,\frac{\ddn t}{t};X)}
    \lesssim_{X,A,\sigma} \nrm{\varphi}_{H^1(\Sigma_\sigma)} \nrm{x}_X.
\]
\item \label{it:secsquare2} Suppose $A$ is almost $\ga$-sectorial  and take $\tilde\omega_\gamma(A)<\sigma<\pi$.
For all $0 \neq \varphi,\psi\in H^1(\Sigma_\sigma)$ and $x \in D(A) \cap R(A)$ we have
\[
    \nrm{t\mapsto\varphi(tA)x}_{\ga(\R_+,\frac{\ddn t}{t};X)}
    \lesssim_{A,\sigma,\psi} \nrm{\varphi}_{H^1(\Sigma_\sigma)}\nrm{t\mapsto\psi(tA)x}_{\ga(\R_+,\frac{\ddn t}{t};X)}.
\]
\end{enumerate}
\end{theorem}

For a bounded $C_0$-semigroup, a single square function estimate as in Theorem~\ref{thm:sectorial-square-functions}\ref{it:secsquare1}
can itself yield the almost $\ga$-sectoriality assumed in
Theorem~\ref{thm:sectorial-square-functions}\ref{it:secsquare2}. In fact, the
estimate below gives an angle strictly smaller than $\frac{\pi}{2}$.

\begin{theorem}\label{thm:autonomous-almost-sectorial}
Let $-A$ generate a bounded $C_0$-semigroup on a Banach space $X$ and $\alpha \in (0,1)$. Suppose there is a $C>0$ such that for all $x \in D(A)$
\begin{equation*}
\nrm{t\mapsto t^{\alpha-1/2}A^{\alpha}\ee^{-tA}x}_{\ga(\R_+;X)}
    \leq C \nrm{x}_{X}.
\end{equation*}
Then $A$ is almost $\gamma$-sectorial with $\tilde{\omega}_\gamma(A) < \frac\pi{2}$. In particular, $-A$ generates an analytic semigroup and for $\tilde{\omega}_\gamma(A) < \sigma <\frac\pi{2}$ and all $\varphi \in H^1(\Sigma_\sigma)$  we have
\begin{equation*}
\nrm{t\mapsto\varphi(tA)x}_{\ga(\R_+,\frac{\ddn t}{t};X)}
    \lesssim_{A, \alpha, \sigma} C \,\nrm{\varphi}_{H^1(\Sigma_\sigma)} \nrm{x}_{X},  \qquad x\in X.
\end{equation*}
\end{theorem}

Theorem \ref{thm:autonomous-almost-sectorial} for $\alpha=\frac12$ recovers the analyticity shown by Agresti and Veraar in \cite[Proposition~4.5]{AV20}. In fact, by (the proof of) \cite[Proposition 4.2.4]{KLW23}, we even know that for $0<\sigma<\frac{\pi}{2}-\tilde\omega_\gamma(A)$ the family
\[
\{zAe^{-zA}:z \in \Sigma_\sigma\}
\]
is $\gamma$-bounded.

If the square function also satisfies a lower estimate, we recover
the $H^\infty$-calculus conclusion of Le Merdy's theorem without
assuming Pisier's contraction property~$(\alpha)$ or analyticity of the semigroup \cite[Theorem~1.1 and Section~4.3]{Le12}, see also \cite[Theorem~10.4.28]{HNVW17}.

\begin{corollary}\label{cor:autonomous-Hinfty}
Let $-A$ generate a bounded $C_0$-semigroup on a Banach space $X$ and $\alpha \in (0,1)$. Suppose  that
\begin{equation*}
\nrm{t\mapsto t^{\alpha-1/2}A^{\alpha}\ee^{-tA}x}_{\ga(\R_+;X)}
    \eqsim \nrm{x}_{X}, \qquad x \in D(A)\cap R(A).
\end{equation*}
Then $A$ has a bounded $H^\infty$-calculus with
$\omega_{H^\infty}(A)<\tfrac{\pi}{2}.$
\end{corollary}

\begin{proof}
By the standard reduction to the part of $A$ in $\overline{R(A)}$,
we may assume that $A$ is injective and has dense range,
see \cite[Propositions~10.1.8 and~10.2.11]{HNVW17}. The upper square
function estimate then extends to $D(A)$ by approximation.
By Theorem~\ref{thm:autonomous-almost-sectorial} we may choose
$\tilde\omega_\gamma(A)<\sigma<\frac{\pi}{2}$.
The assertion follows from \cite[Theorem~5.1.6]{KLW23} applied with
$\varphi(z)=\psi(z)=z^\alpha\ee^{-z}$.
\end{proof}

We prove Theorem~\ref{thm:autonomous-almost-sectorial} in two steps.
We first use the square function to obtain almost $\gamma$-sectoriality of a bad angle $\frac{\pi}{2}+\delta$. Our argument is inspired by the proof of
\cite[Proposition~3.3]{Le04} for $L^q$-valued square functions.  To be able to improve the angle afterwards, we keep track of how the resulting
$\ga$-bound grows as $\delta\downarrow0$. For a similar argument in which quantitative $R$-bounds for
Laplace transforms are used to enlarge the half-plane of
$R$-boundedness of the resolvent, see Haak, van Neerven and
Veraar \cite[Theorems~3.1 and~3.2]{HNV07}.

\begin{lemma}\label{lem:autonomous-almost-sectorial}
Let $-A$ generate a bounded $C_0$-semigroup on a Banach space $X$ and $\alpha \in (0,1)$. Suppose there is a $C>0$ such that for all $x \in D(A)$
\begin{equation*}
\nrm{t\mapsto t^{\alpha-1/2}A^{\alpha}\ee^{-tA}x}_{\ga(\R_+;X)}
    \leq C \nrm{x}_{X}.
\end{equation*}
Then $A$ is almost $\gamma$-sectorial with $\tilde{\omega}_\gamma(A) \leq \frac\pi{2}$. Moreover, for all $0<\delta<\frac{\pi}{2}$ we have
\[
    \ga\brb{\cbrace{\lambda A R(\lambda,A)^2:
             \abs{\arg\lambda}\geq\tfrac{\pi}{2}+\delta}}
    \lesssim_\alpha C\delta^{\alpha-2}.
\]
\end{lemma}

\begin{proof}
Since $-A$ generates a bounded $C_0$-semigroup, $A$ is sectorial
with $\omega(A)\leq\frac{\pi}{2}$. 
Let $T\colon X\to\ga(\R_+;X)$ be the bounded
extension of
$$
Tx:= \brb{t\mapsto t^{\alpha-1/2}A^{\alpha}\ee^{-tA}x},\qquad x \in D(A).
$$
Let $T_h\colon X \to X$ be given by $(Tx)h$. Fix $x_1,\ldots,x_N\in X$ and unit vectors $h_1,\ldots,h_N\in L^2(\R_+)$. 
Let $e_1,\ldots,e_M \in L^2(\R_+)$ be an orthonormal basis of the span of the $h_n$ and let $(\gamma_n)_{n=1}^N$ and $(\gamma_m')_{m=1}^M$ be independent Gaussian sequences. Define 
$$G:=\sum_{m=1}^M\ga'_m e_m.$$
For each $n=1,\ldots,N$, let
\[
    g_n:= \ip{G,h_n}_{L^2(\R_+)},
    \qquad G_n^\perp:=G-g_nh_n
\]
and note that $g_n$ is a standard Gaussian, which is independent of $G_n^\perp$. Therefore, we have
\[
    \E'\Big(\frac{\overline{g_n}}{|g_n|}G\Big) 
    = \E'(|g_n|h_n) + \E'\Big(\frac{\overline{g_n}}{|g_n|}\Big) \E'(G_n^\perp)
    = (\E|\ga_1|)h_n.
\]
Using this identity, the definition of the $\gamma(\R_+;X)$-norm and the boundedness of $T$, we have
\begin{align*}
\E\Big\|\sum_{n=1}^N \ga_n T_{h_n}x_n\Big\|_X^2  
    &\leq (\E|\ga_1|)^{-2}\, \E'\E\Big\|\sum_{n=1}^N
        \ga_n\frac{\overline{g_n}}{|g_n|}(Tx_n)G\Big\|_X^2\\
    &= (\E|\ga_1|)^{-2}\, \E\E'\Big\|\sum_{m=1}^M \ga'_m
        \Big(T\sum_{n=1}^N \ga_nx_n\Big)e_m\Big\|_X^2\\
    &\leq (\E|\ga_1|)^{-2}\, \E\Big\|T\sum_{n=1}^N \ga_nx_n\Big\|_{\ga(\R_+;X)}^2
    \leq (\E|\ga_1|)^{-2}\, C^2\,\E\Big\|\sum_{n=1}^N \ga_nx_n\Big\|_X^2.
\end{align*}
Thus, the family
$
\cbrace{T_h:\nrm{h}_{L^2(\R_+)}\leq 1} \subseteq \mc{L}(X)
$
is $\gamma$-bounded.

For $\re\mu>0$, let
\[
    h_\mu(t):=\mu^{1-\alpha}t^{1/2-\alpha}\ee^{-\mu t},\qquad t \in \R_+,
\]
for which we have 
\[
    \nrm{h_\mu}_{L^2(\R_+)}
    = \frac{\Gamma(2-2\alpha)^{1/2}}
           {(2\cos(\arg\mu))^{1-\alpha}}.
\]
By \eqref{eq:Laplace} we have for $x \in D(A)$
\[
    T_{h_\mu}x
    = \mu^{1-\alpha}\int_0^\infty
        \ee^{-\mu t}A^\alpha\ee^{-tA}x\dd t
    = -\mu^{1-\alpha}A^\alpha R(-\mu,A)x.
\]
Since both $T_{h_\mu}$ and $A^\alpha R(-\mu,A)$ are bounded
on $X$, the identity extends to all $x\in X$ by density.
Therefore, taking $\nu=-\mu$, and using the Kahane contraction principle \eqref{eq:kahane-contraction}, for $0<\delta<\frac{\pi}{2}$ we obtain
\[
    M_\delta:=\ga\brb{\cbrace{\nu^{1-\alpha}A^\alpha R(\nu,A):
             \abs{\arg\nu}\geq\tfrac{\pi}{2}+\delta}}
    \lesssim_\alpha \frac{C}{(\sin\delta)^{1-\alpha}}
    \lesssim_\alpha C\delta^{\alpha-1}.
\]

Now fix $\delta\in(0,\frac\pi{2})$ and let
$\Gamma=\partial\Sigma_{\pi/2+\delta/2}$ be positively oriented.
For $|\arg\lambda|\geq\pi/2+\delta$, applying the Dunford calculus to
$z\mapsto \lambda z^{1-\alpha}(\lambda-z)^{-2}$ and multiplying by
$A^\alpha$ gives, by \cite[Proposition 15.1.12(2)]{HNVW24},
\[
    \lambda A R(\lambda,A)^2
    = \frac{1}{2\pi\ii}\int_\Gamma
        \frac{\lambda}{(\lambda-z)^2}\,
        z^{1-\alpha}A^\alpha R(z,A)\dd z.
\]
 Since the angle between $\lambda$ and either ray of
$\Gamma$ is at least $\frac{\delta}{2}$, we have
\[
    \int_\Gamma \frac{|\lambda|}{|\lambda-z|^2}\,|\ddn z|
    \lesssim \delta^{-1}.
\]
Hence, since $\ga$-bounds are preserved by taking absolute convex hulls, we have,
\[
    \ga\brb{\cbrace{\lambda A R(\lambda,A)^2:
                    |\arg\lambda|\geq \tfrac{\pi}{2}+\delta}}
    \lesssim  \delta^{-1}{M_{\delta/2}}
    \lesssim_\alpha C\delta^{\alpha-2},
\]
finishing the proof.
\end{proof}
\begin{remark}
The first part of the proof of
Lemma~\ref{lem:autonomous-almost-sectorial} shows that for any
bounded operator $T\colon X\to\ga(\R_+;X)$, the family
\[
    \cbrace{x\mapsto (Tx)h:\nrm{h}_{L^2(\R_+)}\leq1}
\]
is $\ga$-bounded. For related results under additional geometric
assumptions, see the proof of \cite[Corollary~3.19]{HK06},
\cite[Theorem~5.4]{NW08} and \cite[Corollary~5.10]{HH17}.
\end{remark}

The following Neumann series argument uses the $\delta^{\alpha-2}$-bound
in Lemma~\ref{lem:autonomous-almost-sectorial} to obtain the announced improvement of the almost $\gamma$-sectoriality angle.

\begin{lemma}\label{lem:almost-sectorial-angle}
Let $A$ be an almost $\gamma$-sectorial operator on a Banach space $X$ with
$\tilde{\omega}_\gamma(A)\leq\frac{\pi}{2}$. Suppose there
is a $\phi\colon (0,\frac{\pi}{2}) \to \R_+$ such that
\[
    \ga\brb{\cbrace{\lambda A R(\lambda,A)^2:
             \abs{\arg\lambda}\geq\tfrac{\pi}{2}+\delta}}
    \leq \phi(\delta), \qquad \delta \in (0,\tfrac{\pi}{2})
\]
and $\liminf_{\delta \to 0} \delta^2 {\phi(\delta)}=0$.
Then $\tilde{\omega}_\gamma(A)<\frac{\pi}{2}$.
\end{lemma}

\begin{proof}
Choose $\delta\in(0,\frac{\pi}{10})$ such that
$4\delta^2\phi(\delta)\leq\frac12$ and put $c:=4\sin^2\delta$.
Since
\[
    \ga\brb{\cbrace{c\cdot \mu A R(\mu,A)^2:
        \abs{\arg\mu}\geq\tfrac{\pi}{2}+\delta}}
    \leq c\phi(\delta)\leq\tfrac12,
\]
a Neumann series argument yields 
\begin{equation}\label{eq:neumann}
    \ga\brb{\cbraceb{(I+c\cdot \mu A R(\mu,A)^2)^{-1}:
        \abs{\arg\mu}\geq\tfrac{\pi}{2}+\delta}}
    \leq 2.
\end{equation}
Let $\frac{\pi}{2}-\delta<\arg\lambda<\frac{\pi}{2}+\delta$ and put
$\mu=\ee^{2i\delta}\lambda$ and $\nu=\ee^{4i\delta}\lambda$ and note that $$\arg(\mu) \geq \tfrac{\pi}{2}+\delta \qquad \text{and} \qquad \arg(\nu) \geq \tfrac{\pi}{2}+\delta.$$ Since $\lambda\nu=\mu^2$
and $\lambda+\nu=(2-c)\mu$, we have
\[
    (\lambda-A)R(\mu,A)(\nu-A)R(\mu,A)=I+c\cdot \mu A R(\mu,A)^2.
\]
Since the right-hand side is invertible by \eqref{eq:neumann},  this shows that $\lambda\in\rho(A)$.  By the resolvent identity, we have 
\[
    \begin{aligned}
        D_\lambda
        :=\lambda R(\lambda,A)-\nu R(\nu,A) 
        &=(\nu-\lambda)A R(\lambda,A)R(\nu,A) \\
        &=\frac{\nu-\lambda}{\mu}\,
            \mu A R(\mu,A)^2
            \big(I+c\cdot\mu A R(\mu,A)^2\big)^{-1}.
    \end{aligned}
\]
Since $(\nu-\lambda)/\mu=2i\sin(2\delta)$ only depends on $\delta$,
\eqref{eq:neumann} and the hypothesis imply that
\[
\cbraceb{D_\lambda: \tfrac{\pi}{2}-\delta<\arg\lambda<\tfrac{\pi}{2}+\delta}
\]
is $\gamma$-bounded. Also $A R(\lambda,A)-A R(\nu,A)=D_\lambda$, so
    \begin{align*}
        D_\lambda^2
        &=\big(\lambda R(\lambda,A)-\nu R(\nu,A)\big)
          \big(A R(\lambda,A)-A R(\nu,A)\big) \\
        &=\lambda A R(\lambda,A)^2+\nu A R(\nu,A)^2
          -\frac{\lambda+\nu}{\nu-\lambda}D_\lambda.
    \end{align*}
As $$\frac{\lambda+\nu}{\nu-\lambda}=\frac{2\mu \cos(2\delta)}{2i\mu\sin(2\delta)} =-i\cdot \frac{\cos(2\delta)}{\sin(2\delta)}$$ only depends on $\delta$, using the assumption this shows that  
\[
\cbraceb{\lambda A R(\lambda,A)^2: \tfrac{\pi}{2}-\delta<\arg\lambda<\tfrac{\pi}{2}+\delta}
\]
is $\gamma$-bounded. 
Reversing the signs of the rotations gives the estimate for $-\tfrac{\pi}{2}-\delta<\arg\lambda<-\tfrac{\pi}{2}+\delta$.
Hence $\tilde{\omega}_\gamma(A)\leq\frac{\pi}{2}-\delta$.
\end{proof}

We can now give the proof of Theorem~\ref{thm:autonomous-almost-sectorial}.
\begin{proof}[Proof of Theorem~\ref{thm:autonomous-almost-sectorial}]
By Lemma~\ref{lem:autonomous-almost-sectorial}, we may take
$\phi(\delta)=C\delta^{\alpha-2}$ for some $C>0$ in Lemma \ref{lem:almost-sectorial-angle}. Indeed, since $\alpha>0$ we have
$\delta^2\phi(\delta)\to0$ as $\delta\downarrow0$. Hence, we have
\(
    \omega(A)\leq\tilde\omega_\gamma(A)<\tfrac{\pi}{2},
\)
meaning that $-A$ generates a bounded analytic $C_0$-semigroup.

Recall that $\psi_\alpha(z)=z^\alpha\ee^{-z}$. By hypothesis,
for $x\in D(A)$ we have
\[
    \nrm{\psi_\alpha(\cdot A)x}_{\ga(\R_+,\frac{\ddn t}{t};X)}
    =\nrm{t\mapsto t^{\alpha-1/2}A^\alpha\ee^{-tA}x}_{\ga(\R_+;X)}
    \leq C\nrm{x}_X.
\]
Put $x_n:=nA(1+nA)^{-1}x\in D(A)\cap R(A)$.
Since $nA(1+nA)^{-1}\to I$ strongly on $\overline{R(A)}$,
by finite-rank approximation we have
$\psi_\alpha(\cdot A)x_n\to\psi_\alpha(\cdot A)x$
in $\ga(\R_+,\frac{\ddn t}{t};X)$.
By Theorem~\ref{thm:sectorial-square-functions}\ref{it:secsquare2}
applied to $x_n-x_m$, the same holds with $\psi_\alpha$
replaced by $\varphi\in H^1(\Sigma_\sigma)$.
Passing to the limit in the comparison estimate for $x_n$,
we obtain
\[
    \nrm{\varphi(\cdot A)x}_{\ga(\R_+,\frac{\ddn t}{t};X)}
    \lesssim_{A,\alpha,\sigma}
    C\nrm{\varphi}_{H^1(\Sigma_\sigma)}\nrm{x}_X.
\]
The estimate extends to $X$ by density of $D(A)$.
\end{proof}

We conclude this section with a finite-time version of a specific case of
Theorem~\ref{thm:autonomous-almost-sectorial}, which will be
useful in Section~\ref{sec:autonomous-smr}. Note that on finite
time intervals we cannot expect $\tilde\omega_\ga(A)<\frac\pi2$,
as can be seen by taking $A=\ii I$.

\begin{corollary}\label{cor:autonomous-almost-sectorial-finite}
Let $-A$ generate a bounded $C_0$-semigroup on a Banach space $X$,
$\alpha\in(0,1)$ and $T\in(0,\infty)$. Suppose there is a $C\geq1$
such that for all $x\in D(A)$
\begin{equation*}
    \nrm{t\mapsto t^{\alpha-1/2}A^\alpha\ee^{-tA}x}_{\ga(0,T;X)}
    \leq C\nrm{x}_X.
\end{equation*}
Then $-A$ generates an analytic semigroup and for all $\beta>0$
we have
\begin{equation*}
    \nrm{t\mapsto t^{\beta-1/2}A^\beta\ee^{-tA}x}_{\ga(0,T;X)}
    \lesssim_{A,\alpha,\beta,T}C\nrm{x}_X,\qquad x\in X.
\end{equation*}
\end{corollary}
\begin{proof}
Put $B:=T^{-1}+A$. Fix $x\in D(A)$ and note that
\[
    \ee^{-tA}x
    =A^{1-\alpha}B^{-1}A^\alpha\ee^{-tA}x
    +T^{-1}\Big(B^{-1}x-\int_0^t \ee^{-sA}AB^{-1}x\dd s\Big).
\]
Since $A^{1-\alpha}B^{-1}$ and $AB^{-1}$ are bounded and
$\nrm{t\mapsto t^{\alpha-1/2}\one_{(s,T)}(t)}_{L^2(0,T)}\leq T^\alpha/\sqrt{2\alpha}$,
the hypothesis and the triangle inequality yield
\[
    \nrm{t\mapsto t^{\alpha-1/2}\ee^{-tA}x}_{\ga(0,T;X)}
    \lesssim_{A,\alpha,T} C\nrm{x}_X.
\]
By the representation formula \eqref{eq:frac_rep},
$B^\alpha-A^\alpha$ extends to a bounded operator on $X$.
Since
\[
    B^\alpha\ee^{-tB}x
    =\ee^{-t/T}\big(A^\alpha\ee^{-tA}x
    +(B^\alpha-A^\alpha)\ee^{-tA}x\big),
\]
the ideal property and the hypothesis yield
\[
    \nrm{t\mapsto t^{\alpha-1/2}B^\alpha\ee^{-tB}x}_{\ga(0,T;X)}
    \lesssim_{A,\alpha,T}C\nrm{x}_X.
\]

To extend this estimate to $\R_+$, put
$F(t):=t^{\alpha-1/2}B^\alpha\ee^{-tB}x$. For $t\in(\frac{T}{2},T)$ and $n\geq1$,
we have
\[
    F(t+nT/2)
    =\Big(1+\frac{nT}{2t}\Big)^{\alpha-1/2}
        \ee^{-nTB/2}F(t).
\]
Thus, by the ideal property,
\begin{align*}
    \nrm{F}_{\ga(\R_+;X)}
    &\lesssim_A \sum_{n=0}^\infty
        (1+n)^{1/2}\ee^{-n/2}\nrm{F}_{\ga(0,T;X)}
    \lesssim_{A,\alpha,T} C\nrm{x}_X.
\end{align*}
By Theorem~\ref{thm:autonomous-almost-sectorial} applied to $B$,
we have $\tilde\omega_\ga(B)<\frac\pi2$. In particular, $-B$
generates a bounded analytic semigroup and hence $-A$ generates
an analytic semigroup.

Finally, let $\beta>0$ and choose
$\tilde\omega_\ga(B)<\sigma<\frac\pi2$.
Since $\psi_\beta\in H^1(\Sigma_\sigma)$, Theorem~\ref{thm:autonomous-almost-sectorial} yields
\[
    \nrm{t\mapsto\psi_\beta(tB)x}_{\ga(\R_+,\frac{\ddn t}{t};X)}
    \lesssim_{A,\alpha,\beta,T}C\nrm{x}_X,\qquad x\in X.
\]
Since $A^\beta B^{-\beta}$ is bounded and
\[
    t^\beta A^\beta\ee^{-tA}
    =\ee^{t/T}A^\beta B^{-\beta}\psi_\beta(tB),
    \qquad t\in(0,T),
\]
the desired estimate follows from the ideal property.
\end{proof}

\section{Stochastic maximal regularity for autonomous operators}\label{sec:autonomous-smr}

In this section we combine Theorems~\ref{thm:abstract-stochastic-kernel}
and~\ref{thm:autonomous-almost-sectorial} to prove
Theorem~\ref{thm:mainintro} for an $H$-cylindrical Brownian motion
on an arbitrary time interval $(0,T)$. The proof also yields
estimates with time weights, cf.~\cite{AV20,LV21}.
In Subsection~\ref{subsec:autonomous-time} we will use a variant of the factorisation method of Da Prato, Kwapie\'n and Zabczyk \cite{DPKZ87} to obtain additional temporal
regularity of the stochastic convolution.

\subsection{Characterisation by the upper square function estimate}
\label{subsec:autonomous-characterisation}

Let $H$ be a Hilbert space and $W_H$ an $H$-cylindrical Brownian motion as in Subsection~\ref{sec:stoch-int}.
Let $X$ be a $\UMD$ Banach space of type~$2$ and suppose that
$-A$ generates a bounded $C_0$-semigroup $(S(t))_{t\geq0}:=(\ee^{-tA})_{t\geq 0}$ on $X$.

Let $T\in(0,\infty]$, $p\in[2,\infty)$ and $w\in A_{p/2}(0,T)$.
For $g\in L^p_{\mathscr P}(\Omega\times(0,T),w;\ga(H,X))$
we consider the stochastic Cauchy problem
\begin{equation}\label{eq:SPDE}
\left\{\begin{aligned}
    & \dd u + Au \dd t = g \dd W_H\quad &t\in (0,T),\\
    &u(0)=0.
\end{aligned}  
\right.
\end{equation}
Its unique mild solution is given by the stochastic convolution
\begin{equation}\label{eq:stoch-conv}
    u(t)=(S\diamond g)(t):=\int_0^t S(t-s)g(s)\dd W_H(s).
\end{equation}
This integral is well defined for every $t\in(0,T)$.
Indeed, by the It\^o isomorphism, type~$2$ of $X$ and the
ideal property of $\ga$-radonifying operators, we have
\[
    \nrm{(S\diamond g)(t)}_{L^p(\Omega;X)}
    \lesssim_{p,X,A}
    \nrm{g}_{L^p(\Omega;L^2(0,t;\ga(H,X)))}.
\]
The right-hand side is finite by the embedding
$L^p(0,t,w)\hookrightarrow L^2(0,t)$, which follows from
H\"older's inequality if $p>2$ and from
$w^{-1}\in L^\infty(0,t)$ if $p=2$.

\begin{definition} \label{def:autonomous-smr}Let $p\in [2,\infty)$ and $T\in (0,\infty]$. We say that $A$ has  \emph{stochastic maximal $L^p$-regularity on $(0,T)$} if there exists a constant $C>0$ such that for all $g\in L^p_{\mathscr P}( \Omega\times (0,T);\ga(H,X))$ the mild solution $u$ of \eqref{eq:SPDE} belongs to $D(A^\frac{1}{2})$ a.e. on $ \Omega \times (0,T)$ and satisfies
\begin{equation*}
    \|A^\frac{1}{2} u\|_{L^p( \Omega\times (0,T);X )}\leq C \|g\|_{L^p( \Omega\times (0,T);\ga(H,X))}. 
\end{equation*}
\end{definition}

To motivate the gain of half a power of $A$ in the definition
of stochastic maximal regularity, consider the scalar case
$X=\C$, $H=\R$ and $A=\lambda I$ with $\lambda>0$.
For $p=2$ and $T=\infty$, Young's inequality and the It\^o isometry yield
\begin{align*}
    \nrm{S\ast f}_{L^2(\R_+)}
    &\leq \nrm{S}_{L^1(\R_+)}\nrm{f}_{L^2(\R_+)}
    =\tfrac{1}{\lambda}\nrm{f}_{L^2(\R_+)},\\
    \nrm{S\diamond g}_{L^2(\Omega\times\R_+)}
    &=\nrm{S}_{L^2(\R_+)}\nrm{g}_{L^2(\Omega\times\R_+)}
    =\tfrac{1}{\sqrt{2\lambda}}\nrm{g}_{L^2(\Omega\times\R_+)}.
\end{align*}
Thus, in order to obtain estimates uniform in $\lambda>0$,
we can gain a full power of $A$ in the deterministic case,
but only half a power of $A$ in the stochastic case.

\begin{remark}
Agresti and Veraar \cite[Definition~3.7]{AV25} use a different
formulation of stochastic maximal regularity. In the setting of
\eqref{eq:SPDE} with $T<\infty$ and $w\equiv1$, their definition
requires the estimate
\[
    \nrm{u}_{L^p(\Omega\times(0,T);D(A))}
    \lesssim
    \nrm{g}_{L^p(\Omega\times(0,T);\ga(H,X_{1/2}))},
\]
where $X_{1/2}:=[X,D(A)]_{1/2}$ denotes the complex interpolation
space. As discussed in the introduction, applying the preceding
definition with $g$ replaced by $A^{1/2}g$ yields the same
estimate with $X_{1/2}$ replaced by $D(A^{1/2})$.
These spaces coincide if $A$ has a bounded $H^\infty$-calculus.

On Hilbert spaces, analyticity of the semigroup suffices for
stochastic maximal $L^p$-regularity in the sense of Agresti
and Veraar. This can be seen as a stochastic analogue of
de Simon's theorem \cite{Si64}. We refer to \cite{DP82}
and \cite[Theorem~6.12(2)]{DPZ14} for $p=2$ and to
\cite[Theorem~3.13]{AV25} for the general case $p\in[2,\infty)$.

In fact, this can also be deduced from
Theorem~\ref{thm:abstract-stochastic-kernel} as in the proof of
Theorem~\ref{thm:autonomous-smr} below. The key observation is
that on Hilbert spaces, by the semigroup characterisation of
real interpolation,
\[
    \nrm{S(\cdot)x}_{\ga(0,T;D(A))}
    =\nrm{S(\cdot)x}_{L^2(0,T;D(A))}
    \lesssim \nrm{x}_{(X,D(A))_{\frac12,2}}
    \eqsim \nrm{x}_{[X,D(A)]_{\frac12}},
\]
where $(X,D(A))_{\frac12,2}$ denotes the real interpolation space. The corresponding estimate for $t\mapsto tS'(t)x$
follows from analyticity.
\end{remark}

For stochastic maximal $L^p$-regularity in the sense of
Definition~\ref{def:autonomous-smr}, analyticity of the semigroup
alone does not suffice, even on Hilbert spaces, see
\cite[Proposition~5.4]{AV20}.
The following theorem characterises stochastic maximal
$L^p$-regularity on $(0,T)$ in terms of an upper square
function estimate on the same interval. For $H=\R$ and $T=\infty$, the equivalence in the following theorem
is precisely Theorem~\ref{thm:mainintro}.

\begin{theorem}[Characterisation of stochastic maximal regularity] \label{thm:autonomous-smr}
Let $p\in[2,\infty)$, $T\in (0,\infty]$ and let $X$ be a $\UMD$ space satisfying the
$\SA_p$-condition. Suppose that $-A$ generates a bounded $C_0$-semigroup $(S(t))_{t\geq 0}$
on $X$. 
The following are equivalent.
\begin{enumerate}[label=\normalfont(\roman*)]
 \item\label{it:SQFE} $A$ satisfies the upper square function estimate
    \begin{equation*}
        \nrm{t\mapsto A^{\frac12}\ee^{-tA}x}_{\ga(0,T;X)}
        \lesssim \nrm{x}_X,\qquad x\in D(A).
    \end{equation*}
    \item\label{it:SMR} $A$ has stochastic maximal $L^p$-regularity on $(0,T)$.
    \end{enumerate}
Moreover, if these equivalent conditions hold, then for every
$w\in A_{p/2}(0,T)$ and $g\in L^p_{\mathscr P}(\Omega\times(0,T),w;\ga(H,X))$
the mild solution $u$ of \eqref{eq:SPDE} belongs to $D(A^{1/2})$
a.e.\ on $\Omega\times(0,T)$ and satisfies
\begin{equation*}
    \nrm{A^{1/2}u}_{L^p(\Omega\times(0,T),w;X)}
    \lesssim_{p,w,X,A,T}
    \nrm{g}_{L^p(\Omega\times(0,T),w;\ga(H,X))}.
\end{equation*}
\end{theorem}

\begin{proof}
\textit{Step 1: \ref{it:SQFE}$\implies$\ref{it:SMR} and weighted assertion.}
We start by proving the weighted assertion assuming \ref{it:SQFE}.
Taking $w\equiv1$ then yields \ref{it:SMR}.
Fix $w\in A_{p/2}(0,T)$ and
$g\in L^p_{\mathscr P}(\Omega\times(0,T),w;\ga(H,X))$. 

By Theorem~\ref{thm:autonomous-almost-sectorial} if $T=\infty$
and Corollary~\ref{cor:autonomous-almost-sectorial-finite} if $T<\infty$,
both with $\alpha=\frac12$, the semigroup is analytic.
Consider the kernel $K(t,s)=A^{1/2}\ee^{-(t-s)A}$ and note that
\[
    K_s(t)=A^{1/2}\ee^{-tA}
    \quad\text{and}\quad
    -tK_s'(t)=tA^{3/2}\ee^{-tA},
    \qquad 0<t<T-s.
\]
Thus, the same results give, uniformly in $s\in(0,T)$,
\[
    \nrm{t\mapsto K_s(t)x}_{\ga(0,T-s;X)}
    +\nrm{t\mapsto tK_s'(t)x}_{\ga(0,T-s;X)}
    \lesssim_{A,T} \nrm{x}_X,\qquad x\in X.
\]
Here, for $T=\infty$, we have used that
$\psi_\beta(z)=z^\beta\ee^{-z}$ belongs to $H^1(\Sigma_\sigma)$
for all $\beta>0$ and $\sigma\in(0,\frac\pi2)$.
Hence, by Lemma \ref{lem:derivative-C1} and Remark~\ref{rem:derivativeC1-0T}, the constant $C_1$
in Theorem~\ref{thm:abstract-stochastic-kernel} is finite.
The $\SA_p$-condition implies type~$2$, so $X$ has finite cotype $q$ for
some $q\in[2,\infty)$.
Thus, by Theorem~\ref{thm:abstract-stochastic-kernel}
with $\theta=1$, we have
\[
    \nrm{S_Kg}_{L^p(\Omega\times(0,T),w;X)}
    \lesssim_{p,w,X,A,T}
    \nrm{g}_{L^p(\Omega\times(0,T),w;\ga(H,X))}.
\]
Taking first adapted finite-rank step processes $g$ with values in
$\ga(H,D(A))$, the weighted assertion now follows
by density and the closedness of $A^{1/2}$.

\textit{Step 2: \ref{it:SMR}$\implies$\ref{it:SQFE}.}
Suppose that \ref{it:SMR} holds. We argue as in the proof of
\cite[Lemma~4.2]{AV20} and \cite[Proposition~3.8]{LV21}.
Take $x\in D(A)$, $h\in H$ a unit vector and $L\in(0,\infty)$
with $2L\leq T$. Let $g(s)=\one_{(0,2L)}(s)h\otimes x$.
For $L<t<2L$, the It\^o isomorphism, time reversal and restriction to the interval $(0,L)$ give
\[
    \nrm{r\mapsto A^{1/2}S(r)x}_{\ga(0,L;X)}
    \lesssim_{p,X}
    \nrm{A^{1/2}(S\diamond g)(t)}_{L^p(\Omega;X)}.
\]
Taking $p$-th powers, integrating in $t$ over $(L,2L)$ and
using stochastic maximal regularity yields
\begin{equation}\label{eq:SQFE_proof}
    L\nrm{r\mapsto A^{1/2}S(r)x}_{\ga(0,L;X)}^p
    \lesssim_{p,X,A,T}
    \nrm{g}_{L^p(0,T;\ga(H,X))}^p
    =2L\nrm{x}_X^p.
\end{equation}
If $T<\infty$, take $L=T/2$. Note that $A^{1/2}S(\cdot)x$
on $(L,2L)$ is a translation of $S(L)A^{1/2}S(\cdot)x$
on $(0,L)$. Hence, \ref{it:SQFE} follows from
\eqref{eq:SQFE_proof} and the ideal property.
If $T=\infty$, letting $L\to\infty$ in \eqref{eq:SQFE_proof}
gives \ref{it:SQFE} by the $\ga$-Fatou lemma.
\end{proof}

Taking $\varphi(z)=z^{1/2}\ee^{-z}$ in
Theorem~\ref{thm:sectorial-square-functions}\ref{it:secsquare1}, we see that
Theorem~\ref{thm:autonomous-smr} recovers the stochastic
maximal regularity result of van Neerven, Veraar and Weis
\cite{NVW12b,NVW12, NVW15b} for operators with a bounded
$H^\infty$-calculus of angle less than $\frac\pi2$.

Since the upper square function estimate is independent of $p$,
we also recover, under our geometric assumptions on $X$, the
extrapolation result of the first author and Veraar
\cite[Theorem~8.2 and Remark~8.3(i)]{LV21}.  Indeed, suppose that
for some $p_0\in[2,\infty)$ the space $X$ satisfies the
$\SA_{p_0}$-condition and $A$ has stochastic maximal
$L^{p_0}$-regularity on $(0,T)$. By
Corollary~\ref{cor:SA-p-independence}, $X$ satisfies the
$\SA_p$-condition for every $p\in(2,\infty)$.
Consequently, Theorem~\ref{thm:autonomous-smr} yields stochastic
maximal $L^p$-regularity on $(0,T)$ for all such $p$,
including the corresponding weighted estimates.

\subsection{Temporal regularity}\label{subsec:autonomous-time}

In Theorem~\ref{thm:autonomous-smr} we obtained a weighted
$L^p$-estimate for $A^{1/2}u$. We now show that part of this
gain in spatial regularity can be exchanged for temporal
regularity. More precisely, for $\theta\in(0,\frac12)$ we
obtain $\theta$ derivatives in time for $A^{1/2-\theta}u$
in the sense of weighted Bessel potential spaces.

For $p\in(1,\infty)$, $\theta\in\R$
and $w\in A_p(\R)$, we define the weighted Bessel potential space
\[
    H^{\theta,p}(\R,w;X)
    :=\big\{f\in\mathscr S'(\R;X):
        \mc F^{-1}(\langle\cdot\rangle^\theta
        \widehat f)\in L^p(\R,w;X)\big\},
\]
equipped with the norm
\[
    \nrm{f}_{H^{\theta,p}(\R,w;X)}
    :=\nrm{\mc F^{-1}(\langle\cdot\rangle^\theta
        \widehat f)}_{L^p(\R,w;X)},
\]
where $\langle\xi\rangle:=(1+|\xi|^2)^{1/2}$.
For $w\in A_p(0,T)$, the corresponding spaces
$H^{\theta,p}((0,T),w;X)$ are defined by restriction
after extending $w$ to an $A_p$-weight on $\R$,
and are equipped with the quotient norm.
For further properties of these spaces, we refer
to \cite{MV15,LMV17}.

\begin{theorem}[Temporal regularity]\label{thm:time-regularity}
Let $p,T,X$ and $A$ be as in Theorem~\ref{thm:autonomous-smr}
and suppose that $A$ has stochastic maximal $L^p$-regularity
on $(0,T)$. If $T=\infty$, assume in addition that the
semigroup $(S(t))_{t\geq0}$ is exponentially stable.

Let $\theta\in(0,\frac12)$ and $w\in A_{p/2}(0,T)$.
Then for every $g\in L^p_{\mathscr P}(\Omega\times(0,T),w;\ga(H,X))$
the mild solution $u$ of \eqref{eq:SPDE} belongs to
$D(A^{1/2-\theta})$ a.e.\ on $\Omega\times(0,T)$ and satisfies
\[
    \nrm{A^{1/2-\theta}u}_{L^p(\Omega;H^{\theta,p}((0,T),w;X))}
    \lesssim_{p,\theta,w,X,A,T}
    \nrm{g}_{L^p(\Omega\times(0,T),w;\ga(H,X))}.
\]
\end{theorem}

For power weights on $\R_+$, Agresti and Veraar
\cite[Theorem~7.16(1)]{AV20} obtained an estimate similar to that in  Theorem \ref{thm:time-regularity}, assuming
that $A$ has bounded imaginary powers of angle less than $\frac\pi2$
and satisfies a $\theta$-dependent version of stochastic maximal
$L^p$-regularity. Under the $\SA_p$-condition on $X$,
Theorem~\ref{thm:time-regularity} allows us to remove
both additional assumptions on $A$ and to consider arbitrary
weights $w\in A_{p/2}(0,T)$.

\begin{proof}
We will factorise $t\mapsto A^{\frac12-\theta}S(t)$
as $j_\theta\ast L_\theta$, where convolution with the scalar kernel
$j_\theta$ yields $\theta$ derivatives in time and
Theorem~\ref{thm:abstract-stochastic-kernel} applies to $L_\theta$.

\textit{Step 1: factorisation.}
For $\rho>0$ set $$j_\rho(t):=\frac{t^{\rho-1}\ee^{-t}}{\Gamma(\rho)}, \qquad t>0.$$
Since $w\in A_{p/2}(0,T)\subseteq A_p(0,T)$, we may
extend $w$ by repeated even reflection to an $A_p$-weight on $\R$
with comparable $A_p$-characteristic. Since
\[
    \langle\xi\rangle^\theta\widehat{j_\theta}(\xi)
    =\langle\xi\rangle^\theta(1+\ii\xi)^{-\theta}
    =\ee^{-\ii\theta\arctan\xi},
\]
the weighted Mihlin multiplier theorem \cite[Theorem~3.5(a)]{FHL19}
yields
\begin{equation}\label{eq:time-regularity-scalar}
    \nrm{j_\theta\ast f}_{H^{\theta,p}(\R,w;X)}
    \lesssim_{p,\theta,w,X}\nrm{f}_{L^p(\R,w;X)}.
\end{equation}
By Theorem~\ref{thm:autonomous-smr}, the upper square function
estimate \ref{it:SQFE} holds. Hence, by
Theorem~\ref{thm:autonomous-almost-sectorial} if $T=\infty$ and
Corollary~\ref{cor:autonomous-almost-sectorial-finite} if $T<\infty$,
both with $\alpha=\frac12$, the semigroup is analytic and for all
$\beta>0$ and $x\in X$ we have
\begin{equation}\label{eq:time-regularity-square}
    \nrm{t\mapsto t^{\beta-1/2}A^\beta S(t)x}_{\ga(0,T;X)}
    \lesssim_{A,\beta,T}\nrm{x}_X.
\end{equation}

Put $K(t):=A^{\frac12-\theta}S(t)$. To find $L_\theta$,
note that $j_\theta\ast j_{1-\theta}=j_1$ by the beta integral.
Hence, convolving the desired identity $K=j_\theta\ast L_\theta$
with $j_{1-\theta}$ would give
\[
    (j_{1-\theta}\ast K)(t)
    =(j_1\ast L_\theta)(t)
    =\ee^{-t}\int_0^t \ee^s L_\theta(s)\dd s.
\]
This motivates the definition
\[
    L_\theta(t):=(1+\partial_t)(j_{1-\theta}\ast K)(t).
\]
Substituting $s=rt$ in the convolution integral, we obtain
\[
    (j_{1-\theta}\ast K)(t)
    =\frac{t^{1-\theta}}{\Gamma(1-\theta)}
    \int_0^1 (1-r)^{-\theta}\ee^{-(1-r)t}K(rt)\dd r.
\]
By analyticity and the moment inequality, for $0<t\leq1$ we have
\[
    \nrm{K(t)}_{X\to X}+t\nrm{K'(t)}_{X\to X}
    \lesssim_{A,\theta}t^{\theta-1/2}.
\]
Thus $$\nrm{(j_{1-\theta}\ast K)(t)}_{X\to X}
\lesssim_{A,\theta}t^{1/2}, \qquad 0<t\leq1.$$
Moreover, differentiating under the integral sign, justified
by the same estimate, we obtain
\begin{equation}\label{eq:time-regularity-dilations}
    L_\theta(t)
    =\frac{1}{\Gamma(1-\theta)}
    \int_0^1 \Big(\frac r{1-r}\Big)^\theta
        \ee^{-(1-r)t}G(rt)\dd r,
\end{equation}
where
\[
    G(t):=(1+\partial_t)(t^{1-\theta}K(t))
    =t^{-\theta}\big[(1-\theta+t)K(t)+tK'(t)\big].
\]
In particular, $\nrm{L_\theta(t)}_{X\to X}\lesssim_{A,\theta}t^{-1/2}$
for $0<t\leq1$. Since $j_{1-\theta}\ast K$ vanishes at zero,
we obtain the desired factorisation
\[
    K= (1+\partial_t)(j_1\ast K) =j_\theta\ast L_\theta.
\]

\textit{Step 2: estimate for the stochastic convolution.}
For every integer $j\geq0$, we claim that
\[
    \nrm{t\mapsto (1+t)t^{j-\theta}K^{(j)}(t)x}_{\ga(0,T;X)}
    \lesssim_{A,j,\theta,T}\nrm{x}_X.
\]
Indeed, since $K^{(j)}(t)=(-1)^jA^{j+\frac12-\theta}S(t)$,
the estimate without the factor $1+t$ follows from
\eqref{eq:time-regularity-square} with $\beta=j+\frac12-\theta$.
For $T<\infty$ the claim now follows from \eqref{eq:gamma-multiplier}.
For $T=\infty$, exponential stability implies $0\in\rho(A)$,
so the claim follows from the same estimate with $j$ replaced
by $j+1$, since $K^{(j)}(t)=-A^{-1}K^{(j+1)}(t)$.

Therefore, by the product rule,
\[
    \nrm{G(\cdot)x}_{\ga(0,T;X)}
    +\nrm{t\mapsto tG'(t)x}_{\ga(0,T;X)}
    \lesssim_{A,\theta,T}\nrm{x}_X.
\]
Since $\ee^{-(1-r)t}$ and $t\partial_t\ee^{-(1-r)t}$ are uniformly
bounded for $r \in (0,1)$, \eqref{eq:time-regularity-dilations} and the ideal property yield
\begin{align*}
    &\nrm{L_\theta(\cdot)x}_{\ga(0,T;X)}
    +\nrm{t\mapsto tL_\theta'(t)x}_{\ga(0,T;X)}
    \lesssim_{A,\theta,T}
    \int_0^1 r^{\theta-1/2}(1-r)^{-\theta}\dd r\,\nrm{x}_X
    \lesssim_\theta \nrm{x}_X.
\end{align*}
Hence, by Lemma~\ref{lem:derivative-C1} and
Remark~\ref{rem:derivativeC1-0T}, the constant $C_1$ in
Theorem~\ref{thm:abstract-stochastic-kernel} is finite for
the kernel $(t,s)\mapsto L_\theta(t-s)$.
Since $X$ has finite cotype, applying this theorem with
smoothness parameter $1$ yields
\begin{equation}\label{eq:time-regularity-kernel}
    \nrm{L_\theta\diamond g}_{L^p(\Omega\times(0,T),w;X)}
    \lesssim_{p,\theta,w,X,A,T}
    \nrm{g}_{L^p(\Omega\times(0,T),w;\ga(H,X))}.
\end{equation}

\textit{Step 3: conclusion.}
Extending $L_\theta\diamond g$ by zero outside $(0,T)$, we claim that
\begin{equation}\label{eq:time-regularity-factorisation}
    A^{\frac12-\theta}u=j_\theta\ast(L_\theta\diamond g)
    \qquad\text{a.e.\ on }\Omega\times(0,T).
\end{equation}
First suppose that $g$ is a bounded adapted finite-rank step process
with values in $\ga(H,D(A))$. Since
\[
    G(t)x=t^{-\theta}\big[(1-\theta+t)S(t)-tAS(t)\big]
        A^{\frac12-\theta}x,\qquad x\in D(A),
\]
by analyticity and \eqref{eq:time-regularity-dilations} we have
\[
    \nrm{L_\theta(t)}_{D(A)\to X}
    \lesssim_{A,\theta,R}t^{-\theta},\qquad 0<t<R<\infty.
\]
As $\theta<\frac12$, this bound is square integrable on $(0,R)$.
Since $X$ has type~$2$ and $j_\theta\in L^1(\R_+)$, stochastic
Fubini's theorem and Step~1 give, for $t\in(0,T)$,
\begin{align*}
    \big(j_\theta\ast(L_\theta\diamond g)\big)(t)
    &=\int_0^t (j_\theta\ast L_\theta)(t-s)g(s)\dd W_H(s)\\
    &=\int_0^t A^{\frac12-\theta}S(t-s)g(s)\dd W_H(s)
    =A^{\frac12-\theta}u(t).
\end{align*}

For general $g\in L^p_{\mathscr P}(\Omega\times(0,T),w;\ga(H,X))$,
take a sequence $(g_n)_{n\geq1}$ of such processes converging to $g$
in this space. By the estimate following \eqref{eq:stoch-conv},
we have $(S\diamond g_n)(t)\to u(t)$ in $L^p(\Omega;X)$
for every $t\in(0,T)$. Moreover, by
\eqref{eq:time-regularity-scalar} and \eqref{eq:time-regularity-kernel},
\[
    j_\theta\ast(L_\theta\diamond g_n)
    \to j_\theta\ast(L_\theta\diamond g)
    \quad\text{in } L^p(\Omega;H^{\theta,p}(\R,w;X)).
\]
Since $H^{\theta,p}(\R,w;X)\hookrightarrow L^p(\R,w;X)$, we may pass
to a subsequence and use the closedness of $A^{\frac12-\theta}$
to obtain \eqref{eq:time-regularity-factorisation}.
The desired estimate now follows by restriction to $(0,T)$,
applying \eqref{eq:time-regularity-scalar} pathwise and using
\eqref{eq:time-regularity-kernel}.
\end{proof}

\begin{remark}
Agresti and Veraar \cite[Definitions~3.7 and~3.8]{AV25} consider
stochastic evolution equations of the form
\[
    \dd u+Au\dd t=f\dd t+(Bu+g)\dd W_H,\qquad u(0)=0.
\]
For $p>2$ and $\kappa\in[0,\frac p2-1)$, they distinguish
between two notions of stochastic maximal $L^p$-regularity
with time weight $w(t)=t^\kappa$. The defining estimate for
$(A,B)\in\mc{SMR}_{p,\kappa}$ controls $u$ in
$L^p(\Omega\times(0,T),w;X_1)$ in terms of $f$ and $g$
taking values in $X$ and $\ga(H,X_{1/2})$, respectively.
For $(A,B)\in\mc{SMR}_{p,\kappa}^{\bullet}$, they additionally
require estimates for $u$ in
$L^p(\Omega;H^{\theta,p}((0,T),w;X_{1-\theta}))$
for every $\theta\in(0,\frac12)$.

Applying Theorem~\ref{thm:time-regularity} with $g$ replaced
by $A^{1/2}g$, we obtain precisely this additional temporal
regularity for the stochastic convolution on the scale of
fractional powers of $A$. Thus, on this scale and under our
geometric assumptions on $X$, the two classes coincide for
additive noise (i.e. $B=0$).
\end{remark}

\section{Stochastic maximal regularity for non-autonomous operators}\label{sec:nonautonomous-smr}
In this final section, we apply our result to obtain stochastic maximal regularity for time-dependent operators. In particular, we consider such operators satisfying the Acquistapace--Terreni conditions, introduced in \cite{AT87}. 

First, in Subsection \ref{subsec:AT-cond} we introduce the Acquistapace--Terreni conditions and in Subsection \ref{subsec:SMR-AT} we prove stochastic maximal regularity for time-dependent differential operators satisfying these conditions.

\subsection{Parabolic evolution families and the Acquistapace--Terreni conditions}\label{subsec:AT-cond}
Fix $T\in (0,\infty)$, $s\in [0,T)$ and let $(A(t), D(A(t)))_{t\in [0,T]}$ be a family of closed and densely defined linear operators on a Banach space $X$. We consider the non-autonomous Cauchy problem on $X$ given by
\begin{equation}\label{eq:Cauchy}
\left\{\begin{aligned}
    & u'(t)+ A(t)u(t)=0\quad &t\in (s,T],\\
    &u(s)=u_{{\rm in}}.
\end{aligned}  
\right.
\end{equation}
We say that $u$ is a \emph{classical solution} of \eqref{eq:Cauchy} if
\[
u \in C([s,T];X) \cap C^1((s,T];X),
\]
$u(t) \in D(A(t))$ for all $t \in (s,T]$, $u(s)=u_{\rm in}$, and
\[
u'(t)+A(t)u(t)=0, \qquad t \in (s,T].
\]

We call $u$ a \emph{strict solution} of \eqref{eq:Cauchy} if
$u \in C^1([s,T];X)$, $u(t) \in D(A(t))$ for all $t \in [s,T]$,
$u(s)=u_{\rm in}$, and
\(
u'(t)+A(t)u(t)=0
\)
for all $t \in [s,T]$.\\

A family of bounded operators $(P(t,s))_{0\leq s\leq t\leq T}$ on $X$
is called a \emph{strongly continuous evolution family} if
\begin{enumerate}[label=\normalfont(\roman*)]
    \item $P(s,s)=I$ for all $s\in[0,T]$.

    \item $P(t,s)=P(t,r)P(r,s)$ for all
    $0\leq s\leq r\leq t\leq T$.

    \item The mapping
    \[
    \bigl\{(t,s)\in[0,T]^2:s\leq t\bigr\}
    \ni (t,s)\longmapsto P(t,s)x
    \]
    is strongly continuous for every $x\in X$.
\end{enumerate}

A strongly continuous evolution family $(P(t,s))_{0\leq s\leq t\leq T}$
solves \eqref{eq:Cauchy} on $(X_s)_{s\in[0,T]}$ if
$(X_s)_{s\in[0,T]}$ are dense subspaces of $X$ such that for all
$0\leq s\leq t\leq T$, we have
\[
P(t,s)X_s \subseteq X_t \subseteq D(A(t))
\]
and the function
\(
t\mapsto P(t,s)u_{\rm in}
\)
is a strict solution of \eqref{eq:Cauchy} for every $u_{\rm in}\in X_s$.
In this case we say that $-A(\cdot)$ generates the evolution
family $(P(t,s))_{0\leq s\leq t\leq T}$.\\

Well-posedness, i.e., existence, uniqueness, and continuous dependence on
initial values from $(X_s)_{s\in[0,T]}$, of \eqref{eq:Cauchy} is equivalent to the
existence and uniqueness of a strongly continuous evolution family that
solves \eqref{eq:Cauchy} on $(X_s)_{s\in[0,T]}$ (see, e.g., \cite{Ni96} and the references therein). In the literature, many sufficient conditions for this can be
found, both in the hyperbolic and parabolic settings, see, e.g., \cite{AT87, Am95, Lu87, Lu95, Pa83, Ta79, Ta97, Ya91}. We will only deal with the parabolic setting.

Recall from Section \ref{sec:analytic-semigroups} that $\Sigma_\sigma:=  \{z\in \C\setminus\{0\}: |\arg(z)|< \sigma\}$ denotes the sector in the complex plane for $\sigma\in (0,\pi)$. We introduce the Acquistapace--Terreni conditions for time-dependent operators.
\begin{assumption}[The Acquistapace--Terreni conditions]\label{ass:AT}
    Let $(A(t), D(A(t)))_{t\in [0,T]}$ be a family of closed, invertible and densely defined linear operators on a Banach space $X$. We say that $A$ satisfies the \emph{Acquistapace--Terreni conditions $\AT_{\mu, \nu}$} if the following two conditions hold.
    \begin{enumerate}[label=(AT\arabic*),labelindent=0pt,leftmargin=*]
        \item\label{it:ass:AT1} There exist $\sigma\in (0,\frac \pi 2)$ and $C>0$ such that $\sigma(A(t))\subseteq \Sigma_{\sigma}$ and 
        \begin{equation*}
            \|R(\lambda, A(t))\|\leq \frac{C}{1+|\lambda|},
        \end{equation*}
        for all $\lambda\in \C\setminus \overline{\Sigma_\sigma}$ and $t\in [0,T]$.
        \item\label{it:ass:AT2}  There exist $C>0$ and $\mu,\nu\in (0,1]$ with $\mu+\nu>1$ such that
        \begin{equation*}
            \big\|A(t)R(\lambda, A(t))\big(A^{-1}(t)-A^{-1}(s)\big)\big\|\leq C|t-s|^\mu (1+|\lambda|)^{-\nu},
        \end{equation*}
         for all $\lambda\in \C\setminus\overline{\Sigma_\sigma}$ and $s,t\in [0,T]$.
    \end{enumerate}
\end{assumption}
For notational convenience, we will write $\kappa_{\mu, \nu}:= \mu+\nu-1\in (0,1]$.
\begin{remark} We make the following remarks concerning the Acquistapace--Terreni conditions.
\begin{enumerate}[label=\normalfont(\roman*)]
\item The first condition \ref{it:ass:AT1} can be seen as a sectoriality condition uniformly in time. In particular, it also implies uniform invertibility. 
\item If \ref{it:ass:AT1} holds and the domains are constant, i.e., \(
D(A(0)) = D(A(t))\) for all $t\in [0,T]$,
then $\eta$-Hölder continuity of $(A(t))_{t\in[0,T]}$ in
$\mathcal{L}(D(A(0)),X)$ implies \ref{it:ass:AT2} with
$\mu=\eta$ and $\nu=1$, see \cite[Section 7]{AT87}. The conditions in
this case coincide with the conditions in the theory of Sobolevskiĭ and
Tanabe for constant domains, see \cite{Lu95, Pa83, Ta97}.
\item The invertibility condition in Assumption \ref{ass:AT} can be removed by considering the shifted operator $\omega+A(t)$ for sufficiently large $\omega>0$. In addition, versions for non-densely defined operators are available as well.
\end{enumerate}
\end{remark}

Under the Acquistapace--Terreni conditions it is well-known that there exists a unique strongly continuous evolution family $(P(t,s))_{0\leq s\leq t\leq T}$ generated by $-A(\cdot)$ that solves \eqref{eq:Cauchy} on $D(A(s))$, and for all $u_{\rm in}\in X$, $P(t,s)u_{\rm in}$ is a classical solution to \eqref{eq:Cauchy}. Moreover, there exists a $C>0$ such that for every $0\leq s<t \leq T$, we have
\begin{equation*}
    \|A(t)P(t,s)\|_{X\to X}\leq C |t-s|^{-1}\quad \text{ and }\quad \|P(t,s)\|_{X\to X}\leq C.
\end{equation*}
For more details, we refer to \cite[Theorems 6.1-6.4]{AT87} (see also \cite[Theorem 2.1]{Sc04} or \cite[Theorem 2.1]{Ve10}).\\

We record the following lemma with auxiliary estimates on the evolution family. Recall that for $t\in [0,T]$ and $s>0$, we write $S_t(s) = \ee^{-sA(t)}$ for the semigroup. 

\begin{lemma}\label{lem:AT-comparison}
    Assume that the \hyperref[ass:AT]{$\AT_{\mu,\nu}$}-conditions hold. Let $0\leq s<t\leq T$. Then 
    \begin{align*}
        \big\|A^{\frac 12}(t) \big(P(t,s)- S_t(t-s)\big)\big\|_{X\to X}&\leq C (t-s)^{-\frac 12 + \frac{\kappa_{\mu, \nu}}{2}},\\
        \big\| A^{\frac 12}(t)S_t(t-s) - A^{\frac{1}{2}}(s) S_s(t-s)\big\|_{X\to X}&\leq C(t-s)^{-\frac 12 + \kappa_{\mu, \nu}},\\
        \big\| A^{\frac 12}(t)P(t,s) - A^{\frac{1}{2}}(s) S_s(t-s)\big\|_{X\to X}&\leq C(t-s)^{-\frac 12 + \frac{\kappa_{\mu, \nu}}{2}},
    \end{align*}
where all the constants $C>0$ are independent of $s$ and $t$.
\end{lemma}
\begin{proof}
Define $Z(t,s):=P(t,s)-S_t(t-s)$.
The estimates in the proof of
\cite[Proposition 3.1]{Ya90}, with $\alpha=\beta=1$, together with
the strong convergence in
\cite[Propositions 2.1 and 3.1]{Ya90},
yield
\begin{equation}\label{eq:estW}
    \|A(t)Z(t,s)\|_{X\to X}
    \lesssim (t-s)^{\kappa_{\mu,\nu}-1}.
\end{equation}
Since \(P\) is uniformly bounded on
\(\{(t,s):0\leq s\leq t\leq T\}\) and the semigroups $S_t$ are
uniformly bounded, we have
\begin{equation}\label{eq:estZ}
     \|Z(t,s)\|_{X\to X}
    \leq \|P(t,s)\|_{X\to X}+\|S_t(t-s)\|_{X\to X}
    \lesssim 1.
\end{equation}

Moreover, \(P(t,s)X\subseteq D(A(t))\) by
\cite[Proposition 3.1]{Ya90}, while analyticity gives
\(S_t(t-s)X\subseteq D(A(t))\). Hence
\(Z(t,s)X\subseteq D(A(t))\).
The moment inequality for sectorial operators (see, e.g., \cite[Theorem 15.2.8]{HNVW24}), where the constant is uniform
in \(t\) by \ref{it:ass:AT1}, gives
\[
    \|A^{\frac 12}(t)y\|_{X}
    \lesssim \|y\|_{X}^{\frac 12}\|A(t)y\|_{X}^{\frac 12},
    \qquad y\in D(A(t)).
\]
Applying the moment inequality to \(y=Z(t,s)x\) with $x\in X$ and taking the supremum over all $x\in X$ with
\(\|x\|\leq1\), we obtain with \eqref{eq:estW} and \eqref{eq:estZ} that
\begin{align*}
    \|A^{\frac 12}(t)Z(t,s)\|_{X\to X}
    \lesssim
    \|Z(t,s)\|_{X\to X}^{\frac 12}\|A(t)Z(t,s)\|_{X\to X}^{\frac 12}
    \lesssim
    (t-s)^{-\frac12+\frac{\kappa_{\mu,\nu}}2}.
\end{align*}
This proves the first estimate.

The second estimate follows directly from
\cite[Equation (2.4)]{Ya90} with $\alpha=\beta=1$:
\begin{align*}
    \|A^{\frac 12}(t)S_t(t-s)-A^{\frac 12}(s)S_s(t-s)\|_{X\to X}\lesssim
    |t-s|^\mu(t-s)^{\nu-\frac32}
    =(t-s)^{-\frac12+\kappa_{\mu,\nu}}.
\end{align*}

Finally, we write
\begin{align*}
    A^{\frac 12}(t)P(t,s)-A^{\frac 12}(s)S_s(t-s)
    =&\;
    A^{\frac 12}(t)\bigl(P(t,s)-S_t(t-s)\bigr)\\&\;+
    A^{\frac 12}(t)S_t(t-s)-A^{\frac 12}(s)S_s(t-s).
\end{align*}
The first two estimates therefore imply
\begin{align*}
    &\|A^{\frac 12}(t)P(t,s)-A^{\frac 12}(s)S_s(t-s)\|_{X\to X}
    \lesssim
    (t-s)^{-\frac12+\frac{\kappa_{\mu,\nu}}2}
    +(t-s)^{-\frac12+\kappa_{\mu,\nu}}
\lesssim_T
    (t-s)^{-\frac12+\frac{\kappa_{\mu,\nu}}2}.
\end{align*}
This proves the third estimate and completes the proof.
\end{proof}

\subsection{Stochastic maximal regularity for time-dependent operators}\label{subsec:SMR-AT}
In this section, we prove stochastic maximal $L^p$-regularity for time-dependent operators satisfying the Acquistapace--Terreni conditions from Assumption \ref{ass:AT}. 
As we have seen in Subsection \ref{sec:autonomous-smr},
stochastic maximal regularity in the autonomous
setting is characterised by an upper square-function
estimate. Therefore, throughout this subsection, we assume a square-function estimate uniformly in time, i.e., if \((A(t),D(A(t)))_{t\in[0,T]}\) is a family of operators on a Banach space $X$, then we impose that
\begin{equation}\label{eq:AT-frozen-square-function}
    C_{\rm sf}
    :=
    \sup_{t\in[0,T]}
    \sup_{\substack{x\in X\\ \nrm{x}_X\leq1}}
    \big\|
        r\mapsto A^{1/2}(t)S_t(r)x
    \big\|_{\ga(\R_+;X)}
    <\infty.
\end{equation}
We recall from Subsection \ref{sec:stoch-int} that \(H\) is a nonzero separable real Hilbert space and that $W_H$ is an
$H$-cylindrical Brownian motion on a filtered probability space
$(\Omega,\mathscr F,(\mathscr F_t)_{t\geq0},\P)$.  Let
\((P(t,s))_{0\leq s\leq t\leq T}\) be the evolution family generated by \(-A(\cdot)\). We define the stochastic convolution
\[
    (P\diamond g)(t)
    :=
    \int_0^t P(t,s)g(s)\dd W_H(s), \qquad g\in L^p_{\mathscr P}(\Omega \times (0,T); \ga(H;X)).
\]
If $p\in[2,\infty)$ and $X$ is a $\UMD$ space
with type $2$, then this convolution is well defined
for every $g\in L^p_{\mathscr P}
(\Omega\times(0,T);\ga(H;X))$.
Indeed, since $P(t,s)$ is uniformly bounded,
for every $t\in[0,T]$ we have almost surely
\begin{align*}
    \|s\mapsto P(t,s)g(s)\|_{\ga(0,t;H;X)}
    &\lesssim_X
    \Big(\int_0^t
        \|P(t,s)g(s)\|_{\ga(H;X)}^2\dd s
    \Big)^{1/2}\\
    &\lesssim
    \Big(\int_0^t
        \|g(s)\|_{\ga(H;X)}^2\dd s
    \Big)^{1/2}.
\end{align*}
Since $p\geq2$ and $T<\infty$, the right-hand side
belongs to $L^p(\Omega)$. The It\^o isomorphism
therefore implies that the convolution is well defined.\\

We obtain the following stochastic maximal regularity result for operators $A(t)$ satisfying the Acquistapace--Terreni conditions and the uniform square function estimate \eqref{eq:AT-frozen-square-function}. The theorem below extends the result in \cite[Theorem 4.3]{Ve10} where stochastic maximal regularity for such operators on Hilbert spaces is obtained assuming that the operators \(A(t)\) admit uniformly bounded \(H^\infty\)-calculi.

\begin{theorem}
\label{thm:AT-SMR-moving}
Let \(p\in[2,\infty)\), \(T\in(0,\infty)\), and let \(X\) be a
\(\UMD\) Banach space satisfying the \(\SA_p\)-condition.
Let
\(
    (A(t),D(A(t)))_{t\in[0,T]}
\)
be a family of operators on
\(X\) satisfying the 
\hyperref[ass:AT]{$\AT_{\mu,\nu}$}-conditions and \eqref{eq:AT-frozen-square-function}.
Then, for every
\(
    g\in L^p_{\mathscr P}
       \bigl(\Omega\times(0,T);\gamma(H,X)\bigr),
\)
 we have
\(
    (P\diamond g)(t)\in D(A^{1/2}(t))
\)
for almost every \((\omega,t)\in\Omega\times(0,T)\), and
\begin{equation}\label{eq:AT-SMR-moving}
    \big\|
        A^{1/2}(\cdot)(P\diamond g)
    \big\|_{L^p(\Omega\times(0,T);X)}
    \leq
    C\|g\|_{L^p
       (\Omega\times(0,T);\gamma(H,X))},
\end{equation}
where the constant $C>0$ depends on $p,X,T,\mu,\nu,C_{\rm sf}$ and the constants in Assumption \ref{ass:AT}. 
\end{theorem}

\begin{proof}
For \(0<s<t<T\), define
\[
    K_0(t,s):=A^{\frac12}(s)S_s(t-s),
    \qquad
    K_1(t,s):=A^{\frac12}(t)P(t,s)-A^{\frac12}(s)S_s(t-s).
\]
Then \(K(t,s):=A^{\frac12}(t)P(t,s)=K_0(t,s)+K_1(t,s)\), and it suffices to establish boundedness of the two corresponding kernel operators separately.

\textit{Step 1: estimate for $K_0$.}
We first consider the kernel $K_0$, which we extend to $\R_+\times \R_+$ by setting $A(s):=A(T)$ for $s>T$. We verify the conditions of Theorem \ref{thm:abstract-kernel}. Note that
\(
    (K_0)_s(r)
    =A(s)^{\frac12} S_s(r)\) for \( s,r>0
\).
The square-function estimate \eqref{eq:AT-frozen-square-function} yields that the constant \(C_0\) in Theorem~\ref{thm:abstract-kernel} is finite.
We next verify the condition on $C_1$ in Theorem~\ref{thm:abstract-kernel}. 
We first claim that
\begin{equation}\label{eq:claim-gamma}
    \sup_{s>0}
    \gamma\bigl(
        \{r A(s) S_s(r):r>0\}
    \bigr)<\infty.
\end{equation}
Indeed, for each fixed $s>0$, we can apply
Theorem \ref{thm:autonomous-almost-sectorial}
with $\alpha=\frac12$ to $ A(s)$.
Consequently, the operators $ A(s)$
are uniformly almost $\ga$-sectorial with angle
strictly less than $\frac{\pi}{2}$.
The uniformity in $s$ follows from the quantitative
bounds in Lemmas \ref{lem:autonomous-almost-sectorial}
and \ref{lem:almost-sectorial-angle}, since the
square-function constants are bounded by
$C_{\rm sf}$ independently of $s$.
By \cite[Proposition~4.2.4]{KLW23}, this implies
\eqref{eq:claim-gamma}.

Since the semigroups $S_s$ are analytic,
we have
\(
    ( K_0)'_s(r)
    =-A(s)^{\frac32}S_s(r),
\) for $r>0$.
Using the semigroup property, we obtain
\[
    -r( K_0)'_s(r)x
    =
    2\Big[
        \frac r2 A(s)
         S_s\Big(\frac r2\Big)
    \Big]
    A(s)^{\frac12}
     S_s\Big(\frac r2\Big)x.
\]
The $\ga$-multiplier theorem,
\eqref{eq:claim-gamma}, and the dilation property
of the $\ga$-norm therefore yield
\begin{align*}
    &\big\|r\mapsto r( K_0)'_s(r)x
    \big\|_{\ga(\R_+;X)}
    \\
    &\qquad\leq
    2\sqrt{2}\,
    \ga\bigl(
        \{r A(s) S_s(r):r>0\}
    \bigr)
    \big\|r\mapsto
        A(s)^{\frac12} S_s(r)x
    \big\|_{\ga(\R_+;X)}
    \\
    &\qquad\lesssim C_{\rm sf}\|x\|_X,
    \qquad x\in X,
\end{align*}
where the implicit constant is independent of $s$.
Hence, by Lemma \ref{lem:derivative-C1}, we conclude
that $C_1<\infty$ for the kernel $K_0$. The $\SA_p$-condition implies type $2$, so $X$ has cotype $q$ for some $q\in[2,\infty)$, so Theorem \ref{thm:abstract-kernel}
gives after restriction to $(0,T)$ that
\begin{equation}\label{eq:AT-K0-bound}
    \|T_{K_0}f\|_{L^p(0,T;\ga(0,T;X))}
    \lesssim
    \|f\|_{L^p(0,T;X)}.
\end{equation}

\textit{Step 2: estimate for $K_1$.} We now consider the kernel \(K_1\). Lemma \ref{lem:AT-comparison} implies 
\begin{equation*}
     \|K_1(t,s)\|_{X\to X}\lesssim  (t-s)^{-\frac12+\frac{\kappa_{\mu,\nu}}{2}}.
\end{equation*}
Using the embedding
\(L^2(0,T;X)\hookrightarrow\ga(0,T;X)\) gives for almost every \(t\in(0,T)\) that 
\begin{equation}\label{eq:estgam}
    \big\|
        s\mapsto
        \one_{(0,t)}(s)K_1(t,s)f(s)
    \big\|_{\ga(0,T;X)}^2
    \lesssim
    \int_0^t
        \|K_1(t,s)f(s)\|_X^2
    \dd s
    \lesssim
    \int_0^t
        (t-s)^{-1+\kappa_{\mu,\nu}}\|f(s)\|_X^2
    \dd s.
\end{equation}
Define
\(
    k(r):=
    r^{-1+\kappa_{\mu,\nu}}
\) for $r\in (0,T)$, and extend $k$ and \(f\) to $\R$ by zero outside \((0,T)\).
By \eqref{eq:estgam} and Young's convolution inequality on \(L^{p/2}(\R)\) we find
\begin{equation}\label{eq:AT-K1-bound}
    \begin{aligned}
    \|T_{K_1}f\|_{L^p(0,T;\ga(0,T;X))}^2
    &=
    \big\|
        \|T_{K_1}f(\cdot)\|_{\ga(0,T;X)}^2
    \big\|_{L^{p/2}(0,T)}
    \lesssim
    \big\|
        k\ast\|f(\cdot)\|_X^2
    \big\|_{L^{p/2}(\R)}\\
    &\lesssim
    \|k\|_{L^1(\R_+)}
    \|f\|_{L^p(0,T;X)}^2=\kappa_{\mu,\nu}^{-1} T^{\kappa_{\mu,\nu}} \|f\|_{L^p(0,T;X)}^2,
\end{aligned}
\end{equation}
where for the last estimate we have used that \(\kappa_{\mu,\nu}>0\).

\textit{Step 3: estimate for the stochastic convolution. }Combining \eqref{eq:AT-K0-bound} and
\eqref{eq:AT-K1-bound}, we conclude that $T_K$
extends to a bounded operator
\begin{equation*}
    T_K\colon
    L^p(0,T;X)
    \to
    L^p(0,T;\ga(0,T;X)).
\end{equation*}
Since $X$ has type $2$,
\cite[Proposition 3.5]{LV21} shows that
\[
    T_K\colon
    L^p(0,T;\ga(H;X))
    \to
    L^p(0,T;\ga(0,T;H;X))
\]
is a bounded operator as well for every separable
Hilbert space $H$.

Since $X$ is a $\UMD$ space, the deterministic
characterisation of stochastic integral operators
in \cite[Proposition 3.4]{LV21} then implies that,
for every
$g\in L^p_{\mathscr P}(\Omega\times(0,T);\ga(H;X))$,
the stochastic integral
\[
    V_g(t):=
    \int_0^t A^{\frac12}(t)P(t,s)g(s)\dd W_H(s)
\]
is well defined for almost every $t\in(0,T)$ and
\begin{equation}\label{eq:AT-transformed-stochastic-bound}
    \|V_g\|_{L^p(\Omega\times(0,T);X)}
    \lesssim
    \|g\|_{L^p(\Omega\times(0,T);\ga(H;X))}.
\end{equation}
Since $A(t)$ is invertible and
$P(t,s)X\subseteq D(A(t))$ for all
$0\leq s<t\leq T$, we have
\(
    A^{-\frac12}(t)A^{\frac12}(t)P(t,s)
    =P(t,s).
\)
Hence, by the ideal property of the stochastic
integral, for almost every $t\in(0,T)$, we have almost surely
\begin{align*}
    (P\diamond g)(t)
    &=\int_0^t P(t,s)g(s)\dd W_H(s)
    =A^{-\frac12}(t)
        \int_0^t A^{\frac12}(t)P(t,s)g(s)
        \dd W_H(s)
    =A^{-\frac12}(t)V_g(t).
\end{align*}
Since $\Ran(A^{-\frac12}(t))=D(A^{\frac12}(t))$,
it follows that
\[
    (P\diamond g)(t)\in D(A^{\frac12}(t)),
    \qquad
    A^{\frac12}(t)(P\diamond g)(t)=V_g(t)
\]
for almost all $(\omega,t)\in\Omega\times(0,T)$.
Consequently,
\eqref{eq:AT-transformed-stochastic-bound}
yields \eqref{eq:AT-SMR-moving}, completing
the proof.
\end{proof}

We obtain a direct consequence of the above theorem if the domain of $A^{\frac 12}(\cdot)$ is constant. 
\begin{corollary}
\label{cor:AT-SMR-fixed}
Let \(p\in[2,\infty)\), $T\in (0,\infty)$, and let $X$ be a $\UMD$ Banach space satisfying the
\(\SA_{p}\)-condition. Let
\((A(t),D(A(t)))_{t\in[0,T]}\) be a family of operators on $X$ satisfying the
\hyperref[ass:AT]{$\AT_{\mu,\nu}$}-conditions and
\eqref{eq:AT-frozen-square-function}. In addition, assume that there
exists a Banach space \(X_{\frac 12}\) such that
\begin{equation*}
    D(A^{\frac 12}(t))=X_{\frac 12},
    \qquad
    \|x\|_{X_{\frac 12}}
    \eqsim
    \|A^{\frac 12}(t)x\|_X,
    \qquad x\in X_{\frac 12},
\end{equation*}
with constants independent of \(t\in[0,T]\). Then for every
\(
    g\in L^p_{\mathscr P}
    (\Omega\times(0,T);\ga(H;X)),
\) we have
\(
    P\diamond g\in
    L^p(\Omega\times(0,T);X_{\frac 12})
\)
and
\begin{equation*}
    \|P\diamond g\|_{L^p(\Omega\times(0,T);X_{\frac 12})}
    \lesssim
    \|g\|_{L^p(\Omega\times(0,T);\ga(H;X))}.
\end{equation*}
\end{corollary}
\begin{remark}
    Since \(A(t_0)^{\frac 12}\colon X_{\frac 12}\to X\) is an isomorphism for any
fixed \(t_0\in[0,T]\), the $\UMD$ property and the
\(\SA_{p}\)-condition may
equivalently be imposed on \(X_{\frac 12}\).
\end{remark}

\appendix

\section{A translated maximal inequality}\label{app:maximalineq}
In this appendix, we provide the proof of Theorem  \ref{thm:dilatedlatticemaximal},
for which we adapt the argument for dilated averaging
operators in \cite[Proposition~3.5]{HNP08}.
Following
\cite[Definition~2.1]{LN19}, we call a collection $\mc D$ of bounded
half-open intervals in $\R$ a \emph{dyadic system} if
\begin{enumerate}[label=\normalfont(\roman*)]
    \item For $I \in \mc{D}$ it follows that $I_-,I_+\in\mc D$.
    \item Any $I,I'\in \mc D$ have a common dyadic ancestor
    in $\mc D$, that is, both can be obtained from
    successive bisection of a $J\in\mc D$.
    \item Every compact subset of $\R$ is contained in some $I\in\mc D$.
\end{enumerate}
For $I\in\mc D$ and $k\geq0$, we denote by $I^{(k)}$
the $k$-th dyadic ancestor of $I$, i.e., the unique $J\in\mc D$
such that $I\subseteq J$ and $|J|=2^k|I|$.
\begin{proof}[Proof of Theorem  \ref{thm:dilatedlatticemaximal}]
We start by proving a dyadic version of the result. Fix a dyadic
system $\mc D$ in $\R$, a finite collection $\mc F\subseteq\mc D$,
and an integer $k\geq1$. For $f\in L^1_{\loc}(\R;X)$ define
\[
    \mc M_k f(t)
    :=\sup_{I\in\mc F}\ip{\abs{f}}_I\ind_{I^{(k)}}(t),
    \qquad t\in\R,
\]
where $I^{(k)}$ denotes the $k$-th dyadic ancestor of $I$. We claim
that for $q>1$,
\begin{equation}\label{eq:dilated-maximal-dyadic-weak}
    \nrm{\mc M_k}_{L^q(\R;X)\to L^q(\R;X)}
    \lesssim_{p,q,X}(k2^k)^{1/q}[X]_{\mc M_p}.
\end{equation}
To prove the claim, let $B_1,\ldots,B_{2^k-1}$ be all non-empty subsets
of $\{1,\ldots,k\}$. Each $I\in\mc F$ is obtained
from its dyadic ancestor $I^{(k)}$ by $k$ successive choices of a left or right half. For $1\leq b\leq 2^k-1$ let $I_b$ be obtained from $I^{(k)}$ by making the opposite choice
at each bisection $j\in B_b$ and the same choice at each $j\notin B_b$.
This rule pairs the dyadic subintervals of $I^{(k)}$
of length $|I|$, since reversing the choices twice recovers the
original interval. As $b$ varies, $I$ is paired exactly once with
each of the other subintervals.

We separate the intervals in $\mc{F}$ into $k$ classes according
to their generations modulo $k$. Thus, for $j\in\{0,\ldots,k-1\}$ and
$b\in\{1,\ldots,2^k-1\}$, set
\[
    \mc{G}_{j,b}
    :=
    \bigl\{
        I\cup I_b:
        I\in\mc{F},\
        \floor{\log_2|I|}\equiv j\pmod{k}
    \bigr\}.
\]
Any two distinct members $I\cup I_b,J\cup J_b\in\mc G_{j,b}$ are
disjoint or nested. Indeed, if $|I|=|J|$, then their $k$-th ancestors
are either disjoint or equal, and in the latter case the distinct
pairs are disjoint by construction. If $|J|<|I|$, then
\[
    |J^{(k)}|\leq |I|=|I_b|.
\]
Hence, if $(I\cup I_b)\cap(J\cup J_b)\neq\varnothing$, dyadic
nesting gives $J^{(k)}\subseteq I$ or $J^{(k)}\subseteq I_b$, and
therefore $J\cup J_b\subseteq I\cup I_b$. Since the family is finite and its members are nested or disjoint,
we may rearrange its atoms so that each $G\in\mc G_{j,b}$ becomes
an interval of the same measure. Applying \eqref{HL:p-indepHL}
after this measure-preserving rearrangement gives
\begin{equation}\label{eq:Gjb-bound}
    \nrmb{
        \sup_{G\in\mc G_{j,b}}
        \ip{\abs{f}}_G\ind_G
    }_{L^q(\R;X)}
    \lesssim_{p,q}
    [X]_{\mc M_p}\nrm{f}_{L^q(\R;X)},\qquad f \in L^q(\R;X).
\end{equation}

For a fixed $I\in\mc F$, the sets $I\cup I_b$,
$b=1,\ldots,2^k-1$, cover $I^{(k)}$ and $|I\cup I_b|=2|I|$.
Therefore
\[
    \ip{\abs{f}}_I\ind_{I^{(k)}}
    \leq
    2\sup_{1\leq b\leq 2^k-1}
    \ip{\abs{f}}_{I\cup I_b}\ind_{I\cup I_b}.
\]
Taking the supremum over $I\in\mc F$ gives
\[
    \mc M_k f
    \leq
    2\sup_{\substack{0\leq j\leq k-1\\1\leq b\leq 2^k-1}}
    \sup_{G\in\mc G_{j,b}}\ip{\abs{f}}_G\ind_G.
\]
Therefore, using the upper $q$-estimate of $X$ and \eqref{eq:Gjb-bound} and noting that there are $k(2^k-1)$ elements in the supremum over $j$ and $b$, this proves the claim \eqref{eq:dilated-maximal-dyadic-weak}.

\medskip

To incorporate weights, let $M$ denote the scalar Hardy--Littlewood maximal operator.
Fix a weight $u$ and $j\in\Z$. Write $$\mc F_j:=\{I\in\mc F:2^j\leq\ip{u}_{I^{(k)}}<2^{j+1}\}$$
and let $\mc M_{k,j}$ be the restriction
of $\mc M_k$ to $\mc F_j$. For $t \in \R$ set $\mc F_j(t):=\{I\in\mc F_j:t\in I^{(k)}\}$ and let 
\[
    J_t:=\bigcap_{I\in\mc F_j(t)} I^{(k)} \in\{I^{(k)}:I\in\mc F_j(t)\}.
\]
For $s\in J_t$ we have $\mc F_j(t)\subseteq\mc F_j(s)$ and hence
\(
    \mc M_{k,j}f(t)
    \leq \mc M_{k,j}f(s).
\)
Thus, for $\lambda>0$ and $$E_\lambda:=\{t\in \R:\nrm{\mc M_{k,j}f(t)}_X>\lambda\},$$
we have $t\in J_t\subseteq E_\lambda$ whenever $t\in E_\lambda$.
Taking the maximal intervals among $\{J_t:t\in E_\lambda\}$, we obtain
\[
  u(E_\lambda)=\sum_{J\text{ maximal}}\ip{u}_J|J|
    \leq 2^{j+1}|E_\lambda|.
\]
Moreover, for all $I\in\mc F_j$ we have $I\subseteq I^{(k)}\subseteq\{Mu\geq 2^j\}$. Therefore, by the layer-cake formula and \eqref{eq:dilated-maximal-dyadic-weak}, it follows that
\[
    \int_{\R}\nrm{\mc M_{k,j}f}_X^q u
    \leq 2^{j+1}\int_{\R}\nrm{\mc M_{k,j}f}_X^q
    \lesssim_{p,q,X}k2^k [X]_{\mc M_p}^q \cdot 2^{j}\int_{\{Mu\geq 2^j\}}\nrm{f}_X^q.
\]
Let $w \in A_{p/q}$,  $s:=p/q$ and $\sigma:=w^{1-s'}$. The upper $q$-estimate,  H\"older's inequality and Buckley's bound for $M$ (see \cite[Theorem~J.1.1]{HNVW17}) now give
\begin{align*}
    \int_{\R}\nrm{\mc M_k f}_X^q u
    \lesssim_X \sum_{j\in\Z}\int_{\R}\nrm{\mc M_{k,j}f}_X^q u
    &\lesssim_{p,q,X} k2^k [X]_{\mc M_p}^q \int_{\R}\nrm{f}_X^q Mu\\
    &\leq k2^k [X]_{\mc M_p}^q\nrm{f}_{L^p(\R,w;X)}^q\,\nrm{Mu}_{L^{s'}(\R,\sigma)}\\
    &\lesssim_s k2^k [X]_{\mc M_p}^q[w]_{A_s}
        \nrm{f}_{L^p(\R,w;X)}^q\,\nrm{u}_{L^{s'}(\R,\sigma)}.
\end{align*}
Taking the supremum over all $u$ with $\nrm{u}_{L^{s'}(\R,\sigma)}=1$,
we obtain
\begin{equation}\label{eq:translated-maximal-dyadic-weighted}
    \nrm{\mc M_k f}_{L^p(\R,w;X)}
    \lesssim_{p,q,X} (k2^k)^{1/q}[w]_{A_{p/q}}^{1/q}
        [X]_{\mc M_p}\nrm{f}_{L^p(\R,w;X)}.
\end{equation}

\medskip

It remains to pass from dyadic to arbitrary intervals. By the three lattice lemma (see e.g. \cite[Section 3]{LN19}) there are dyadic systems $\mc{D}_1,\mc{D}_2,\mc{D}_3$ such that for every $t \in \R$ and every $I=[a,b)\in\mc{I}$ there is an $n \in \cbrace{1,2,3}$ and  a $J\in \mc{D}_n$ such that
\[
    [t,t+b)\subseteq J,
    \qquad
    |J|\leq 3b \leq 3\rho |I|.
\]
Furthermore, $t+I$ is covered by at most two dyadic intervals $J_1,J_2\subseteq J$ with $|I|\leq |J_1|,|J_2|\leq 2|I|$. Set $k:=\ceil{\log_2(3\rho)}$.  Since $|J|\leq 2^k|J_m|$, we have $t\in J\subseteq J_m^{(k)}$, and hence
\[
    \ip{\abs{f}}_{t+I}
    \leq 2\sum_{m=1,2} \ip{|f|}_{J_m}\ind_{J_m^{(k)}}(t).
\]
For $n\in\{1,2,3\}$, let $\mc M_k^{(n)}$ denote the operator
associated with all covering intervals in $\mc D_n$. Taking the supremum over $I\in\mc I$
gives
\[
    \sup_{I\in\mc I}\ip{\abs{f}}_{t+I}
    \leq 4\sum_{n=1}^3\mc M_k^{(n)}f(t),
    \qquad t\in\R.
\]
The claim now follows from \eqref{eq:translated-maximal-dyadic-weighted} since $k2^k\lesssim\rho\log(\ee+\rho)$.
\end{proof}

\subsection*{Acknowledgements}
We are grateful to Mark Veraar for various stimulating discussions
on stochastic maximal regularity.
While completing this manuscript, we learned that Lutz Weis had
independently obtained a version of Theorem~\ref{thm:mainintro}
under the additional assumption that $A$ is almost $\gamma$-sectorial.
By Theorem~\ref{thm:autonomous-almost-sectorial} with $\alpha=\frac12$,
this assumption follows from the upper square function estimate.

\subsection*{AI disclosure statement}
The authors used various versions of ChatGPT by OpenAI throughout this project. In the spring of 2026, the authors obtained the characterisation of stochastic maximal $L^p$-regularity in Theorem~\ref{thm:mainintro} and prepared a first version of the manuscript, using models from the GPT-5 family. A second version of the manuscript was prepared in September 2026 with the assistance of GPT-5.6. In preparing the final version in December 2026, the authors used GPT-6.3 Astra to explore simplifications of proofs, check mathematical arguments, search for relevant references and improve the exposition.
The authors take full responsibility for all claims and
arguments in the paper.

\bibliographystyle{plain}
\bibliography{dissertation}

\end{document}